\documentclass{article}

\usepackage{geometry}
\usepackage{amsmath,amssymb,amsthm}
\usepackage{latexsym}
\usepackage{nicefrac}
\usepackage{cite}

\usepackage{graphicx}
\usepackage{booktabs}
\usepackage{epstopdf}
\usepackage{caption}
\usepackage{algorithm}
\usepackage{algpseudocode}
\usepackage{float}
\usepackage{placeins}

\usepackage{paralist,pifont}
\usepackage[T1]{fontenc}
\usepackage{newtxtext}
\usepackage[titletoc]{appendix}
\usepackage[hidelinks]{hyperref}
\usepackage{subcaption}
\usepackage{placeins}
\newcommand{\maybeincludegraphics}[2][]{\includegraphics[#1]{#2}}

\numberwithin{equation}{section}
\numberwithin{figure}{section}
\numberwithin{table}{section}

\newtheorem{theorem}{Theorem}[section]
\newtheorem{lemma}{Lemma}[section]

\begin{document}
	
\title{A Structure-Preserving Finite Element Scheme for the Flory--Huggins--Cahn--Hilliard Equation with Dynamic Boundary Conditions on Complex Domains}

\author{
	Hanlin Guo\textsuperscript{1}\quad
	Guanghua Ji\textsuperscript{2}\quad
	Dandan Xu\textsuperscript{1}\quad
	Zhengru Zhang\textsuperscript{2}\thanks{Corresponding author. Email: \texttt{zrzhang@bnu.edu.cn}}
}

\date{}

\maketitle

\begin{center}
	\textsuperscript{1}School of Mathematical Sciences, Beijing Normal University,
	Beijing 100875, China
	
	\textsuperscript{2}Laboratory of Mathematics and Complex Systems,
	Ministry of Education and School of Mathematical Sciences,
	Beijing Normal University, Beijing 100875, China
\end{center}
	\begin{abstract}
	In this paper, we propose and analyze a structure-preserving bulk--surface finite element
	scheme for the Flory--Huggins--Cahn--Hilliard equation with Liu--Wu type dynamic
	boundary conditions. The first order backward Euler method is adopted for time discretization based on the convex splitting of the Flory–Huggins potential, while the mass-lumped finite element method is used for spatial discretization, in which continuous piecewise linear bulk--surface finite elements are designed in both the bulk and boundary equations.
The mass-lumped
	formulation plays an essential role in the analysis of positivity preservation for the discrete system. Theoretically, we prove that the nonlinear scheme is uniquely solvable and that the phase variable
	strictly lies in  the physical interval \((-1,1)\) at all bulk and boundary nodes. We further
	establish an unconditional discrete energy dissipation law within the mass-lumped finite element framework and derive an error estimate in $H^{-1}$ for the proposed scheme. In the convergence analysis, the nonstandard Ritz map is introduced under some mass constraints to ensure the well-posedness of the $H^{-1}$ norm of the solution error.
Numerical experiments verify the theoretical properties and demonstrate the applicability of the method to complex computational domains, thereby exhibiting the advantages of the finite element method for complex geometries.
		
		
	\end{abstract}

	\section{Introduction}\label{sec1}
	
The Cahn--Hilliard equation is a fundamental phase-field model for phase
separation and coarsening in binary mixtures. It was introduced by Cahn and
Hilliard~\cite{CahnHilliard1958} as a conserved gradient flow driven by a free
energy functional, where the phase variable represents the local concentration
difference between two components. After a homogeneous mixture is quenched into
an unstable region, small perturbations can grow and lead to spinodal
decomposition, followed by a slower coarsening process. Such phenomena arise in
materials science, soft matter physics, and biological systems; see, for
example, \cite{ElliottGarcke1996,ChenShen1998,NovickCohen2008}.
A physically important choice of the free energy density is the logarithmic Flory–Huggins potential~\cite{Flory1942,Huggins1941}. Unlike polynomial
double-well approximations, this potential keeps the singular entropy structure
of the thermodynamic model and naturally restricts the phase variable to the
interval \((-1,1)\). This feature is essential for a faithful description of
binary mixtures, but it also causes a serious difficulty for numerical
approximations: once the numerical solution reaches \(\phi=\pm1\), the
logarithmic chemical potential is no longer well defined. Therefore, numerical schemes for the Flory–Huggins–Cahn–Hilliard equation should preserve mass conservation and energy dissipation while maintaining the strict bound
\((-1,1)\).

Recently, many studies have investigated the Cahn–Hilliard equations with logarithmic potentials. For the classical model, existence, regularity, long-time behavior,
and numerical approximation have been studied in
\cite{CopettiElliott1992,ElliottGarcke1996,DebusscheDettori1995,
	CherfilsMiranvilleZelik2011}. At the numerical level, convex-splitting and stabilization techniques have played an important role in constructing
energy-stable schemes for gradient flows; see, for example,
\cite{Eyre1998,ShenYang2010,ShenXuYang2018}. For logarithmic
Flory--Huggins potentials, positivity preservation becomes an additional key
requirement. Chen et al.~\cite{ChenWangWangWise2019} developed
positivity-preserving and energy-stable finite difference schemes, while Yuan
et al.~\cite{YuanChenWangWiseZhang2022} proposed a mass-lumped finite element
method for the Flory--Huggins--Cahn--Hilliard equation. A crucial idea in the
latter work is that mass lumping converts the logarithmic chemical-potential term into nodal
contributions, so that the logarithmic singularity can be used directly in the
positivity argument and the discrete energy estimate.

Most existing works on the Flory--Huggins--Cahn--Hilliard equation focus on
bulk dynamics with periodic or homogeneous Neumann boundary conditions. These
boundary conditions are useful in idealized settings, but they cannot describe
active interactions between a binary mixture and a solid wall. In many
applications, the phase variable may also evolve on the boundary, surface
diffusion may occur, and the boundary may exchange information with the bulk
through normal fluxes. This leads to Cahn--Hilliard systems equipped with dynamic
boundary conditions. Among them, the Liu--Wu type dynamic boundary conditions
provide a thermodynamically consistent bulk--surface formulation derived from an
energetic variational approach~\cite{LiuWu2019}.
Numerical methods for Cahn--Hilliard equations with dynamic boundary conditions
have been studied in several recent works. Finite element approximations and
stability or convergence analyses were developed, for example, in
\cite{KnopfLamLiuMetzger2021,BaoZhang2021,
	MengBaoZhang2023,MengBaoZhang2025,Metzger2021,OkumuraFukao2024,XuZhang2026}.
These works show how the bulk equation, the surface chemical potential, and the
trace coupling can be handled in a coupled variational formulation. However,
most of them are designed for smooth polynomial potentials, and therefore the strict positivity constraint is not required.
	Numerical methods for the classical Cahn--Hilliard equation on complex
	computational domains have also been developed. For example, Li et
	al.~\cite{LiJeongShinKim2013} proposed a conservative finite difference method
	for complex domains with Dirichlet boundary conditions, while Antonietti et
	al.~\cite{AntoniettiEtAl2016} developed a \(C^1\) virtual element method
	applicable to general polygonal meshes. However, these studies focus on the
	classical bulk Cahn--Hilliard equation and do not consider the Flory--Huggins
	potential together with dynamic boundary conditions.
For the Flory--Huggins--Cahn--Hilliard equation with dynamic boundary
conditions, Guo et al.~\cite{GuoWangWiseZhang2026} recently proposed a uniquely
solvable and positivity-preserving finite difference scheme. Their work
demonstrates that the coupled bulk--boundary system with logarithmic potentials
can be treated in a structure-preserving way. This motivates the present
bulk--surface finite element approach, which combines the geometric flexibility
of finite elements with the nodal positivity mechanism provided by mass
lumping.

In this work, we propose a structure-preserving mass-lumped finite element
scheme for the Flory--Huggins--Cahn--Hilliard system with Liu--Wu type dynamic
boundary conditions. The method is based on a bulk--surface finite element
formulation, which incorporates the bulk equation, the surface Cahn--Hilliard
dynamics, and the trace coupling into a unified discrete variational framework.
In both the bulk and surface equations, the finite element inner products are approximated by mass-lumped quadrature. For the temporal discretization, we employ a
backward Euler scheme together with a convex-splitting approximation of the free
energy, where the convex part is treated implicitly and the concave part
explicitly.
Based on the above construction, we prove that the fully discrete scheme admits
a unique solution, preserves the strict bound \((-1,1)\), and satisfies an
unconditional discrete energy dissipation law in the bulk--surface form. In the consistency analysis, the quadrature error caused by mass lumping and the geometric error caused by the straight-sided approximation of curved boundaries are considered together in a unified framework. We also present the convergence analysis, in which the Ritz projection is introduced with mass conservation constraints to ensure the well-posedness of the $H^{-1}$ norm of the numerical error.
Several numerical experiments are carried out to verify the theoretical
results. The tests confirm the convergence behavior, mass conservation, energy
dissipation, and positivity preservation of the scheme. Additional simulations
on polygonal, annular, and confined non-rectangular domains further demonstrate
the applicability of the proposed mass-lumped finite element framework to
complex geometries.

The rest of this paper is organized as follows. In Section 2, the model problem and its
weak formulation are introduced. In Section 3, we construct the mass-lumped bulk--surface finite element discretization
and present the fully discrete backward Euler scheme. In Section 4, unique solvability,
positivity preservation, unconditional energy stability and error estimate of the proposed scheme are analyzed. Numerical experiments are reported in Section 5.
Finally, concluding remarks are given in Section 6.

	\section{Model problem and weak formulation}
	\label{sec:model}
	
	In this section, we introduce the Flory--Huggins--Cahn--Hilliard system with
	dynamic boundary conditions of Liu--Wu type~\cite{LiuWu2019} and present its weak formulation.
	Let $\Omega\subset\mathbb{R}^2$ be a bounded domain with sufficiently smooth
	boundary $\Gamma=\partial\Omega$, and let $T>0$ be a given final time. We denote by
	$\partial_n$ the outward normal derivative on $\Gamma$, and by
	$\nabla_{\Gamma}$ and $\Delta_{\Gamma}$ the surface gradient and the
	Laplace--Beltrami operator on $\Gamma$, respectively.
	
Let \(\phi\) be the bulk phase variable and let
\(\psi=\phi|_{\Gamma}\)
denote its trace on the boundary. For the Cahn--Hilliard equation with dynamic
boundary conditions, the bulk and surface evolutions are associated with the following coupled bulk--surface free energy:	\begin{equation*}
		E_{\mathrm{bulk}}(\phi)
		=
		\int_{\Omega}
		\left(
		\frac{\varepsilon}{2}|\nabla\phi|^2
		+
		\frac{1}{\varepsilon}F(\phi)
		\right)\,\mathrm{d}x,
	\end{equation*}
	and
	\begin{equation*}
		E_{\mathrm{surf}}(\psi)
		=
		\int_{\Gamma}
		\left(
		\frac{\delta}{2}|\nabla_{\Gamma}\psi|^2
		+
		\frac{1}{\delta}G(\psi)
		\right)\,\mathrm{d}s.
	\end{equation*}
In this work, both the bulk and surface free energy densities
		are chosen to be Flory--Huggins potentials of singular logarithmic form, so that the physical constraints $-1<\phi<1$ and $-1 < \psi < 1$ are required. Specifically, the bulk and surface potentials are
	\begin{equation*}
		F(\phi)
		=
		L(\phi)-\frac{\theta_0}{2}\phi^2,\qquad 	G(\psi)
		=
		L(\psi)-\frac{\theta_0}{2}\psi^2,
	\end{equation*}
where $	L(s)=(1+s)\ln(1+s)+(1-s)\ln(1-s)$ and $\theta_0>0$. 
	The total free energy is then given by
	\begin{equation*}
		E_{\mathrm{tot}}(\phi,\psi)
		=
		E_{\mathrm{bulk}}(\phi)
		+
		E_{\mathrm{surf}}(\psi).
	\end{equation*}
The Cahn--Hilliard system considered in this work is the Liu--Wu model, which was derived from an energy variational approach:
	\begin{align}
		\partial_t\phi &= \Delta \mu,
		&& \text{in } \Omega\times(0,T),
		\label{eq:model-bulk-evolution}\\
		\mu &= -\varepsilon\Delta\phi + \frac{1}{\varepsilon}F'(\phi),
		&& \text{in } \Omega\times(0,T),
		\label{eq:model-bulk-chemical}\\
		\partial_n\mu &= 0,
		&& \text{on } \Gamma\times(0,T),
		\label{eq:model-no-flux}\\
		\phi|_{\Gamma} &= \psi,
		&& \text{on } \Gamma\times(0,T),
		\label{eq:model-trace}\\
		\partial_t\psi &= \Delta_{\Gamma}\mu_{\Gamma},
		&& \text{on } \Gamma\times(0,T),
		\label{eq:model-surface-evolution}\\
		\mu_{\Gamma}
		&=
		-\delta\Delta_{\Gamma}\psi
		+\frac{1}{\delta}G'(\psi)
		+\varepsilon\partial_n\phi,
		&& \text{on } \Gamma\times(0,T).
		\label{eq:model-surface-chemical}
	\end{align}
	Here $\mu$ denotes the bulk chemical potential, $\mu_\Gamma$ denotes the
	surface chemical potential, and $\varepsilon>0$ and $\delta>0$ are given
	parameters.

From \eqref{eq:model-bulk-evolution}-\eqref{eq:model-surface-chemical}, it is easy  to find the following property of energy dissipation:
	\begin{equation}
		\frac{\mathrm d}{\mathrm dt}E_{\mathrm{tot}}(\phi,\psi)
		=
		-\|\nabla\mu\|_\Omega^2
		-
		\|\nabla_\Gamma\mu_\Gamma\|_\Gamma^2
		\le 0.
		\label{eq:energy-dissipation}
	\end{equation}
Integrating \eqref{eq:model-bulk-evolution} over $\Omega$ and \eqref{eq:model-surface-evolution} over $\Gamma$ leads to
	\begin{equation}
		\frac{\mathrm{d}}{\mathrm{d}t}
		\int_{\Omega}\phi\,\mathrm{d}x
		=
		0 ,
		\label{eq:mass-omega}
	\end{equation}
and
	\begin{equation}
		\frac{\mathrm{d}}{\mathrm{d}t}
		\int_{\Gamma}\psi\,\mathrm{d}s
		=
		0,
		\label{eq:mass-gamma}
	\end{equation}
which show that the bulk and surface masses are conserved separately.
	
	\subsection{Weak formulation}
	\label{subsec:weak-formulation}
	
 Let
	$\gamma v$ denote the trace of $v$ on $\Gamma$. Define the spaces $\mathcal V$ and $\mathcal H$ as 
	\begin{equation*}
		\mathcal V
		:=
		\left\{
		v\in H^1(\Omega): \gamma v\in H^1(\Gamma)
		\right\},
		\qquad
		\mathcal H
		:=
		L^2(\Omega)\times L^2(\Gamma).
	\end{equation*}
	Then the space $\mathcal V$ is mapped into $\mathcal H$ by
	\[
	v\mapsto (v,\gamma v).
	\]
For an arbitrary \(v\in \mathcal V\), we often abbreviate the pair \((v,\gamma v)\in \mathcal H\)
by its first component \(v\). 
The weak formulation of the system \eqref{eq:model-bulk-evolution}-\eqref{eq:model-surface-chemical} is to find
	\[
	\phi\in C^1([0,T];\mathcal H)\cap L^\infty(0,T;\mathcal V),
	\qquad
	\mu\in L^2(0,T;H^1(\Omega)),
	\qquad
	\mu_\Gamma\in L^2(0,T;H^1(\Gamma)),
	\]
	such that, for time $t\in(0,T]$,
	\begin{align}
		(\partial_t\phi,\eta)_\Omega
		+
		(\nabla\mu,\nabla\eta)_\Omega
		&=0,
		&& \forall\,\eta\in H^1(\Omega),
		\label{eq:weak-bulk}\\
		(\partial_t\phi,\xi)_\Gamma
		+
		(\nabla_\Gamma\mu_\Gamma,\nabla_\Gamma\xi)_\Gamma
		&=0,
		&& \forall\,\xi\in H^1(\Gamma),
		\label{eq:weak-surface}\\
		(\mu,w)_\Omega
		+
		(\mu_\Gamma,w)_\Gamma
		&=
		\varepsilon(\nabla\phi,\nabla w)_\Omega
		+
		\delta(\nabla_\Gamma\phi,\nabla_\Gamma w)_\Gamma
		\nonumber\\
		&\quad
		+
		\frac{1}{\varepsilon}(F'(\phi),w)_\Omega
		+
		\frac{1}{\delta}(G'(\phi),w)_\Gamma,
		&& \forall\,w\in \mathcal V,
		\label{eq:weak-chemical}
	\end{align}
where integration by parts is used.
	Here $(\cdot,\cdot)_\Omega$ and $(\cdot,\cdot)_\Gamma$ denote the
	$L^2(\Omega)$ and $L^2(\Gamma)$ inner products, respectively. Their
		induced norms are written as \(\|\cdot\|_{\Omega}\) and
		\(\|\cdot\|_{\Gamma}\). The \(L^\infty\) norms on \(\Omega\) and \(\Gamma\)
		are denoted by \(\|\cdot\|_{L^\infty(\Omega)}\) and
		\(\|\cdot\|_{L^\infty(\Gamma)}\), respectively. Higher-order Sobolev norms are written in the usual form $\|\cdot\|_{m,\Omega}$ and $\|\cdot\|_{m,\Gamma}$.
		 Let
		 \[
		 V(\Omega)
		 :=
		 \left\{
		 v\in H^1(\Omega):(v,1)_\Omega=0
		 \right\},
		 \qquad
		 V(\Gamma)
		 :=
		 \left\{
		 v\in H^1(\Gamma):(v,1)_\Gamma=0
		 \right\}.
		 \]
For notational simplicity, the surface formulas below are written for connected
$\Gamma$ and $\Gamma_h$. For disconnected boundaries, write
$\Gamma=\bigcup_{j=1}^{J}\Gamma_j$ and
$\Gamma_h=\bigcup_{j=1}^{J}\Gamma_{h,j}$, where $\Gamma_j$ are the connected
closed boundary components and $\Gamma_{h,j}$ their discrete counterparts.
The condition $(v,1)_\Gamma=0$ in the definition of $V(\Gamma)$ is then replaced
by $(v,1)_{\Gamma_j}=0$ for every $j$. This is consistent with
\eqref{eq:model-bulk-evolution}--\eqref{eq:model-surface-chemical}: integrating
\eqref{eq:model-surface-evolution} over each closed component gives
$\frac{\mathrm d}{\mathrm dt}\int_{\Gamma_j}\psi\,\mathrm ds=0$, so the mass on
each boundary component is conserved separately. With this clarification, all subsequent results remain valid for disconnected $\Gamma$ and $\Gamma_h$, since the arguments for the connected case can be applied to each boundary component.
\par
As in \cite{GarckeKnopf2020}, we introduce the bulk and surface inverse Laplacian operators and the associated \(H^{-1}\) inner products and norms. For any $p\in V(\Omega)$, define
		 $(-\Delta)^{-1}p\in V(\Omega)$ by
		\begin{equation}
			(\nabla (-\Delta)^{-1}p,\nabla \vartheta)_\Omega
			=
			(p,\vartheta)_\Omega,
			\qquad
			\forall\,\vartheta\in V(\Omega).
			\label{eq:def-cont-inv-laplace-bulk}
		\end{equation}
		For \(p,q\in V(\Omega)\), define the induced negative inner product by
		\begin{equation}
			(p,q)_{-1,\Omega}
			:=
			(p,
			(-\Delta)^{-1}q)_\Omega .
			\label{eq:def-cont-hminus1-inner-bulk}
		\end{equation}
		The corresponding norm is denoted by \(\|\cdot\|_{-1,\Omega}\).
		Similarly, for any $r\in V(\Gamma)$, define
		$(-\Delta_\Gamma)^{-1}r\in V(\Gamma)$ by
		\begin{equation}
			(\nabla_\Gamma (-\Delta_\Gamma)^{-1}r,
			\nabla_\Gamma \zeta)_\Gamma
			=
			(r,\zeta)_\Gamma,
			\qquad
			\forall\,\zeta\in V(\Gamma).
			\label{eq:def-cont-inv-laplace-surface}
		\end{equation}
		For \(r,s\in V(\Gamma)\), define the induced negative inner product by
		\begin{equation}
			(r,s)_{-1,\Gamma}
			:=
			(r,
			 (-\Delta_\Gamma)^{-1}s)_\Gamma .
			\label{eq:def-cont-hminus1-inner-surface}
		\end{equation}
		The corresponding norm is denoted by \(\|\cdot\|_{-1,\Gamma}\).
	 In
	boundary integrals, $\phi$, $\partial_t\phi$, and $w$ denote their traces on
	$\Gamma$ whenever no confusion arises.
The initial condition is prescribed as \(\phi(0)=\phi_0\) in \(\mathcal H\), where
\(\phi_0\in \mathcal V\) satisfies \(-1<\phi_0<1\) in \(\Omega\) and
\(-1<\phi_0<1\) on \(\Gamma\).
	
	For Cahn--Hilliard systems with dynamic boundary conditions, the existence and
	uniqueness of weak solutions associated with the weak formulation \eqref{eq:weak-bulk}--\eqref{eq:weak-chemical} were proved by
	Garcke and Knopf~\cite{GarckeKnopf2020} for regular potentials.
For logarithmic potentials, Lv and Wu~\cite{LvWu2025} proved the existence
and uniqueness of global weak solutions and established strict separation
from the pure phases $\pm1$ at positive times in two dimensions. In the weak form \eqref{eq:weak-bulk}--\eqref{eq:weak-chemical}, taking $\eta= 1$ and $\xi=1$ yields the mass conservation laws \eqref{eq:mass-omega} and \eqref{eq:mass-gamma}.  If we take $\eta=\mu$, $\xi=\mu_\Gamma$ and  $w=\partial_t\phi$, the energy dissipation law \eqref{eq:energy-dissipation} can be obtained.
In this paper, we focus on the corresponding fully
		discrete mass-lumped finite element approximation with Flory–Huggins potentials.
		
	\section{Numerical scheme}
	\label{sec:numerical-scheme}

\subsection{Some notation}
\label{subsec:some-notation}

For the spatial discretization, we use continuous piecewise linear finite
elements in the bulk and on the boundary.
The bulk--surface finite element framework is studied in 
\cite{ElliottRanner2013,ElliottRanner2021,KovacsLubich2017}, and then it is applied to Cahn--Hilliard equations with dynamic boundary conditions in
\cite{HarderKovacs2022,BullerjahnKovacs2026}. Here, we couple the mass-lumping technique and the bulk-surface finite element method in order to preserve the nodal bounds $-1<\phi_h<1$.

Let \(\mathcal T_h\) be a shape-regular and quasi-uniform triangulation made up of triangles $K, K\in \mathcal T_h$ in such a way that all the vertices situated on the boundary $\Gamma_h$ of the set $\Omega_h=\cup_{K\in \mathcal T_h} K$ also belong to the boundary $\Gamma$.  
 For each triangle \(K\in\mathcal T_h\), we
denote by \(h_K\) its diameter and by \(|K|\) its area. Then, the mesh size $h$ is defined as
\[
h=\max_{K\in\mathcal T_h} h_K .
\]
We assume that there exist constants
\(C_{\mathcal T}>0\) and
\(C_{\mathrm q}>0\), independent of \(h\), such that
\begin{equation*}
\frac{h_K^2}{|K|}
\le C_{\mathcal T},
\qquad
h\le C_{\mathrm q}h_K,
\qquad
\forall\,K\in\mathcal T_h.
\end{equation*}
The boundary partition induced by \(\mathcal T_h\) is denoted by
\(\mathcal E_h^{\Gamma}\) and \(\Gamma_h=\partial\Omega_h\) denotes the polygonal
	approximation of \(\Gamma\). Let
	$
	\Omega_h^\circ := \Omega_h \setminus \Gamma_h
	$
	denote the interior of \(\Omega_h\). For each boundary edge
\(e\in\mathcal E_h^\Gamma\), let $|e|$ denote the length of $e$ and \(h_{\Gamma}=\max\limits_{e \in \mathcal E_h^\Gamma}|e|\).

The finite element space on \(\Omega_h\) is defined by
	\begin{equation*}
		\mathcal S_h
		:=
		\left\{
		v_h\in C^0(\Omega_h):
		v_h|_K\in \mathbb{P}_1(K)
		\quad \forall K\in\mathcal{T}_h
		\right\}
		=
		\operatorname{span}\{\chi_j:\ j=1,\ldots,N_p\},
	\end{equation*}
	where $\chi_j$ are the continuous piecewise linear nodal basis functions. For
	the mesh nodes $\{P_k\}_{k=1}^{N_p}$, they satisfy
	\[
	\chi_j(P_k)=\delta_{jk},
	\qquad j,k=1,\ldots,N_p .
	\]
	The restrictions of the bulk basis functions to $\Gamma_h$ form a surface
	finite element basis on $\Gamma_h$. Define
	\begin{equation*}
		\mathcal S_h^\Gamma
		:=
		\gamma_h(\mathcal S_h)
		=
		\left\{
		\gamma_h v_h:\ v_h\in \mathcal S_h
		\right\}.
	\end{equation*}
The discrete tangential gradient \(\nabla_{\Gamma_h}\) is defined piecewise on
the boundary elements of \(\Gamma_h\). For
\(\xi_h\in \mathcal S_h^\Gamma\), \(\nabla_{\Gamma_h}\xi_h\) denotes this edgewise
tangential gradient. For \(v_h\in \mathcal S_h\), we use the convention
\[
\nabla_{\Gamma_h}v_h
:=
\nabla_{\Gamma_h}(\gamma_h v_h).
\]

For the error analysis on curved domains, we use the standard bulk--surface
lift of finite element functions; see
\cite[Section~3.1]{BullerjahnKovacs2026},
\cite[Section~4]{ElliottRanner2013}.
For functions on the boundary \(v_{\Gamma_h}:\Gamma_h\to\mathbb{R}\), the lift is
defined as
\[
v_{\Gamma_h}^\ell:\Gamma\to\mathbb{R},
\qquad
v_{\Gamma_h}^\ell(p)=v_{\Gamma_h}(x)
\quad \forall p\in\Gamma,
\]
where \(x\in\Gamma_h\) is the unique point on \(\Gamma_h\) such that
\(x-p\perp T_p\Gamma\).
Here \(T_p\Gamma\) denotes the tangent space of \(\Gamma\) at point \(p\). This surface
lift is then extended into the bulk by the lifted finite element construction in
\cite[Section~4]{ElliottRanner2013}. For \(v_h\in \mathcal S_h\), we write \(v_h^\ell\)
for the corresponding bulk lift. With this convention, the trace of
\(v_h^\ell\) on \(\Gamma\) is the surface lift of \(\gamma_h v_h\). The lifted
finite element spaces are given by
\[
\mathcal S_h^\ell:=\{v_h^\ell:\ v_h\in \mathcal S_h\},\qquad
(\mathcal S_h^\Gamma)^\ell:=\{v_{\Gamma_h}^\ell:\ v_{\Gamma_h}\in \mathcal S_h^\Gamma\}.
\]

	\subsection{Mass-lumped bulk--surface finite element semidiscretization}
	\label{subsec:mass-lumped-semidiscretization}
	
It is necessary to introduce the  mass lumping technique into the bulk--surface finite element formulation, since the  resulting bulk--surface diagonal mass structure will help to prove the positivity-preserving property, which is very important for the logarithmic Flory–Huggins potential.
	For each bulk triangle $K\in\mathcal{T}_h$ with vertices
	$P_{K,1},P_{K,2},P_{K,3}$, define
	\begin{equation*}
		Q_K(f)
		:=
		\frac{|K|}{3}
		\sum_{j=1}^{3} f(P_{K,j}).
	\end{equation*}
	Summing over all bulk elements gives the bulk lumped quadrature
	\begin{equation*}
		Q_{\Omega_h}(f)
		:=
		\sum_{K\in\mathcal{T}_h} Q_K(f),
		\qquad
		(u_h,v_h)_{Q,\Omega_h}
		:=
		Q_{\Omega_h}(u_hv_h).
	\end{equation*}
	Similarly, the boundary lumped quadrature is defined on the one-dimensional
	boundary mesh. For each boundary edge $e\in \mathcal{E}_h^\Gamma$ with endpoints
	$P_{e,1}$ and $P_{e,2}$, we set
	\begin{equation*}
		Q_e^\Gamma(g)
		:=
		\frac{|e|}{2}
		\sum_{j=1}^{2} g(P_{e,j}).
	\end{equation*}
	The boundary lumped quadrature and the corresponding boundary lumped inner
	product are defined by
	\begin{equation*}
		Q_{\Gamma_h}(g)
		:=
		\sum_{e\in\mathcal{E}_h^{\Gamma}} Q_e^\Gamma(g),
		\qquad
		(u_h,v_h)_{Q,\Gamma_h}
		:=
		Q_{\Gamma_h}(u_hv_h).
	\end{equation*}
	The mass-lumped norms are defined by
	\[
	\|v_h\|_{Q,\Omega_h}^2:=(v_h,v_h)_{Q,\Omega_h},
	\qquad
	\|v_h\|_{Q,\Gamma_h}^2:=(v_h,v_h)_{Q,\Gamma_h}.
	\]
	For the nodal basis functions, the above quadrature rules produce diagonal
	bulk and boundary mass matrices. More precisely,
	\begin{equation*}
		(\chi_i,\chi_j)_{Q,\Omega_h}=0
		\quad (i\ne j),
		\qquad
	(\chi_i,\chi_j)_{Q,\Gamma_h}=0
		\quad (i\ne j).
	\end{equation*}

	The mass-lumped bulk--surface finite element semidiscretization is then given
	as follows. Find
	\[
	\phi_h(t),\mu_h(t)\in \mathcal S_h,
	\qquad
	\mu_{\Gamma_h}(t)\in \mathcal S_h^\Gamma,
	\]
	such that, for $t\in(0,T]$,
	\begin{align*}
		(\partial_t\phi_h,\eta_h)_{Q,\Omega_h}
		+
		(\nabla\mu_h,\nabla\eta_h)_{\Omega_h}
		&=0,
		&& \forall\,\eta_h\in \mathcal S_h,
		\\
		(\partial_t\phi_h,\xi_h)_{Q,\Gamma_h}
		+
		(\nabla_{\Gamma_h}\mu_{\Gamma_h},
		\nabla_{\Gamma_h}\xi_h)_{\Gamma_h}
		&=0,
		&& \forall\,\xi_h\in \mathcal S_h^\Gamma,
		\\
		(\mu_h,w_h)_{Q,\Omega_h}
		+
		(\mu_{\Gamma_h},w_h)_{Q,\Gamma_h}
		&=
		\varepsilon(\nabla\phi_h,\nabla w_h)_{\Omega_h}
		+
		\delta(\nabla_{\Gamma_h}\phi_h,
		\nabla_{\Gamma_h}w_h)_{\Gamma_h}
		\nonumber\\
		&\quad
		+
		\frac{1}{\varepsilon}(F'(\phi_h),w_h)_{Q,\Omega_h}
		+
		\frac{1}{\delta}(G'(\phi_h),w_h)_{Q,\Gamma_h},
		&& \forall\,w_h\in \mathcal S_h .
	\end{align*}
\subsection{Backward Euler time discretization and convex splitting}
\label{subsec:fully-discrete-scheme}

For the time discretization, we adopt the backward Euler scheme combined with the convex-splitting treatment of the free energy. Specifically,  the convex logarithmic part $L$ is treated
	implicitly, while the concave quadratic part is treated explicitly.

Let $N\in\mathbb N$, $\tau=T/N$, and $t_n=n\tau$. For $0\le n\le N$, given
\(\phi_h^n\in \mathcal S_h\) whose nodal values lie in \((-1,1)\), we seek
\[
(\phi_h^{n+1},\mu_h^{n+1},\mu_{\Gamma_h}^{n+1})
\in
\mathcal S_h\times \mathcal S_h\times \mathcal S_h^\Gamma, \quad n=0,\cdots,N-1
\]
such that, for all \(\eta_h,w_h\in \mathcal S_h\) and all
\(\xi_h\in \mathcal S_h^\Gamma\),
\begin{align}
	&\left(
	\frac{\phi_h^{n+1}-\phi_h^n}{\tau},
	\eta_h
	\right)_{Q,\Omega_h}
	+
	(\nabla\mu_h^{n+1},\nabla\eta_h)_{\Omega_h}
	=0,
	\label{eq:full1}
	\\
	&\left(
	\frac{\phi_h^{n+1}-\phi_h^n}{\tau},
	\xi_h
	\right)_{Q,\Gamma_h}
	+
	(\nabla_{\Gamma_h}\mu_{\Gamma_h}^{n+1},
	\nabla_{\Gamma_h}\xi_h)_{\Gamma_h}
	=0,
	\label{eq:full2}
	\\
	&(\mu_h^{n+1},w_h)_{Q,\Omega_h}
	+
	(\mu_{\Gamma_h}^{n+1},w_h)_{Q,\Gamma_h}
	=
	\varepsilon(\nabla\phi_h^{n+1},\nabla w_h)_{\Omega_h}
	+
	\delta(\nabla_{\Gamma_h}\phi_h^{n+1},
	\nabla_{\Gamma_h}w_h)_{\Gamma_h}
	\nonumber\\
	&\qquad\qquad\qquad\qquad\qquad\qquad\qquad\quad
	+
	\frac{1}{\varepsilon}
	\left(
	L'(\phi_h^{n+1})-\theta_0\phi_h^n,
	w_h
	\right)_{Q,\Omega_h}
	+
	\frac{1}{\delta}
	\left(
	L'(\phi_h^{n+1})-\theta_0\phi_h^n,
	w_h
	\right)_{Q,\Gamma_h},
	\label{eq:full3}
\end{align}
where $L'(\phi_h^{n+1})=\ln(1+\phi_h^{n+1})-\ln(1-\phi_h^{n+1})$.
Taking constant test functions in \eqref{eq:full1} and \eqref{eq:full2}, we
obtain the discrete mass conservation laws
\begin{equation}
	\overline{\phi}_{\Omega_h}^{n+1}=\overline{\phi}_{\Omega_h}^n,
	\qquad
	\overline{\phi}_{\Gamma_h}^{n+1}=\overline{\phi}_{\Gamma_h}^n,
	\label{eq:masscons-en}
\end{equation}
	where
	\[
	\bar\phi_{\Omega_h}^n
	=
	\frac{(\phi_h^n,1)_{Q,\Omega_h}}{(1,1)_{Q,\Omega_h}},
	\qquad
	\bar\phi_{\Gamma_h}^n
	=
	\frac{(\phi_h^n,1)_{Q,\Gamma_h}}{(1,1)_{Q,\Gamma_h}}.
	\]
\section{Numerical analysis}
\label{sec:numerical-analysis}
	
	\subsection{Unique solvability and positivity-preserving property}
	\label{subsec:unique-positivity}
	
In this subsection, the unique solvability and positivity-preserving property of
the fully discrete scheme \eqref{eq:full1}--\eqref{eq:full3} are established. As a
preparation, the zero-mean spaces and the associated discrete
\(H^{-1}\)-type norms are introduced.
	Define the zero-mean spaces
	\begin{equation*}
		\mathcal S_{\Omega_h}^0
		:=
		\left\{
		v_h\in \mathcal S_h:
		(v_h,1)_{Q,\Omega_h}=0
		\right\},
		\qquad
		\mathcal S_{\Gamma_h}^0
		:=
		\left\{
		v_h\in \mathcal S_h^\Gamma:
		(v_h,1)_{Q,\Gamma_h}=0
		\right\},
	\end{equation*}
	and
	\begin{equation*}
		\mathcal H_h^0
		:=
		\left\{
		v_h\in \mathcal S_h:
		(v_h,1)_{Q,\Omega_h}=0,\quad
		(\gamma_h v_h,1)_{Q,\Gamma_h}=0
		\right\}.
	\end{equation*}
	We also use the corresponding mass-lumped discrete \(H^{-1}\)-type inner
	products and norms on these zero-mean finite element spaces. First, for any
	\(p_h\in \mathcal S_{\Omega_h}^0\), define
	\((-\Delta_{\Omega_h})^{-1}p_h\in \mathcal S_{\Omega_h}^0\) by
	\begin{equation*}
		(\nabla (-\Delta_{\Omega_h})^{-1}p_h,\nabla\vartheta_h)_{\Omega_h}
		=
		(p_h,\vartheta_h)_{Q,\Omega_h},
		\qquad
		\forall\,\vartheta_h\in \mathcal S_{\Omega_h}^0 .
	\end{equation*}
	Similarly, for any \(r_h\in \mathcal S_{\Gamma_h}^0\), define
	\((-\Delta_{\Gamma_h})^{-1}r_h\in \mathcal S_{\Gamma_h}^0\) by
	\begin{equation*}
		(\nabla_{\Gamma_h}(-\Delta_{\Gamma_h})^{-1}r_h,
		\nabla_{\Gamma_h}\zeta_h)_{\Gamma_h}
		=
		(r_h,\zeta_h)_{Q,\Gamma_h},
		\qquad
		\forall\,\zeta_h\in \mathcal S_{\Gamma_h}^0 .
	\end{equation*}
	For \(p_h,q_h\in \mathcal S_{\Omega_h}^0\), define the induced inner product by
	\begin{equation*}
		(p_h,q_h)_{-1,Q,\Omega_h}
		:=
		(p_h,(-\Delta_{\Omega_h})^{-1}q_h)_{Q,\Omega_h},
		\qquad
		\|p_h\|_{-1,Q,\Omega_h}
		:=
		(p_h,p_h)_{-1,Q,\Omega_h}^{\frac{1}{2}} .
	\end{equation*}
	Similarly, for \(r_h,s_h\in \mathcal S_{\Gamma_h}^0\), define
	\begin{equation*}
		(r_h,s_h)_{-1,Q,\Gamma_h}
		:=
		(r_h,(-\Delta_{\Gamma_h})^{-1}s_h)_{Q,\Gamma_h},
		\qquad
		\|r_h\|_{-1,Q,\Gamma_h}
		:=
		(r_h,r_h)_{-1,Q,\Gamma_h}^{\frac{1}{2}} .
	\end{equation*}
Define the admissible set \(\mathcal A_h\) as
		\begin{equation}
		\mathcal A_h
		:=
		\Bigl\{
		\psi_h\in \mathcal S_h:\;
		||\psi_h||_{L^\infty(\Omega_h)}<1,\quad
		(\psi_h-\phi_h^n,1)_{Q,\Omega_h}=0,
		\quad
		(\psi_h-\phi_h^n,1)_{Q,\Gamma_h}=0
		\Bigr\}.
		\label{eq:Ah-en}
	\end{equation}
 Construct the following discrete functional as
	\begin{align*}
		J_h(\psi_h)
		&:=
		\frac{1}{2\tau}
		\|\psi_h-\phi_h^n\|_{-1,Q,\Omega_h}^2
		+
		\frac{1}{2\tau}
		\|\psi_h-\phi_h^n\|_{-1,Q,\Gamma_h}^2
		+
		\frac{\varepsilon}{2}
		\|\nabla\psi_h\|_{\Omega_h}^2
		+
		\frac{\delta}{2}
		\|\nabla_{\Gamma_h}\psi_h\|_{\Gamma_h}^2
		\nonumber\\
		&\quad
		+
		\frac{1}{\varepsilon}
		\bigl((1+\psi_h),\ln(1+\psi_h)\bigr)_{Q,\Omega_h}
		+
		\frac{1}{\varepsilon}
		\bigl((1-\psi_h),\ln(1-\psi_h)\bigr)_{Q,\Omega_h}-
		\frac{\theta_0}{\varepsilon}
		(\phi_h^n,\psi_h)_{Q,\Omega_h}
		\nonumber\\
		&\quad
		+
		\frac{1}{\delta}
		\bigl((1+\psi_h),\ln(1+\psi_h)\bigr)_{Q,\Gamma_h}
		+
		\frac{1}{\delta}
		\bigl((1-\psi_h),\ln(1-\psi_h)\bigr)_{Q,\Gamma_h}		-
		\frac{\theta_0}{\delta}
		(\phi_h^n,\psi_h)_{Q,\Gamma_h}.
	\end{align*}
	
	\begin{lemma}
		\label{lem:quotient-functional-en}
		Let \(\mathcal L_h:\mathcal S_h\to\mathbb R\) be a linear functional satisfying
		\[
		\mathcal L_h(\varphi_h)=0,
		\qquad
		\forall\,\varphi_h\in \mathcal H_h^0.
		\]
		Then there exist unique constants \(C_{\Omega_h},C_{\Gamma_h}\in\mathbb R\) such
		that
		\begin{equation}
			\mathcal L_h(v_h)
			=
			C_{\Omega_h} (v_h,1)_{Q,\Omega_h}
			+
			C_{\Gamma_h}( v_h,1)_{Q,\Gamma_h},
			\qquad
			\forall\,v_h\in \mathcal S_h.
			\label{eq:quotient-functional-representation}
		\end{equation}
	\end{lemma}
	
	\begin{proof}
		Choose an interior mesh node \(P_j \in \Omega_h^\circ\), and let \(\chi_j\in \mathcal S_h\) be the
		corresponding nodal basis function. Since \(P_j\) is an interior node,
		\(\chi_j=0\) on \(\Gamma_h\), and
		$
		(\chi_j,1)_{Q,\Omega_h}>0.
		$
		For any \(v_h\in \mathcal S_h\), define
		\[
		\alpha
		:=
		\frac{(v_h,1)_{Q,\Gamma_h}}
		{(1,1)_{Q,\Gamma_h}},
		\qquad
		\beta
		:=
		\frac{
			(v_h,1)_{Q,\Omega_h}
			-
			\alpha(1,1)_{Q,\Omega_h}}
		{(\chi_j,1)_{Q,\Omega_h}},
		\]
		and set
		\[
		\varphi_h:=v_h-\alpha-\beta \chi_j.
		\]
		Then \(\varphi_h\in \mathcal H_h^0\).
		Using \(\mathcal L_h(\varphi_h)=0\), we obtain
		\[
		\begin{aligned}
					\mathcal L_h(v_h)
			&=
			\alpha\,\mathcal L_h(1)+\beta\,\mathcal L_h(\chi_j)\\
			&=\frac{(v_h,1)_{Q,\Gamma_h}\mathcal L_h(1)}
			{(1,1)_{Q,\Gamma_h}}+	\frac{
				(v_h,1)_{Q,\Omega_h}\mathcal L_h(\chi_j)
				-
				\alpha(1,1)_{Q,\Omega_h}\mathcal L_h(\chi_j)}
			{(\chi_j,1)_{Q,\Omega_h}}\\
			&=\frac{\mathcal L_h(\chi_j)}
			{(\chi_j,1)_{Q,\Omega_h}} (v_h,1)_{Q,\Omega_h}+\left(\frac{\mathcal L_h(1)}
			{(1,1)_{Q,\Gamma_h}}
			-
			\frac{(1,1)_{Q,\Omega_h}}
			{(1,1)_{Q,\Gamma_h}}
			\frac{\mathcal L_h(\chi_j)}
			{(\chi_j,1)_{Q,\Omega_h}}\right)(v_h,1)_{Q,\Gamma_h}
		\end{aligned}
		\]
		This gives the representation \eqref{eq:quotient-functional-representation}
		with
		\[
		C_{\Omega_h}
		=
		\frac{\mathcal L_h(\chi_j)}
		{(\chi_j,1)_{Q,\Omega_h}},
		\]
		and
		\[
		C_{\Gamma_h}
		=
		\frac{\mathcal L_h(1)}
		{(1,1)_{Q,\Gamma_h}}
		-
		\frac{(1,1)_{Q,\Omega_h}}
		{(1,1)_{Q,\Gamma_h}}
		\frac{\mathcal L_h(\chi_j)}
		{(\chi_j,1)_{Q,\Omega_h}}.
		\]
 Formally, \(C_{\Omega_h}\) and \(C_{\Gamma_h}\) are determined by \((\chi_j,1)_{Q,\Omega_h}\), but actually they do not depend on \(\chi_j\).
 Suppose that there exist
\(\tilde C_{\Omega_h},\tilde C_{\Gamma_h}\in\mathbb{R}\) such that
\[
\mathcal{L}_h(v_h)
=
\tilde C_{\Omega_h} (v_h,1)_{Q,\Omega_h}
+
\tilde C_{\Gamma_h} (v_h,1)_{Q,\Gamma_h},
\qquad \forall\, v_h\in \mathcal S_h .
\]
Then, for any \(v_h\in \mathcal S_h\), we have
\[
(C_{\Omega_h}-\tilde C_{\Omega_h})(v_h,1)_{Q,\Omega_h}
+
(C_{\Gamma_h}-\tilde C_{\Gamma_h})(v_h,1)_{Q,\Gamma_h}
=0.
\]
Taking \(v_h=\chi_j\), we obtain
\[
(C_{\Omega_h}-\tilde C_{\Omega_h})(\chi_j,1)_{Q,\Omega_h}=0.
\]
Since \((\chi_j,1)_{Q,\Omega_h}>0\), it follows that
\[
C_{\Omega_h}=\tilde C_{\Omega_h} .
\]
Taking \(v_h=1\), we then obtain
\[
(C_{\Gamma_h}-\tilde C_{\Gamma_h})(1,1)_{Q,\Gamma_h}=0.
\]
Since \((1,1)_{Q,\Gamma_h}>0\), we conclude that
\[
C_{\Gamma_h}=\tilde C_{\Gamma_h} .
\]
Therefore, uniqueness is proved.
	\end{proof}
	
From the above lemma, we immediately obtain the following result, which shows
	that the phase variable $\phi_h^{n+1}$ obtained from
	\eqref{eq:full1}--\eqref{eq:full3} is equivalent to a stationary point of the
	functional $J_h$.
\begin{lemma}
	\label{prop:equivalence-en}
	Let \(\phi_h^n\in \mathcal S_h\), $||\phi_h^n||_{L^\infty(\Omega_h)}<1$, and
	\(\mathcal A_h\) be defined by \eqref{eq:Ah-en}. Then the following two
	statements are equivalent:
	\begin{enumerate}
		\item[(i)]
		There exists a triple
		\[
		(\phi_h^{n+1},\mu_h^{n+1},\mu_{\Gamma_h}^{n+1})
		\in \mathcal S_h\times \mathcal S_h\times \mathcal S_h^\Gamma
		\]
		satisfying the fully discrete scheme
		\eqref{eq:full1}--\eqref{eq:full3}.
		
		\item[(ii)]
		The function \(\phi_h^{n+1}\in\mathcal A_h\) is a stationary point of
		the discrete functional \(J_h\) along all mass-preserving directions,
		that is,
		\begin{equation}
			\left.
			\frac{\mathrm d}{\mathrm ds}
			J_h(\phi_h^{n+1}+s\varphi_h)
			\right|_{s=0}
			=
			0,
			\qquad
			\forall\,\varphi_h\in \mathcal H_h^0.
			\label{sta_1}
		\end{equation}
	\end{enumerate}
\end{lemma}

\begin{proof}
	 For any
	\(\phi_h^{n+1}\in \mathcal A_h\) and any \(\varphi_h\in \mathcal H_h^0\), $||\phi_h^{n+1}||_{L^\infty(\Omega_h)}<1$ implies that
	\(\phi_h^{n+1}+s\varphi_h\in \mathcal A_h\) for all sufficiently small \(|s|\).
	The directional derivative becomes
	\begin{align}
		\left.
		\frac{\mathrm d}{\mathrm ds}
		J_h(\phi_h^{n+1}+s\varphi_h)
		\right|_{s=0}
		={}&
		\frac{1}{\tau}
		\left(
		(-\Delta_{\Omega_h})^{-1}
		(\phi_h^{n+1}-\phi_h^n),
		\varphi_h
		\right)_{Q,\Omega_h}+
		\frac{1}{\tau}
		\left(
		(-\Delta_{\Gamma_h})^{-1}
		(\phi_h^{n+1}-\phi_h^n),
		\varphi_h
		\right)_{Q,\Gamma_h}
		\nonumber\\
		&+
		\frac{1}{\varepsilon}
		\left(
		\ln(1+\phi_h^{n+1})
		-
		\ln(1-\phi_h^{n+1})
		-
		\theta_0\phi_h^n,
		\varphi_h
		\right)_{Q,\Omega_h}+
		\varepsilon
		(\nabla\phi_h^{n+1},\nabla\varphi_h)_{\Omega_h}
		\nonumber\\
		&+
		\frac{1}{\delta}
		\left(
		\ln(1+\phi_h^{n+1})
		-
		\ln(1-\phi_h^{n+1})
		-
		\theta_0\phi_h^n,
		\varphi_h
		\right)_{Q,\Gamma_h}+
		\delta
		(\nabla_{\Gamma_h}\phi_h^{n+1},
		\nabla_{\Gamma_h}\varphi_h)_{\Gamma_h}.
		\label{eq:first-variation-Jh-clear}
	\end{align}
We first prove \((i)\Rightarrow(ii)\). Assume that
\((\phi_h^{n+1},\mu_h^{n+1},\mu_{\Gamma_h}^{n+1})\) satisfies
\eqref{eq:full1}--\eqref{eq:full3}. From the discrete mass conservation law
\eqref{eq:masscons-en} and the logarithmic term, it follows directly that
\(\phi_h^{n+1}\in\mathcal A_h\).
 Let \(\varphi_h\in \mathcal H_h^0\). Using \eqref{eq:full1} with the bulk test function
 \((-\Delta_{\Omega_h})^{-1}\varphi_h\), we obtain
 \[
 \left(
 \frac{\phi_h^{n+1}-\phi_h^n}{\tau},
 (-\Delta_{\Omega_h})^{-1}\varphi_h
 \right)_{Q,\Omega_h}
 +
 (\nabla \mu_h^{n+1},
 \nabla (-\Delta_{\Omega_h})^{-1}\varphi_h)_{\Omega_h}
 =0 .
 \]
 This implies
	\[
\frac{1}{\tau}
\left(
(-\Delta_{\Omega_h})^{-1}
(\phi_h^{n+1}-\phi_h^n),
\varphi_h
\right)_{Q,\Omega_h}
=
-(\mu_h^{n+1},\varphi_h)_{Q,\Omega_h}.
\]
	 Similarly, using the surface test function $(-\Delta_{\Gamma_h})^{-1}\varphi_h$ in \eqref{eq:full2} gives
	\[
	\frac{1}{\tau}
	\left(
	(-\Delta_{\Gamma_h})^{-1}
	(\phi_h^{n+1}-\phi_h^n),
	\varphi_h
	\right)_{Q,\Gamma_h}
	=
	-(\mu_{\Gamma_h}^{n+1},\varphi_h)_{Q,\Gamma_h}.
	\]
	Substituting these two identities into
	\eqref{eq:first-variation-Jh-clear}, and then using
	\eqref{eq:full3} with the test function \(\varphi_h\), yields \eqref{sta_1}.
	Since \(\varphi_h\in \mathcal H_h^0\) is arbitrary, the statement \((ii)\) holds.
	
	We next prove \((ii)\Rightarrow(i)\). Assume that
	\(\phi_h^{n+1}\in\mathcal A_h\) satisfies \eqref{sta_1}.
	Since \(\phi_h^{n+1}\in\mathcal A_h\), we have
	\[
	(\phi_h^{n+1}-\phi_h^n,1)_{Q,\Omega_h}=0,
	\qquad
	(\phi_h^{n+1}-\phi_h^n,1)_{Q,\Gamma_h}=0.
	\]
	Hence the following two zero-mean chemical potentials are well defined:
	\begin{equation*}
		\mathring{\mu}_h^{\,n+1}
		:=
		-\frac{1}{\tau}
		(-\Delta_{\Omega_h})^{-1}
		(\phi_h^{n+1}-\phi_h^n)
		\in \mathcal S_{\Omega_h}^0,
	\end{equation*}
	and
	\begin{equation*}
		\mathring{\mu}_{\Gamma_h}^{\,n+1}
		:=
		-\frac{1}{\tau}
		(-\Delta_{\Gamma_h})^{-1}
		(\phi_h^{n+1}-\phi_h^n)
		\in \mathcal S_{\Gamma_h}^0 .
	\end{equation*}
By the definition of \(\mathring{\mu}_h^{n+1}\), for any
\(\eta_h^0\in S_{\Omega_h}^0\), we have
	\[
	\begin{aligned}
		(\nabla \mathring{\mu}_h^{\,n+1},\nabla\eta_h^0)_{\Omega_h}
		&=
		-\frac{1}{\tau}
		\left(
		\nabla(-\Delta_{\Omega_h})^{-1}
		(\phi_h^{n+1}-\phi_h^n),
		\nabla\eta_h^0
		\right)_{\Omega_h}  \\
		&=
		-\frac{1}{\tau}
		\left(
		\phi_h^{n+1}-\phi_h^n,
		\eta_h^0
		\right)_{Q,\Omega_h},
	\end{aligned}
	\]
	where in the last equality the definition of
	\((-\Delta_{\Omega_h})^{-1}\) is used. Hence
	\begin{equation*}
		\left(
		\frac{\phi_h^{n+1}-\phi_h^n}{\tau},
		\eta_h^0
		\right)_{Q,\Omega_h}
		+
		(\nabla \mathring{\mu}_h^{\,n+1},\nabla\eta_h^0)_{\Omega_h}
		=0,
		\qquad
		\forall\,\eta_h^0\in \mathcal S_{\Omega_h}^0 .
	\end{equation*}
	For arbitrary \(\eta_h\in \mathcal S_{h}\), it can be decomposed as
	\[
	\eta_h=\eta_h^0+\overline{\eta}_h,
	\qquad
	\eta_h^0:=\eta_h-\overline{\eta}_h\in \mathcal S_{\Omega_h}^0,
	\qquad
	\overline{\eta}_h
	:=
	\frac{(\eta_h,1)_{Q,\Omega_h}}{(1,1)_{Q,\Omega_h}} .
	\]
Therefore, it is easy to get
	\begin{equation}
		\left(
		\frac{\phi_h^{n+1}-\phi_h^n}{\tau},
		\eta_h
		\right)_{Q,\Omega_h}
		+
		(\nabla \mathring{\mu}_h^{\,n+1},\nabla\eta_h)_{\Omega_h}
		=0,
		\qquad
		\forall\,\eta_h\in \mathcal S_h.
		\label{eq:bulk-all-test-mu-identity}
	\end{equation}
Similarly, we obtain
\begin{equation}
	\left(
	\frac{\phi_h^{n+1}-\phi_h^n}{\tau},
	\xi_h
	\right)_{Q,\Gamma_h}
	+
	(\nabla_{\Gamma_h} \mathring{\mu}_{\Gamma_h}^{\,n+1},
	\nabla_{\Gamma_h}\xi_h)_{\Gamma_h}
	=0,
	\qquad
	\forall\,\xi_h\in \mathcal S_h^{\Gamma}.
	\label{eq:surface-all-test-mu-identity}
\end{equation}

It remains to choose suitable additive constants for the two zero-mean
chemical potentials so that \eqref{eq:full3} is satisfied. Define the linear functional
\(\mathcal G_h:\mathcal S_h\to\mathbb R\) by
\begin{align*}
	\mathcal G_h(v_h)
	:={}&
	\varepsilon
	(\nabla\phi_h^{n+1},\nabla v_h)_{\Omega_h}
	+
	\delta
	(\nabla_{\Gamma_h}\phi_h^{n+1},
	\nabla_{\Gamma_h}v_h)_{\Gamma_h}+
	\frac{1}{\varepsilon}
	\left(
	\ln(1+\phi_h^{n+1})
	-
	\ln(1-\phi_h^{n+1})
	-
	\theta_0\phi_h^n,
	v_h
	\right)_{Q,\Omega_h}
	\nonumber\\
	&+
	\frac{1}{\delta}
	\left(
	\ln(1+\phi_h^{n+1})
	-
	\ln(1-\phi_h^{n+1})
	-
	\theta_0\phi_h^n,
	v_h
	\right)_{Q,\Gamma_h}.
\end{align*}
Then the stationary condition \eqref{sta_1}, together with
the definition of \(\mathring{\mu}_h^{n+1}\) and \(\mathring{\mu}_{\Gamma_h}^{n+1}\),
implies
\[
\mathcal G_h(\varphi_h)
=
(\mathring{\mu}_h^{\,n+1},\varphi_h)_{Q,\Omega_h}
+
(\mathring{\mu}_{\Gamma_h}^{\,n+1},\varphi_h)_{Q,\Gamma_h},
\qquad \forall\,\varphi_h\in \mathcal H_h^0.
\]
Consequently, the linear functional
\[
\mathcal L_h(v_h)
:=
\mathcal G_h(v_h)
-
(\mathring{\mu}_h^{\,n+1},v_h)_{Q,\Omega_h}
-
(\mathring{\mu}_{\Gamma_h}^{\,n+1},v_h)_{Q,\Gamma_h}
\]
vanishes on \(\mathcal H_h^0\). By Lemma~\ref{lem:quotient-functional-en}, there exist
unique constants \(C_{\Omega_h},C_{\Gamma_h}\in\mathbb R\) such that
\[
\mathcal L_h(v_h)
=
C_{\Omega_h}(v_h,1)_{Q,\Omega_h}
+
C_{\Gamma_h}(v_h,1)_{Q,\Gamma_h},
\qquad \forall\,v_h\in \mathcal S_h.
\]
Now define the full chemical potentials by
\[
\mu_h^{n+1}
:=
\mathring{\mu}_h^{\,n+1}+C_{\Omega_h},
\qquad
\mu_{\Gamma_h}^{n+1}
:=
\mathring{\mu}_{\Gamma_h}^{\,n+1}+C_{\Gamma_h} .
\]
Then, for every \(v_h\in \mathcal S_h\),
\[
\begin{aligned}
	\mathcal G_h(v_h)
	&=
	(\mathring{\mu}_h^{\,n+1},v_h)_{Q,\Omega_h}
	+
	(\mathring{\mu}_{\Gamma_h}^{\,n+1},v_h)_{Q,\Gamma_h}
	+
	\mathcal L_h(v_h)
	\\
	&=
	(\mu_h^{n+1},v_h)_{Q,\Omega_h}
	+
	(\mu_{\Gamma_h}^{n+1},v_h)_{Q,\Gamma_h}.
\end{aligned}
\]
By the definition of \(\mathcal G_h\), this is exactly \eqref{eq:full3}.
Moreover, adding constants to
\(\mathring{\mu}_h^{\,n+1}\) and
\(\mathring{\mu}_{\Gamma_h}^{\,n+1}\) does not change their gradients.
Therefore, by \eqref{eq:bulk-all-test-mu-identity} and
\eqref{eq:surface-all-test-mu-identity},
\eqref{eq:full1} and \eqref{eq:full2} remain valid. Hence
\eqref{eq:full1}--\eqref{eq:full3} hold, and the statement (i) is true.
\end{proof}
	
	\begin{lemma}
		\label{prop:strict-convexity-en}
		The functional \(J_h\) is
		strictly convex over the admissible set \(\mathcal A_h\).
	\end{lemma}
	
\begin{proof}
	
	Fix \(\psi_h\in\mathcal A_h\). Let \(\varphi_h\in \mathcal H_h^0\) be arbitrary. For
	sufficiently small \(|s|\), we have \(\psi_h+s \varphi_h\in\mathcal A_h\). The second
	variation of \(J_h\) at \(\psi_h\) in the direction \(\varphi_h\) is
	\begin{align*}
		\left.
		\frac{\mathrm d^2}{\mathrm ds^2}
		J_h(\psi_h+s \varphi_h)
		\right|_{s=0}
		={}&
		\frac{1}{\tau}
		\|\varphi_h\|_{-1,Q,\Omega_h}^2
		+
		\frac{1}{\tau}
		\|\varphi_h\|_{-1,Q,\Gamma_h}^2+
		\varepsilon
		\|\nabla \varphi_h\|_{\Omega_h}^2
		+
		\delta
		\|\nabla_{\Gamma_h}\varphi_h\|_{\Gamma_h}^2
		\\
		&+
		\frac{1}{\varepsilon}
		\left(
		L''(\psi_h)\varphi_h,\varphi_h
		\right)_{Q,\Omega_h}
		+
		\frac{1}{\delta}
		\left(
		L''(\psi_h)\varphi_h,\varphi_h
		\right)_{Q,\Gamma_h},
	\end{align*}
	where
	\[
	L(c)=(1+c)\ln(1+c)+(1-c)\ln(1-c),
	\qquad
	L''(c)=\frac{2}{1-c^2}>0,
	\quad -1<c<1 .
	\]
Since \(\psi_h\in\mathcal A_h\) implies
\(\|\psi_h\|_{L^\infty}<1\), the above expression shows that the second variation is nonnegative and vanishes if and only if \(\varphi_h=0\).
\end{proof}

Below, we list two lemmas taken from the literature~\cite{YuanChenWangWiseZhang2022}, which will be used to prove unique solvability and positivity preservation of the mass-lumped finite element scheme.

\begin{lemma}
	\label{lem:inverse-Linfty-en}
	Let \(\zeta_1,\zeta_2\in \mathcal S_h\) satisfy
	\(\zeta_1-\zeta_2\in \mathcal S_{\Omega_h}^{0},\,
	\|\zeta_i\|_{L^\infty(\Omega_h)}\le 1, i=1,2.
	\)
	Then there exists a constant \(C_{D_\Omega}>0\), independent of \(h\), such that
	\[
	\left\|(-\Delta_{\Omega_h})^{-1}(\zeta_1-\zeta_2)\right\|_{L^\infty(\Omega_h)} \le C_{D_{\Omega_h}}.
	\]
	Similarly, if \(f,g\in \mathcal S_h^\Gamma\) satisfy
	\(
	f-g\in \mathcal S_{\Gamma_h}^{0},\,
	\|f\|_{L^\infty(\Gamma_h)},\,\|g\|_{L^\infty(\Gamma_h)}\le 1,
	\)
	then there exists a constant \(C_{D_\Gamma}>0\), independent of \(h\), such that
	\[
	\left\|(-\Delta_{\Gamma_h})^{-1}(f-g)\right\|_{L^\infty(\Gamma_h)} \le C_{D_{\Gamma_h}}.
	\]
\end{lemma}

\begin{lemma}
	\label{lem:basis-gradient-estimate-en}
Let \(\phi_h\in\mathcal S_h\), and let \(D_j\) be the set of elements containing the node \(P_j\), then
	\begin{equation*}
		\left|
		(\nabla\phi_h,\nabla\chi_j)_{\Omega_h}
		\right|
		\le
		\sum_{K\in D_j}
		\frac{h_{K}^2}{2|K|}
		\sum_{\ell=1}^{3}
		|\phi_h(P_{K,\ell})|,
	\end{equation*}
	where \(P_{K,\ell}\), \(\ell=1,2,3\).
	Similarly, if \(P_j\in\Gamma_h\), then
	\begin{equation*}
		\left|
		(\nabla_{\Gamma_h}\phi_h,\nabla_{\Gamma_h}\chi_j)_{\Gamma_h}
		\right|
		\le
		\sum_{e\subset\Gamma_h,\;P_j\in e}
		\frac{1}{|e|}
		\sum_{\ell=1}^{2}
		|\phi_h(P_{e,\ell})|,
	\end{equation*}
	where \(P_{e,\ell}\), \(\ell=1,2\).
\end{lemma}

\begin{theorem}
	\label{thm:unique-solvability-positivity-en}
	Let \(\phi_h^n\in \mathcal S_h\) satisfy
	\(\|\phi_h^n\|_{L^\infty(\Omega_h)}<1\). Then the fully discrete scheme
	\eqref{eq:full1}--\eqref{eq:full3} admits a unique solution
	\[
	(\phi_h^{n+1},\mu_h^{n+1},\mu_{\Gamma_h}^{n+1})
	\in \mathcal S_h\times \mathcal S_h\times \mathcal S_h^\Gamma .
	\]
	Moreover, the solution satisfies
	\(\phi_h^{n+1}\in\mathcal A_h\), and
	\(\phi_h^{n+1}\) is the unique minimizer of \(J_h\) over \(\mathcal A_h\), namely,
	\[
	\phi_h^{n+1}
	=
	\operatorname*{arg\,min}_{\psi_h\in\mathcal A_h}J_h(\psi_h).
	\]
\end{theorem}

\begin{proof}
	For \(\kappa\in(0,1/2)\), define
	\begin{align*}
		\mathcal A_{h,\kappa}
		:=
		\Bigl\{
		\psi_h\in \mathcal S_h:\;
		-1+\kappa\le \psi_h\le 1-\kappa,\quad
		(\psi_h-\phi_h^n,1)_{Q,\Omega_h}=0,
		\quad
		(\psi_h-\phi_h^n,1)_{Q,\Gamma_h}=0
		\Bigr\}.
	\end{align*}
	Since \(\phi_h^n \in A_h \) ,
	\(\mathcal A_{h,\kappa}\neq\emptyset\) for sufficiently small \(\kappa>0\).
Moreover, \(\mathcal A_{h,\kappa}\) is a compact and convex subset of \(\mathcal S_h\). By the strict
	convexity of \(J_h\), there exists a unique minimizer
	\(\phi_{h,\kappa}^\star\in \mathcal A_{h,\kappa}\).
	
	We next prove that, for sufficiently small \(\kappa\),
	\(\phi_{h,\kappa}^{\star}\) cannot attain the bound. Fix $\kappa \in(0,1 / 2)$. Suppose that the minimizer \(\phi_{h,\kappa}^{\star}\in\mathcal A_{h,\kappa}\)
	lies on the boundary of \(\mathcal A_{h,\kappa}\), that is,
$
	\|\phi_{h,\kappa}^{\star}\|_{L^\infty(\Omega_h)}=1-\kappa .
	$
	Without loss of generality, assume that \(\phi_{h,\kappa}^{\star}\) attains its minimum at \(P_{i_0}\), namely
	$
	\phi_{h,\kappa}^{\star}(P_{i_0})=-1+\kappa .
	$
	For any admissible direction $\varphi_h \in \mathcal{H}_h^0$, the first variation is
	\begin{align}
		\left.
		\frac{\mathrm d}{\mathrm ds}
		J_h(\phi_{h,\kappa}^{\star}+s\varphi_h)
		\right|_{s=0}
		={}&
		\frac{1}{\tau}
		(\phi_{h,\kappa}^{\star}-\phi_h^n,\varphi_h)_{-1,Q,\Omega_h}
		+
		\frac{1}{\tau}
		(\phi_{h,\kappa}^{\star}-\phi_h^n,\varphi_h)_{-1,Q,\Gamma_h}
		+
		\varepsilon
		(\nabla\phi_{h,\kappa}^{\star},\nabla \varphi_h)_{\Omega_h}\nonumber\\
		&+
		\delta
		(\nabla_{\Gamma_h}\phi_{h,\kappa}^{\star},
		\nabla_{\Gamma_h}\varphi_h)_{\Gamma_h}
		+
		\frac1\varepsilon
		(L'(\phi_{h,\kappa}^{\star}),\varphi_h)_{Q,\Omega_h}
		+
		\frac1\delta
		(L'(\phi_{h,\kappa}^{\star}),\varphi_h)_{Q,\Gamma_h}
		\nonumber\\
		&-
		\frac{\theta_0}{\varepsilon}
		(\phi_h^n,\varphi_h)_{Q,\Omega_h}
		-
		\frac{\theta_0}{\delta}
		(\phi_h^n,\varphi_h)_{Q,\Gamma_h}.
		\label{eq:first-variation-compact}
	\end{align}
	
For the fixed mesh, take
$0<\kappa<\frac{1-\|\phi_h^n\|_{L^\infty(\Omega_h)}}{2}$ and set
$
\varphi_h:=\phi_h^n-\phi_{h,\kappa}^{\star}.$
By the two mass constraints, we have
$
(\varphi_h,1)_{Q,\Omega_h}=0,
(\varphi_h,1)_{Q,\Gamma_h}=0,
$
and hence $\varphi_h\in\mathcal H_h^0$.
Since $\|\phi_h^n\|_{L^\infty(\Omega_h)}<1-\kappa$, we have
$\phi_h^n\in\mathcal A_{h,\kappa}$. Thus, for $0\le s\le1$,
$
\phi_{h,\kappa}^{\star}+s\varphi_h
=(1-s)\phi_{h,\kappa}^{\star}+s\phi_h^n
\in\mathcal A_{h,\kappa}.$
For each nodal basis function $\chi_i$, define
\[
\omega_{i,\Omega_h}:=(\chi_i,1)_{Q,\Omega_h},
\qquad
\omega_{i,\Gamma_h}:=(\chi_i,1)_{Q,\Gamma_h}.
\]
Here $\omega_{i,\Omega_h}>0$ for every node, and
$\omega_{i,\Gamma_h}=0$ at interior nodes. We estimate each term in \eqref{eq:first-variation-compact} as follows.
The two $H^{-1}$ terms satisfy
\begin{align*}
&\frac1\tau
(\phi_{h,\kappa}^{\star}-\phi_h^n,\varphi_h)_{-1,Q,\Omega_h}=-\frac1\tau
(\phi_{h,\kappa}^{\star}-\phi_h^n,
\phi_{h,\kappa}^{\star}-\phi_h^n)_{-1,Q,\Omega_h}=-\frac1\tau
\|\phi_{h,\kappa}^{\star}-\phi_h^n\|_{-1,Q,\Omega_h}^2\le0,\\
&\frac1\tau
(\phi_{h,\kappa}^{\star}-\phi_h^n,\varphi_h)_{-1,Q,\Gamma_h}=-\frac1\tau
(\phi_{h,\kappa}^{\star}-\phi_h^n,
\phi_{h,\kappa}^{\star}-\phi_h^n)_{-1,Q,\Gamma_h}=-\frac1\tau
\|\phi_{h,\kappa}^{\star}-\phi_h^n\|_{-1,Q,\Gamma_h}^2\le0.
\end{align*}
For the gradient terms, we have
\begin{align*}
&\varepsilon
(\nabla\phi_{h,\kappa}^{\star},\nabla\varphi_h)_{\Omega_h}=\varepsilon
(\nabla\phi_{h,\kappa}^{\star},\nabla\phi_h^n)_{\Omega_h}
-\varepsilon\|\nabla\phi_{h,\kappa}^{\star}\|_{\Omega_h}^2=-\varepsilon
\left\|\nabla\phi_{h,\kappa}^{\star}
-\frac12\nabla\phi_h^n\right\|_{\Omega_h}^2
+\frac{\varepsilon}{4}\|\nabla\phi_h^n\|_{\Omega_h}^2\le\frac{\varepsilon}{4}\|\nabla\phi_h^n\|_{\Omega_h}^2.
\end{align*}
Similarly,
\begin{align*}
\delta
(\nabla_{\Gamma_h}\phi_{h,\kappa}^{\star},
\nabla_{\Gamma_h}\varphi_h)_{\Gamma_h}\le\frac{\delta}{4}
\|\nabla_{\Gamma_h}\phi_h^n\|_{\Gamma_h}^2.
\end{align*}
Since $|\phi_h^n(P_i)|<1$ and
$|\phi_{h,\kappa}^{\star}(P_i)|\le1-\kappa<1$, the explicit terms satisfy
\begin{align*}
-\frac{\theta_0}{\varepsilon}
(\phi_h^n,\varphi_h)_{Q,\Omega_h}
-\frac{\theta_0}{\delta}
(\phi_h^n,\varphi_h)_{Q,\Gamma_h}
&=-\theta_0\sum_{i=1}^{N_p}
\left(\frac{\omega_{i,\Omega_h}}{\varepsilon}
+\frac{\omega_{i,\Gamma_h}}{\delta}\right)
\phi_h^n(P_i)
\bigl(\phi_h^n(P_i)-\phi_{h,\kappa}^{\star}(P_i)\bigr)\\
&\le\theta_0\sum_{i=1}^{N_p}
\left(\frac{\omega_{i,\Omega_h}}{\varepsilon}
+\frac{\omega_{i,\Gamma_h}}{\delta}\right)
|\phi_h^n(P_i)|
\bigl(|\phi_h^n(P_i)|+|\phi_{h,\kappa}^{\star}(P_i)|\bigr)\\
&\le2\theta_0\sum_{i=1}^{N_p}
\left(\frac{\omega_{i,\Omega_h}}{\varepsilon}
+\frac{\omega_{i,\Gamma_h}}{\delta}\right)
=2\theta_0\left(\frac{|\Omega_h|}{\varepsilon}
+\frac{|\Gamma_h|}{\delta}\right).
\end{align*}
For the logarithmic terms, the monotonicity of $L'$ gives
\[
\bigl(L'(\phi_{h,\kappa}^{\star}(P_i))-L'(\phi_h^n(P_i))\bigr)
\bigl(\phi_{h,\kappa}^{\star}(P_i)-\phi_h^n(P_i)\bigr)\ge0.
\]
Hence, for every $i\ne i_0$,
$$L'(\phi_{h,\kappa}^{\star}(P_i))\bigl(\phi_h^n(P_{i})-\phi_{h,\kappa}^{\star}(P_{i})\bigr)\le L'(\phi_{h}^{n}(P_i))\bigl(\phi_h^n(P_{i})-\phi_{h,\kappa}^{\star}(P_{i})\bigr)\le 2|L'(\phi_{h}^{n}(P_i))|.
$$
At $P_{i_0}$, since
$\|\phi_h^n\|_{L^\infty(\Omega_h)}<1-\kappa$, we have
$
\phi_h^n(P_{i_0})+1-\kappa>0.
$
Since $\ln(\frac{\kappa}{2-\kappa})<0$, it follows that
\begin{align*}
L'(\phi_{h,\kappa}^{\star}(P_{i_0}))
\bigl(\phi_h^n(P_{i_0})-\phi_{h,\kappa}^{\star}(P_{i_0})\bigr)&=\bigl(\phi_h^n(P_{i_0})+1-\kappa\bigr)
\ln\frac{\kappa}{2-\kappa}\le
\frac{1-\|\phi_h^n\|_{L^\infty(\Omega_h)}}{2}
\ln\frac{\kappa}{2-\kappa}.
\end{align*}
Therefore, the two logarithmic terms satisfy
\begin{align*}
&\frac1\varepsilon
(L'(\phi_{h,\kappa}^{\star}),\varphi_h)_{Q,\Omega_h}
+\frac1\delta
(L'(\phi_{h,\kappa}^{\star}),\varphi_h)_{Q,\Gamma_h}\\
&=
\left(\frac{\omega_{i_0,\Omega_h}}{\varepsilon}
+\frac{\omega_{i_0,\Gamma_h}}{\delta}\right)
L'(\phi_{h,\kappa}^{\star}(P_{i_0}))
\bigl(\phi_h^n(P_{i_0})-\phi_{h,\kappa}^{\star}(P_{i_0})\bigr)+\sum_{\substack{1\le i\le N_p\\i\ne i_0}}
\left(\frac{\omega_{i,\Omega_h}}{\varepsilon}
+\frac{\omega_{i,\Gamma_h}}{\delta}\right)
L'(\phi_{h,\kappa}^{\star}(P_i))
\bigl(\phi_h^n(P_i)-\phi_{h,\kappa}^{\star}(P_i)\bigr)\\
&\le
\left(\frac{\omega_{i_0,\Omega_h}}{\varepsilon}
+\frac{\omega_{i_0,\Gamma_h}}{\delta}\right)
\frac{1-\|\phi_h^n\|_{L^\infty(\Omega_h)}}{2}
\ln\frac{\kappa}{2-\kappa}+2\sum_{\substack{1\le i\le N_p\\i\ne i_0}}
\left(\frac{\omega_{i,\Omega_h}}{\varepsilon}
+\frac{\omega_{i,\Gamma_h}}{\delta}\right)
|L'(\phi_h^n(P_i))|\\
&\le
\left(\frac{\omega_{i_0,\Omega_h}}{\varepsilon}
+\frac{\omega_{i_0,\Gamma_h}}{\delta}\right)
\frac{1-\|\phi_h^n\|_{L^\infty(\Omega_h)}}{2}
\ln\frac{\kappa}{2-\kappa}+2\sum_{i=1}^{N_p}
\left(\frac{\omega_{i,\Omega_h}}{\varepsilon}
+\frac{\omega_{i,\Gamma_h}}{\delta}\right)
|L'(\phi_h^n(P_i))|.
\end{align*}
Combining the above estimates in \eqref{eq:first-variation-compact}, we obtain
\begin{align*}
\left.\frac{\mathrm d}{\mathrm ds}
J_h(\phi_{h,\kappa}^{\star}+s\varphi_h)\right|_{s=0}\le C+
\left(\frac{\omega_{i_0,\Omega_h}}{\varepsilon}
+\frac{\omega_{i_0,\Gamma_h}}{\delta}\right)
\frac{1-\|\phi_h^n\|_{L^\infty(\Omega_h)}}{2}
\ln\frac{\kappa}{2-\kappa},
\end{align*}
where
\begin{align*}
C:={}&\frac{\varepsilon}{4}\|\nabla\phi_h^n\|_{\Omega_h}^2
+\frac{\delta}{4}\|\nabla_{\Gamma_h}\phi_h^n\|_{\Gamma_h}^2+2\theta_0\left(\frac{|\Omega_h|}{\varepsilon}
+\frac{|\Gamma_h|}{\delta}\right)+2\sum_{i=1}^{N_p}
\left(\frac{\omega_{i,\Omega_h}}{\varepsilon}
+\frac{\omega_{i,\Gamma_h}}{\delta}\right)
|L'(\phi_h^n(P_i))|.
\end{align*}
For fixed $h$, $C$ is finite and independent of $\kappa$. Since $\ln\frac{\kappa}{2-\kappa}\to-\infty$ as $\kappa\to0^+$,
the upper bound for the first variation is negative for sufficiently small
$\kappa$. This contradicts the minimality of $\phi_{h,\kappa}^{\star}$.
The case where $\phi_{h,\kappa}^{\star}$ attains the upper bound
$1-\kappa$ can be treated similarly.
\par
	Therefore, for sufficiently small \(\kappa\),
	\(\phi_{h,\kappa}^{\star}\) is an interior point of
	\(\mathcal A_{h,\kappa}\), namely
	\[
	-1+\kappa
	<
	\phi_{h,\kappa}^{\star}(P_i)
	<
	1-\kappa
	\qquad
	\text{for every node }P_i.
	\]
	Set \(\phi_h^{n+1}:=\phi_{h,\kappa}^{\star}\). Then
	\[
	\phi_h^{n+1}\in\mathcal A_h,
	\qquad
	-1<\phi_h^{n+1}(P_i)<1\qquad
	\text{for every node }P_i.
	\]
By Lemma~\ref{prop:equivalence-en}, there exist
	\[
	\mu_h^{n+1}\in\mathcal S_h,
	\qquad
	\mu_{\Gamma_h}^{n+1}\in\mathcal S_h^\Gamma,
	\]
	such that
	\[
	(\phi_h^{n+1},\mu_h^{n+1},\mu_{\Gamma_h}^{n+1}) \in \mathcal S_h\times \mathcal S_h\times \mathcal S_h^\Gamma
	\]
	satisfies \eqref{eq:full1}--\eqref{eq:full3}. This proves the existence of a
	solution. Finally, the strict convexity of \(J_h\) gives the uniqueness of
	\(\phi_h^{n+1}\), and the uniqueness of the corresponding chemical potentials follows from Lemma~\ref{prop:equivalence-en}. Therefore, the fully discrete scheme admits
	a unique solution.
\end{proof}

	\subsection{Discrete energy stability}
	
	We next prove the unconditional energy stability of the fully discrete scheme.
	For any \(\phi_h\in \mathcal S_h\) with
	nodal values in \((-1,1)\), define the discrete free energy by
	\begin{align*}
		E(\phi_h)
		&:=
		\frac{1}{\varepsilon}\bigl(L(\phi_h),1\bigr)_{Q,\Omega_h}
		+
		\frac{1}{\delta}\bigl(L(\phi_h),1\bigr)_{Q,\Gamma_h}
		+
		\frac{\varepsilon}{2}\|\nabla \phi_h\|_{\Omega_h}^2
		+
		\frac{\delta}{2}\|\nabla_{\Gamma_h}\phi_h\|_{\Gamma_h}^2
		-
		\frac{\theta_0}{2\varepsilon}\|\phi_h\|_{Q,\Omega_h}^2
		-
		\frac{\theta_0}{2\delta}\|\phi_h\|_{Q,\Gamma_h}^2 .
	\end{align*}
	
	\begin{theorem}
		\label{thm:energy-stability-en}
		Let
$
		(\phi_h^{n+1},\mu_h^{n+1},\mu_{\Gamma_h}^{n+1})
$
		be the solution of the fully discrete scheme
		\eqref{eq:full1}--\eqref{eq:full3}. Then, for any time step
		$\tau>0$ and every $n\ge 0$, the following energy inequality holds:
		\begin{equation*}
			E(\phi_h^{n+1})-E(\phi_h^n)
			+\tau\|\nabla\mu_h^{n+1}\|_{\Omega_h}^2
			+\tau\|\nabla_{\Gamma_h}\mu_{\Gamma_h}^{n+1}\|_{\Gamma_h}^2
			\le 0 .
		\end{equation*}
		Consequently,
		\begin{equation*}
			E(\phi_h^{n+1})\le E(\phi_h^n).
		\end{equation*}
		Thus the fully discrete scheme is unconditionally energy stable.
	\end{theorem}
	
	\begin{proof}
 Taking \(\eta_h=\tau\mu_h^{n+1}\) in \eqref{eq:full1} leads to
		\begin{equation*}
			(\phi_h^{n+1}-\phi_h^n,\mu_h^{n+1})_{Q,\Omega_h}
			+
			\tau\|\nabla\mu_h^{n+1}\|_{\Omega_h}^2
			=0 .
		\end{equation*}
		Similarly, taking \(\xi_h=\tau\mu_{\Gamma_h}^{n+1}\) in \eqref{eq:full2} gives
		\begin{equation*}
			(\phi_h^{n+1}-\phi_h^n,\mu_{\Gamma_h}^{n+1})_{Q,\Gamma_h}
			+
			\tau\|\nabla_{\Gamma_h}\mu_{\Gamma_h}^{n+1}\|_{\Gamma_h}^2
			=0 .
		\end{equation*}
In \eqref{eq:full3}, let \(w_h=\phi_h^{n+1}-\phi_h^n\), then we get
		\begin{align*}
			&(\mu_h^{n+1},\phi_h^{n+1}-\phi_h^n)_{Q,\Omega_h}
			+
			(\mu_{\Gamma_h}^{n+1},\phi_h^{n+1}-\phi_h^n)_{Q,\Gamma_h}
			\nonumber\\
			&=
			\varepsilon
			(\nabla\phi_h^{n+1},
			\nabla(\phi_h^{n+1}-\phi_h^n))_{\Omega_h}
			+
			\delta
			(\nabla_{\Gamma_h}\phi_h^{n+1},
			\nabla_{\Gamma_h}(\phi_h^{n+1}-\phi_h^n))_{\Gamma_h}
			+
			\frac{1}{\varepsilon}
			\bigl(L'(\phi_h^{n+1}),
			\phi_h^{n+1}-\phi_h^n\bigr)_{Q,\Omega_h}			\nonumber\\
			&\quad
			+
			\frac{1}{\delta}
			\bigl(L'(\phi_h^{n+1}),
			\phi_h^{n+1}-\phi_h^n\bigr)_{Q,\Gamma_h}
			-
			\frac{\theta_0}{\varepsilon}
			(\phi_h^n,\phi_h^{n+1}-\phi_h^n)_{Q,\Omega_h}
			-
			\frac{\theta_0}{\delta}
			(\phi_h^n,\phi_h^{n+1}-\phi_h^n)_{Q,\Gamma_h}.
		\end{align*}
		Combining the above equations, we arrive at
		\begin{align}
			&-\tau\|\nabla\mu_h^{n+1}\|_{\Omega_h}^2
			-\tau\|\nabla_{\Gamma_h}\mu_{\Gamma_h}^{n+1}\|_{\Gamma_h}^2
			\nonumber\\
			&=
			\varepsilon
			(\nabla\phi_h^{n+1},
			\nabla(\phi_h^{n+1}-\phi_h^n))_{\Omega_h}
			+
			\delta
			(\nabla_{\Gamma_h}\phi_h^{n+1},
			\nabla_{\Gamma_h}(\phi_h^{n+1}-\phi_h^n))_{\Gamma_h}
			+
			\frac{1}{\varepsilon}
			\bigl(L'(\phi_h^{n+1}),
			\phi_h^{n+1}-\phi_h^n\bigr)_{Q,\Omega_h}			\nonumber\\
			&\quad
			+
			\frac{1}{\delta}
			\bigl(L'(\phi_h^{n+1}),
			\phi_h^{n+1}-\phi_h^n\bigr)_{Q,\Gamma_h}
			-
			\frac{\theta_0}{\varepsilon}
			(\phi_h^n,\phi_h^{n+1}-\phi_h^n)_{Q,\Omega_h}
			-
			\frac{\theta_0}{\delta}
			(\phi_h^n,\phi_h^{n+1}-\phi_h^n)_{Q,\Gamma_h}.
			\label{eq:energyid-en}
		\end{align}
		
 We now estimate the right-hand side of \eqref{eq:energyid-en} term by term. 
			 It is obvious to get 
		\begin{align*}
			&\varepsilon
			(\nabla\phi_h^{n+1},
			\nabla(\phi_h^{n+1}-\phi_h^n))_{\Omega_h} =
			\frac{\varepsilon}{2}
			\left(
			\|\nabla\phi_h^{n+1}\|_{\Omega_h}^2
			-
			\|\nabla\phi_h^n\|_{\Omega_h}^2
			+
			\|\nabla(\phi_h^{n+1}-\phi_h^n)\|_{\Omega_h}^2
			\right),
		\end{align*}
		and
		\begin{align*}
			&\delta
			(\nabla_{\Gamma_h}\phi_h^{n+1},
			\nabla_{\Gamma_h}(\phi_h^{n+1}-\phi_h^n))_{\Gamma_h}=
			\frac{\delta}{2}
			\left(
			\|\nabla_{\Gamma_h}\phi_h^{n+1}\|_{\Gamma_h}^2
			-
			\|\nabla_{\Gamma_h}\phi_h^n\|_{\Gamma_h}^2
			+
			\|\nabla_{\Gamma_h}(\phi_h^{n+1}-\phi_h^n)\|_{\Gamma_h}^2
			\right).
		\end{align*}
Using the convexity of \(L\), we obtain
		\begin{align*}
			\bigl(L'(\phi_h^{n+1}),
			\phi_h^{n+1}-\phi_h^n\bigr)_{Q,\Omega_h}
			&\ge
			\bigl(L(\phi_h^{n+1})-L(\phi_h^n),1\bigr)_{Q,\Omega_h},
			\\
			\bigl(L'(\phi_h^{n+1}),
			\phi_h^{n+1}-\phi_h^n\bigr)_{Q,\Gamma_h}
			&\ge
			\bigl(L(\phi_h^{n+1})-L(\phi_h^n),1\bigr)_{Q,\Gamma_h}.
		\end{align*}
For the explicitly treated concave terms, we have 
		\begin{align*}
			&-\frac{\theta_0}{\varepsilon}
			(\phi_h^n,\phi_h^{n+1}-\phi_h^n)_{Q,\Omega_h} =
			-\frac{\theta_0}{2\varepsilon}
			\left(
			\|\phi_h^{n+1}\|_{Q,\Omega_h}^2
			-
			\|\phi_h^n\|_{Q,\Omega_h}^2
			-
			\|\phi_h^{n+1}-\phi_h^n\|_{Q,\Omega_h}^2
			\right),
		\end{align*}
		and
		\begin{align*}
			&-\frac{\theta_0}{\delta}
			(\phi_h^n,\phi_h^{n+1}-\phi_h^n)_{Q,\Gamma_h} =
			-\frac{\theta_0}{2\delta}
			\left(
			\|\phi_h^{n+1}\|_{Q,\Gamma_h}^2
			-
			\|\phi_h^n\|_{Q,\Gamma_h}^2
			-
			\|\phi_h^{n+1}-\phi_h^n\|_{Q,\Gamma_h}^2
			\right).
		\end{align*}
		
		Substituting the above equations and inequalities into
		\eqref{eq:energyid-en} and collecting the terms in the definition of
		$E(\phi_h)$, we obtain the estimate
		\begin{align*}
			&E(\phi_h^{n+1})-E(\phi_h^n)
			+
			\tau\|\nabla\mu_h^{n+1}\|_{\Omega_h}^2
			+
			\tau\|\nabla_{\Gamma_h}\mu_{\Gamma_h}^{n+1}\|_{\Gamma_h}^2
			+
			\frac{\varepsilon}{2}
			\|\nabla(\phi_h^{n+1}-\phi_h^n)\|_{\Omega_h}^2
			+
			\frac{\delta}{2}
			\|\nabla_{\Gamma_h}(\phi_h^{n+1}-\phi_h^n)\|_{\Gamma_h}^2
			\nonumber\\
			&\quad
			+
			\frac{\theta_0}{2\varepsilon}
			\|\phi_h^{n+1}-\phi_h^n\|_{Q,\Omega_h}^2
			+
			\frac{\theta_0}{2\delta}
			\|\phi_h^{n+1}-\phi_h^n\|_{Q,\Gamma_h}^2
			\le 0 .
		\end{align*}
This completes the proof.
	\end{proof}
	\subsection{Error estimate}
	\label{sec:error-estimate}

In this subsection, we establish an error estimate for the fully discrete
solution in the bulk and surface $H^{-1}$ norms, since these norms are essentially consistent
with the mass conservation and $H^{-1}$ gradient flow structure of the
Liu--Wu model described by Garcke and Knopf~\cite{GarckeKnopf2020}.

\subsubsection{Ritz projection and defect terms}
\label{subsec:consistency-defects}

For a smooth function \(\psi\in \mathcal V\), we define the
mass conserving Ritz map \(R_h:\mathcal V\to \mathcal S_h\) as follows.
Let
\[
\mathcal H_h(\psi)
:=
\left\{
v_h\in \mathcal S_h:
(v_h,1)_{Q,\Omega_h}=(\psi,1)_\Omega,\,
(v_h,1)_{Q,\Gamma_h}=(\psi,1)_\Gamma
\right\}.
\]
Then \(R_h\psi\in \mathcal H_h(\psi)\) is determined by
\begin{align}
	\mathcal B_h(R_h\psi,\varphi_h)
	&=
	\mathcal B(\psi,\varphi_h^\ell),
	\qquad \forall\,\varphi_h\in \mathcal H_h^0 .
	\label{eq:ritz-defect-orth}
\end{align}
Here \(\varphi_h^\ell\) denotes the lift introduced in
Section~\ref{subsec:some-notation}, and
\begin{align*}
	\mathcal B_h(u_h,v_h)
	&:=
	\varepsilon(\nabla u_h,\nabla v_h)_{\Omega_h}
	+
	\delta(\nabla_{\Gamma_h}u_h,\nabla_{\Gamma_h}v_h)_{\Gamma_h}
	+
	(u_h,v_h)_{Q,\Omega_h}
	+
	(u_h,v_h)_{Q,\Gamma_h},
	\\
	\mathcal B(u,v)
	&:=
	\varepsilon(\nabla u,\nabla v)_\Omega
	+
	\delta(\nabla_\Gamma u,\nabla_\Gamma v)_\Gamma
	+
	(u,v)_\Omega
	+
	(u,v)_\Gamma .
\end{align*}
 For any \(p_h\in\mathcal H_h(\psi)\), we have
$
\mathcal H_h(\psi)=p_h+\mathcal H_h^0.
$
Since \(\mathcal B_h(\cdot,\cdot)\) is continuous and coercive on
\(\mathcal H_h^0\), the Lax--Milgram theorem implies that the
mass conserving Ritz map \(R_h\psi\) exists and is unique. 
We also introduce the elliptic Ritz maps
\[
\Pi_{\Omega_h}:H^1(\Omega)\to \mathcal S_h,
\qquad
\Pi_{\Gamma_h}:H^1(\Gamma)\to \mathcal S_h^\Gamma
\]
for the bulk and surface chemical potentials. For \(q\in H^1(\Omega)\) and
\(q_\Gamma\in H^1(\Gamma)\), they are defined by
\begin{align}
	(\nabla \Pi_{\Omega_h} q,\nabla v_{\Omega_h})_{\Omega_h}
	+
	(\Pi_{\Omega_h} q,v_{\Omega_h})_{Q,\Omega_h}
	&=
	(\nabla q,\nabla v_{\Omega_h}^\ell)_\Omega
	+
	(q,v_{\Omega_h}^\ell)_\Omega,
	\qquad \forall\,v_{\Omega_h}\in \mathcal S_h,
	\label{eq:bulk-chemical-proj}\\
	(\nabla_{\Gamma_h}\Pi_{\Gamma_h} q_\Gamma,
	\nabla_{\Gamma_h} v_{\Gamma_h})_{\Gamma_h}
	+
	(\Pi_{\Gamma_h} q_\Gamma,v_{\Gamma_h})_{Q,\Gamma_h}
	&=
	(\nabla_\Gamma q_\Gamma,
	\nabla_\Gamma v_{\Gamma_h}^\ell)_\Gamma
	+
	(q_\Gamma,v_{\Gamma_h}^\ell)_\Gamma,
	\qquad \forall\,v_{\Gamma_h}\in \mathcal S_h^\Gamma .
	\label{eq:surface-chemical-proj}
\end{align}

Since the exact solution is defined on \((\Omega,\Gamma)\), whereas the fully
discrete scheme is posed on \((\Omega_h,\Gamma_h)\), we insert the corresponding
discrete Ritz projections into the scheme. For \(t_n=n\tau\), set
\[
\widehat\phi_h^n:=R_h\phi(t_n),\qquad
\widehat\mu_h^n:=\Pi_{\Omega_h}\mu(t_n),\qquad
\widehat\mu_{\Gamma_h}^n:=\Pi_{\Gamma_h}\mu_\Gamma(t_n).
\]
The defect terms are then defined by
\begin{align}
	\mathcal D_\Omega^{n+1}(v_{\Omega_h})
	&:=
	(\delta_\tau\widehat\phi_h^{n+1},v_{\Omega_h})_{Q,\Omega_h}
	+
	(\nabla\widehat\mu_h^{n+1},\nabla v_{\Omega_h})_{\Omega_h},
	\qquad \forall\,v_{\Omega_h}\in S_h,
	\label{eq:def-DOmega}\\
	\mathcal D_\Gamma^{n+1}(v_{\Gamma_h})
	&:=
	(\delta_\tau\widehat\phi_h^{n+1},v_{\Gamma_h})_{Q,\Gamma_h}
	+
	(\nabla_{\Gamma_h}\widehat\mu_{\Gamma_h}^{n+1},
	\nabla_{\Gamma_h} v_{\Gamma_h})_{\Gamma_h},
	\qquad \forall\,v_{\Gamma_h}\in S_h^\Gamma,
	\label{eq:def-DGamma}\\
	\mathcal D_\mu^{n+1}(\varphi_h)
	&:=
	(\widehat\mu_h^{n+1},\varphi_h)_{Q,\Omega_h}
	+
	(\widehat\mu_{\Gamma_h}^{n+1},\varphi_h)_{Q,\Gamma_h}
	-
	\varepsilon(\nabla\widehat\phi_h^{n+1},\nabla \varphi_h)_{\Omega_h}
	-
	\delta(\nabla_{\Gamma_h}\widehat\phi_h^{n+1},
	\nabla_{\Gamma_h}\varphi_h)_{\Gamma_h}	\nonumber\\
	&\quad
	-
	\frac{1}{\varepsilon}
	\bigl(L'(\widehat\phi_h^{n+1})-\theta_0\widehat\phi_h^n,\varphi_h\bigr)_{Q,\Omega_h}
	-
	\frac{1}{\delta}
	\bigl(L'(\widehat\phi_h^{n+1})-\theta_0\widehat\phi_h^n,\varphi_h\bigr)_{Q,\Gamma_h},
	\qquad \forall\,\varphi_h\in S_h,
	\label{eq:def-Dmu}
\end{align}
where
$
\delta_\tau\widehat\phi_h^{n+1}
:=
\frac{\widehat\phi_h^{n+1}-\widehat\phi_h^n}{\tau}.
$

\subsubsection{Estimates of the defect terms}
\label{subsec:auxiliary-error-estimates}

\begin{lemma}
	\label{lem:lift-quadrature-geometry}
	Under the geometric assumptions stated in Section~\ref{subsec:some-notation},
	the following estimates hold for bulk finite element functions
	\(u_h,v_h\in \mathcal S_h\), and for surface finite
	element functions \(u_{\Gamma_h},v_{\Gamma_h}\in \mathcal S_h^\Gamma\).
	\begin{align*}
		\left|
		(u_h,v_h)_{Q,\Omega_h}
		-
		(u_h^\ell,v_h^\ell)_\Omega
		\right|
		&\le
		Ch^2
		\|u_h^\ell\|_{H^1(\Omega)}
		\|v_h^\ell\|_{H^1(\Omega)},\\
		\left|
		(u_{\Gamma_h},v_{\Gamma_h})_{Q,\Gamma_h}
		-
		(u_{\Gamma_h}^\ell,v_{\Gamma_h}^\ell)_\Gamma
		\right|
		&\le
		Ch^2
		\|u_{\Gamma_h}^\ell\|_{H^1(\Gamma)}
		\|v_{\Gamma_h}^\ell\|_{H^1(\Gamma)},
	\end{align*}
	where the constant $C$ is independent of \(h\).
\end{lemma}

These estimates are obtained by combining the geometric consistency of the
bulk--surface mass form
(\cite[Lemma~9]{BullerjahnKovacs2026};
\cite[Lemma~6.2]{KovacsLubich2017} and
\cite[Lemma~6.3]{ElliottRanner2013})
with the quadrature consistency of the \(\mathbb P_1\) lumped mass inner product
(\cite[Lemma~4.2]{YuanChenWangWiseZhang2022}).

\begin{lemma}
	\label{lem:norm-equivalence-poincare}
	Under the geometric assumptions stated in Section~\ref{subsec:some-notation},
	the following norm equivalences and Poincare inequalities hold. First, there exists a constant \(C>0\), independent of
	\(h\), such that
	\begin{align*}
		C^{-1}\|v_h\|_{\Omega_h}
		\le
		\|v_h\|_{Q,\Omega_h}
		\le
		C\|v_h\|_{\Omega_h},
		\qquad
		\forall\,v_h\in \mathcal S_h,\\
		C^{-1}\|v_{\Gamma_h}\|_{\Gamma_h}
		\le
		\|v_{\Gamma_h}\|_{Q,\Gamma_h}
		\le
		C\|v_{\Gamma_h}\|_{\Gamma_h},
		\qquad
		\forall\,v_{\Gamma_h}\in \mathcal S_h^\Gamma.
	\end{align*}
	Moreover, the lift operator induces the following \(h\)-uniform norm equivalences: 
	there exists a constant \(C>0\), independent of \(h\), such that
	\begin{align*}
		C^{-1}\|v_h\|_{H^1(\Omega_h)}
		\le
		\|v_h^\ell\|_{H^1(\Omega)}
		\le
		C\|v_h\|_{H^1(\Omega_h)},
		\qquad
		\forall\,v_h\in \mathcal S_h,\\
		C^{-1}\|v_{\Gamma_h}\|_{H^1(\Gamma_h)}
		\le
		\|v_{\Gamma_h}^\ell\|_{H^1(\Gamma)}
		\le
		C\|v_{\Gamma_h}\|_{H^1(\Gamma_h)},
		\qquad
		\forall\,v_{\Gamma_h}\in \mathcal S_h^\Gamma .
	\end{align*}
	Finally, if \((v_h,1)_{Q,\Omega_h}=0\), then
	\begin{align*}
		\|v_h\|_{\Omega_h}
		\le
		C\|\nabla v_h\|_{\Omega_h},
	\end{align*}
	and if \((v_{\Gamma_h},1)_{Q,\Gamma_h}=0\), then
	\begin{align*}
		\|v_{\Gamma_h}\|_{\Gamma_h}
		\le
		C\|\nabla_{\Gamma_h}v_{\Gamma_h}\|_{\Gamma_h}.
	\end{align*}
\end{lemma}

The norm equivalences follow from the standard equivalence between the exact
and lumped \(L^2\) norms for linear finite elements on shape-regular
triangulations (see \cite[Section~2]{ChatzipantelidisLazarovThomee2012}).
The boundary case follows analogously on boundary edges.
The lift equivalences in Lemma~\ref{lem:norm-equivalence-poincare}
follow from the standard stability of the bulk and surface lifts; see, for
example, \cite[Propositions~4.9 and~4.13]{ElliottRanner2013}.
The bulk estimate follows from the Poincare inequality on $\Omega$
(\cite[Section~5.8.1]{Evans1998}) and the uniform $L^2$ and
gradient-seminorm equivalences of the bulk lift
(\cite[Proposition~4.9]{ElliottRanner2013}), after subtracting the
mean of the lifted function.
The surface estimate follows from the uniform Poincare--Friedrichs inequality
on Lipschitz approximating surfaces
(\cite[Lemma~18]{BonitoDemlowNochetto2020}), whose uniform
norm-equivalence hypothesis follows from 
\cite[Proposition~4.13]{ElliottRanner2013}.
For disconnected boundaries, impose
$(v_{\Gamma_h},1)_{Q,\Gamma_{h,j}}=0$ on each $\Gamma_{h,j}$,
apply the estimate componentwise and combine the resulting estimates over all components to obtain the estimate on 
$\Gamma_h$.

\begin{lemma}
	\label{lem:ritz-projection-error}
	Suppose that \(\psi\), \(q\), and \(q_\Gamma\) are sufficiently smooth.
	Let
	\(R_h\psi\in \mathcal S_h\) be the Ritz	projection defined by
	\eqref{eq:ritz-defect-orth}, and
	\(\Pi_{\Omega_h}q\), \(\Pi_{\Gamma_h}q_\Gamma\) be defined by
	\eqref{eq:bulk-chemical-proj}--\eqref{eq:surface-chemical-proj}. Then
	\begin{align*}
		&\|\psi-(R_h\psi)^\ell\|_{\Omega}
		+
		\|\psi-(R_h\psi)^\ell\|_{\Gamma}
		+
		h\|\nabla(\psi-(R_h\psi)^\ell)\|_{\Omega}
		+
		h\|\nabla_\Gamma(\psi-(R_h\psi)^\ell)\|_{\Gamma}
		\\
		&\qquad\le
		Ch^2
		\left(
		\|\psi\|_{2,\Omega}
		+
		\|\psi\|_{2,\Gamma}
		\right),\\
		&\|q-(\Pi_{\Omega_h} q)^\ell\|_{\Omega}
		+
		h\|\nabla(q-(\Pi_{\Omega_h} q)^\ell)\|_{\Omega}
		\le
		Ch^2\|q\|_{2,\Omega},\\
		&\|q_\Gamma-(\Pi_{\Gamma_h} q_\Gamma)^\ell\|_{\Gamma}
		+
		h\|\nabla_\Gamma(q_\Gamma-(\Pi_{\Gamma_h} q_\Gamma)^\ell)\|_{\Gamma}
		\le
		Ch^2\|q_\Gamma\|_{2,\Gamma}.
	\end{align*}
	The same estimates hold for the corresponding time derivatives, provided the
	exact solution has the required temporal regularity.
\end{lemma}

The estimate for \(R_h\psi\) follows from standard bulk--surface Ritz projection estimates
(\cite[Lemma~8]{BullerjahnKovacs2026};
\cite[Lemmas~3.1 and~3.3]{KovacsLubich2017}), together with the
mass correction. The estimates for \(\Pi_{\Omega_h}q\) and
\(\Pi_{\Gamma_h}q_\Gamma\) follow from the standard elliptic Ritz projection
estimates in the bulk and on the surface
(\cite{Ciarlet1978,BrennerScott2008,DziukElliott2013}).

\begin{lemma}
	\label{lem:ritz-separation}
	Assume that \(\psi\in W^{2,\infty}(\Omega)\),
	\(\psi|_\Gamma\in W^{2,\infty}(\Gamma)\), and
	\begin{equation}
		||\psi||_{L^\infty(\overline{\Omega})}\le 1-\sigma_0,
		\label{sep_eq}
	\end{equation}
	where \(\sigma_0>0\). Then there exists \(h_0>0\) such that, for all
	\(0<h\le h_0\), the following nodal separation estimate holds:
	\[
	|R_h\psi(P_i)|\le 1-\frac{\sigma_0}{2}
	\qquad \text{for every node }P_i.
	\]
\end{lemma}

\begin{proof}
	Let \(I_h\psi\in \mathcal S_h\) be the nodal interpolant defined by
	\[
	I_h\psi(P_i)=\psi(P_i)
	\]
	at all bulk and boundary nodes \(P_i\). Using the inverse inequality, Lemma~\ref{lem:ritz-projection-error}, and the standard interpolation estimate, we obtain
	\[
	\begin{aligned}
		\|(R_h\psi)^\ell-(I_h\psi)^\ell\|_{\infty}
		&\le
		Ch^{-1}
		\|(R_h\psi)^\ell-(I_h\psi)^\ell\|_{\Omega} \\
		&\le
		Ch^{-1}
		\left(
		\|\psi-(R_h\psi)^\ell\|_{\Omega}
		+
		\|\psi-(I_h\psi)^\ell\|_{\Omega}
		\right) \\
		&\le Ch .
	\end{aligned}
	\]
	On the boundary, the same one-dimensional argument gives
	\[
	\begin{aligned}
		\|\gamma(R_h\psi^\ell)-\gamma(I_h\psi^\ell)\|_{\infty}
		&\le
		Ch^{-1/2}
		\left(
		\|\psi-(R_h\psi)^\ell\|_{\Gamma}
		+
		\|\psi-(I_h\psi)^\ell\|_{\Gamma}
		\right)  \\
		&\le Ch^{3/2}
		\le Ch .
	\end{aligned}
	\]
	Consequently,
	\[
	\|(R_h\psi)^\ell-(I_h\psi)^\ell\|_{\infty}
	+
	\|\gamma(R_h\psi^\ell)-\gamma(I_h\psi^\ell)\|_{\infty}
	\le Ch .
	\]
	Since \(I_h\psi\) has the same nodal values as \(\psi\),
	the separation assumption \eqref{sep_eq} yields
	\[
	|I_h\psi(P_i)|
	=
	|\psi(P_i)|
	\le 1-\sigma_0
	\]
	for every bulk and boundary node \(P_i\). Now choose \(h_0>0\) such that the
	above estimates hold for \(0<h\le h_0\) and
	\[
	Ch_0\le \frac{\sigma_0}{2}.
	\]
	Then, for every \(0<h\le h_0\),
	\[
	|R_h\psi(P_i)|
	\le
	|I_h\psi(P_i)|
	+
	|R_h\psi(P_i)-I_h\psi(P_i)|
	\le
	1-\sigma_0+Ch
	\le
	1-\frac{\sigma_0}{2}.
	\]
	This proves the nodal separation property of the Ritz projection.
\end{proof}

\begin{lemma}
	\label{lem:ritz-pairing-consistency}
	Let \(\psi\) be a sufficiently smooth bulk--surface function, and let
	\(q\) and \(q_\Gamma\) be sufficiently smooth bulk and surface functions,
	respectively. Then, for all \(v_h\in \mathcal S_h\) and all
	\(v_{\Gamma_h}\in \mathcal S_h^\Gamma\), it holds that
	\begin{align}
		\left|
		(R_h\psi,v_h)_{Q,\Omega_h}
		-
		(\psi,v_h^\ell)_\Omega
		\right|
		&\le
		Ch^2
		\|\psi\|_{2,\Omega,\Gamma}
		\left(
		\|v_h\|_{\Omega_h}
		+
		\|\nabla v_h\|_{\Omega_h}
		\right),
		\label{eq:Rh-pair-bulk}\\
		\left|
		(R_h\psi,v_{\Gamma_h})_{Q,\Gamma_h}
		-
		(\psi,v_{\Gamma_h}^\ell)_\Gamma
		\right|
		&\le
		Ch^2
		\|\psi\|_{2,\Omega,\Gamma}
		\left(
		\|v_{\Gamma_h}\|_{\Gamma_h}
		+
		\|\nabla_{\Gamma_h}v_{\Gamma_h}\|_{\Gamma_h}
		\right),
		\label{eq:Rh-pair-surface}\\
		\left|
		(\Pi_{\Omega_h} q,v_h)_{Q,\Omega_h}
		-
		(q,v_h^\ell)_\Omega
		\right|
		&\le
		Ch^2
		\|q\|_{2,\Omega}
		\left(
		\|v_h\|_{\Omega_h}
		+
		\|\nabla v_h\|_{\Omega_h}
		\right),
		\label{eq:PiOmega-pair}\\
		\left|
		(\Pi_{\Gamma_h} q_\Gamma,v_{\Gamma_h})_{Q,\Gamma_h}
		-
		(q_\Gamma,v_{\Gamma_h}^\ell)_\Gamma
		\right|
		&\le
		Ch^2
		\|q_\Gamma\|_{2,\Gamma}
		\left(
		\|v_{\Gamma_h}\|_{\Gamma_h}
		+
		\|\nabla_{\Gamma_h}v_{\Gamma_h}\|_{\Gamma_h}
		\right),
		\label{eq:PiGamma-pair}
	\end{align}
	where
	\[
	\|\psi\|_{2,\Omega,\Gamma}:=\|\psi\|_{2,\Omega}+\|\psi\|_{2,\Gamma}.
	\]
	If
	\(
	\|\psi\|_{L^\infty(\overline{\Omega})}\le 1-\sigma_0
	\), then
	for all \(0<h\le h_0\), we have
	\begin{align}
		\left|
		(L'(R_h\psi),v_h)_{Q,\Omega_h}
		-
		(L'(\psi),v_h^\ell)_\Omega
		\right|
		&\le
		Ch^2
		\left(
		\|v_h\|_{\Omega_h}
		+
		\|\nabla v_h\|_{\Omega_h}
		\right),
		\label{eq:L-prime-pair-bulk}\\
		\left|
		(L'(R_h\psi),v_{\Gamma_h})_{Q,\Gamma_h}
		-
		(L'(\psi),v_{\Gamma_h}^\ell)_\Gamma
		\right|
		&\le
		Ch^2
		\left(
		\|v_{\Gamma_h}\|_{\Gamma_h}
		+
		\|\nabla_{\Gamma_h}v_{\Gamma_h}\|_{\Gamma_h}
		\right),
		\label{eq:L-prime-pair-surface}
	\end{align}
	where the constants are independent of \(h\).
\end{lemma}

\begin{proof}
	Here we only give the detailed proof of \eqref{eq:Rh-pair-bulk} and \eqref{eq:L-prime-pair-bulk}. The remaining estimates can be derived in a similar way.  Adding and subtracting the lifted pairing of \(R_h\psi\) gives
	\begin{align*}
		\left|
		(R_h\psi,v_h)_{Q,\Omega_h}
		-
		(\psi,v_h^\ell)_\Omega
		\right|
		\le
		\left|
		(R_h\psi,v_h)_{Q,\Omega_h}
		-
		((R_h\psi)^\ell,v_h^\ell)_\Omega
		\right|
		+
		\left|
		((R_h\psi)^\ell-\psi,v_h^\ell)_\Omega
		\right|.
	\end{align*}
	The first term is controlled by Lemmas~\ref{lem:lift-quadrature-geometry}-\ref{lem:ritz-projection-error}:
	\begin{align*}
		\left|
		(R_h\psi,v_h)_{Q,\Omega_h}
		-
		((R_h\psi)^\ell,v_h^\ell)_\Omega
		\right| 
		& \le
		Ch^2
		\left(
		\|(R_h\psi)^\ell\|_{\Omega}
		+
		\|\nabla (R_h\psi)^\ell\|_{\Omega}
		\right)
		\left(
		\|v_h^\ell\|_{\Omega}
		+
		\|\nabla v_h^\ell\|_{\Omega}
		\right)  \\
		&\le Ch^2 \left( \|\psi\|_{\Omega} + \|\nabla\psi\|_{\Omega} + \|\psi-(R_h\psi)^\ell\|_{\Omega} + \|\nabla(\psi-(R_h\psi)^\ell)\|_{\Omega} \right)\\
		&\quad \left( \|v_h\|_{\Omega_h} + \|\nabla v_h\|_{\Omega_h} \right) \\
		&\le
		Ch^2
		\|\psi\|_{2,\Omega,\Gamma}
		\left(
		\|v_h\|_{\Omega_h}
		+
		\|\nabla v_h\|_{\Omega_h}
		\right).
	\end{align*}
	Applying the Cauchy–Schwarz inequality, Lemmas~\ref{lem:ritz-projection-error} and
	\ref{lem:norm-equivalence-poincare} to the second term gives
	\begin{align*}
		\left|
		((R_h\psi)^\ell-\psi,v_h^\ell)_\Omega
		\right|
		\le
		\|\psi-(R_h\psi)^\ell\|_{\Omega}\|v_h^\ell\|_{\Omega} 
		&\le
		Ch^2
		\|\psi\|_{2,\Omega,\Gamma}
		\|v_h\|_{\Omega_h}.
	\end{align*}
	Combining the above two estimates immediately leads to \eqref{eq:Rh-pair-bulk}.
	The estimates \eqref{eq:Rh-pair-surface}--\eqref{eq:PiGamma-pair} can be derived in a similar way.

	It remains to prove \eqref{eq:L-prime-pair-bulk}. Let \(I_h\psi\in\mathcal S_h\) be the nodal interpolant of
	\(\psi\). By the strict separation of \(\psi\) and
	Lemma~\ref{lem:ritz-separation}, the nodal values of \(R_h\psi\) and
	\(I_h\psi\) lie in a compact subinterval \(K\subset(-1,1)\). Since \(L''\) is bounded on \(K\),
	\[
	|L'(a)-L'(b)|\le C|a-b|,
	\qquad \forall\,a,b\in K .
	\]
	Moreover, at each bulk node \(P_i\),
	\[
	I_h(L'(\psi))(P_i)=L'(\psi(P_i))=L'(I_h\psi(P_i)).
	\]
	Therefore, by the definition of the lumped norm and the preceding Lipschitz
	bound,
	\begin{align}
		\|L'(R_h\psi)-I_h(L'(\psi))\|_{Q,\Omega_h}
		&\le
		C\|R_h\psi-I_h\psi\|_{Q,\Omega_h}\le
		Ch^2 .
		\label{eq:Lprime-Rh-Ih-bound}
	\end{align}
	Here the last inequality follows from the norm equivalence, the triangle
	inequality, Lemma~\ref{lem:ritz-projection-error}, and the interpolation
	estimate for \(\psi\). In addition, since \(L'(\psi)\) is smooth under the
	strict separation assumption, the interpolation estimate gives
	\begin{align}
		\|L'(\psi)-(I_h(L'(\psi)))^\ell\|_{\Omega}
		&\le
		Ch^2 .
		\label{eq:Lprime-interp-bound}
	\end{align}
	Adding and subtracting \(I_h(L'(\psi))\) in the lumped pairing, we obtain
	\begin{align*}
		\left|
		(L'(R_h\psi),v_h)_{Q,\Omega_h}
		-
		(L'(\psi),v_h^\ell)_\Omega
		\right|&\le
		\left|
		(L'(R_h\psi)-I_h(L'(\psi)),v_h)_{Q,\Omega_h}
		\right|+
		\left|
		(I_h(L'(\psi)),v_h)_{Q,\Omega_h}
		-
		(L'(\psi),v_h^\ell)_\Omega
		\right|.
	\end{align*}
	By \eqref{eq:Lprime-Rh-Ih-bound} and the norm equivalence, the first term is
	bounded by
	\[
	\left|
	(L'(R_h\psi)-I_h(L'(\psi)),v_h)_{Q,\Omega_h}
	\right|
	\le
	Ch^2\|v_h\|_{\Omega_h}.
	\]
	For the second term, we add and subtract the lifted pairing \(((I_h(L'(\psi)))^\ell,v_h^\ell)_\Omega\). Applying Lemma~\ref{lem:lift-quadrature-geometry}, \eqref{eq:Lprime-interp-bound},
	and Lemma~\ref{lem:norm-equivalence-poincare} to the second term leads to
	\begin{align*}
		&\left|
		(I_h(L'(\psi)),v_h)_{Q,\Omega_h}
		-
		(L'(\psi),v_h^\ell)_\Omega
		\right|\\
		&\quad\le
		\left|
		(I_h(L'(\psi)),v_h)_{Q,\Omega_h}
		-
		((I_h(L'(\psi)))^\ell,v_h^\ell)_\Omega
		\right|
		+
		\left|
		((I_h(L'(\psi)))^\ell-L'(\psi),v_h^\ell)_\Omega
		\right|\\
		&\quad\le
		Ch^2
		\|(I_h(L'(\psi)))^\ell\|_{1,\Omega}
		\|v_h^\ell\|_{1,\Omega}
		+
		\|L'(\psi)-(I_h(L'(\psi)))^\ell\|_{\Omega}
		\|v_h^\ell\|_{\Omega}\\
		&\quad\le
		Ch^2
		\left(
		\|v_h\|_{\Omega_h}
		+
		\|\nabla v_h\|_{\Omega_h}
		\right),
	\end{align*}
	where we used the fact that  \(\|(I_h(L'(\psi)))^\ell\|_{1,\Omega}\) is bounded uniformly with respect to $h$ by the smoothness of \(L'(\psi)\).
	Combining the above estimates gives
	\[
	\left|
	(L'(R_h\psi),v_h)_{Q,\Omega_h}
	-
	(L'(\psi),v_h^\ell)_\Omega
	\right|
	\le
	Ch^2
	\left(
	\|v_h\|_{\Omega_h}
	+
	\|\nabla v_h\|_{\Omega_h}
	\right),
	\]
	which proves \eqref{eq:L-prime-pair-bulk}. The inequality \eqref{eq:L-prime-pair-surface} can be proved in a similar way.
\end{proof}

\begin{lemma}
	\label{lem:residual-estimates}
	Let the exact solution \((\phi,\mu,\mu_\Gamma)\) be sufficiently smooth on
	\([0,T]\), and assume that the phase field is strictly separated from the
	singular values, namely, there exists \(\sigma_0>0\) such that, for every \(t\in[0,T]\),
	\begin{equation}
		\|\phi(x,t)\|_{L^\infty(\overline{\Omega})}\le 1-\sigma_0 .
		\label{eq:strict-error}
	\end{equation}
 Then there exist constants
	\(h_0>0\), \(C_R^\ast>0\), and \(C_E^\ast>0\), independent of \(h\),
	\(\tau\), and \(n\), such that, for all \(0<h\le h_0\) and all
	\(z_h\in \mathcal H_h^0\),
	\begin{align}
		&\left|
		\mathcal D_{\Omega}^{n+1}
		\bigl((-
		\Delta_{\Omega_h})^{-1}z_h\bigr)
		\right|
		+
		\left|
		\mathcal D_{\Gamma}^{n+1}
		\bigl((-
		\Delta_{\Gamma_h})^{-1}z_h\bigr)
		\right|\le
		C_R^\ast(\tau+h^2)
		\left(
		\|z_h\|_{-1,Q,\Omega_h}
		+
		\|z_h\|_{-1,Q,\Gamma_h}
		\right),
		\label{eq:R-bound-error}
		\\
		&|\mathcal D_\mu^{n+1}(z_h)|
		\le
		C_E^\ast(\tau+h^2)
		\left(
		\|\nabla z_h\|_{\Omega_h}
		+
		\|\nabla_{\Gamma_h}z_h\|_{\Gamma_h}
		+
		\|z_h\|_{\Omega_h}
		+
		\|z_h\|_{\Gamma_h}
		\right).
		\label{eq:E-bound-error}
	\end{align}
\end{lemma}

\begin{proof}
	We first estimate the bulk defect. Let
	\(v_{\Omega_h}\in \mathcal S_{\Omega_h}^0\). In \eqref{eq:weak-bulk}, taking \(v_{\Omega_h}^{\ell}\) as the test function at \(t_{n+1}\), we can get
	\[
	(\partial_t\phi^{n+1},v_{\Omega_h}^\ell)_\Omega
	+
	(\nabla\mu^{n+1},\nabla v_{\Omega_h}^\ell)_\Omega
	=0 .
	\]
	Since \(R_h\) is linear and independent of time,
	\(\delta_\tau \widehat\phi_h^{n+1}
	=R_h(\delta_\tau\phi^{n+1})\). Hence, by subtracting the above identity
	from \eqref{eq:def-DOmega}, it is easy to obtain
	\begin{align}
		\mathcal D_\Omega^{n+1}(v_{\Omega_h})&=
		\bigl[
		(\delta_\tau\widehat\phi_h^{n+1},v_{\Omega_h})_{Q,\Omega_h}
		-
		(\partial_t\phi^{n+1},v_{\Omega_h}^\ell)_\Omega
		\bigr]+
		\bigl[
		(\nabla \widehat\mu_h^{n+1},\nabla v_{\Omega_h})_{\Omega_h}
		-
		(\nabla\mu^{n+1},\nabla v_{\Omega_h}^\ell)_\Omega
		\bigr]
		\nonumber\\
		&=
		(R_h\vartheta^{n+1},v_{\Omega_h})_{Q,\Omega_h}
		+
		\bigl[
		(R_h\partial_t\phi^{n+1},v_{\Omega_h})_{Q,\Omega_h}
		-
		(\partial_t\phi^{n+1},v_{\Omega_h}^\ell)_\Omega
		\bigr]
		\nonumber\\
		&\quad+
		\bigl[
		(\nabla \widehat\mu_h^{n+1},\nabla v_{\Omega_h})_{\Omega_h}
		-
		(\nabla\mu^{n+1},\nabla v_{\Omega_h}^\ell)_\Omega
		\bigr],
		\label{eq:DOmega-detailed-split}
	\end{align}
	where
	$
	\vartheta^{n+1}:=\delta_\tau\phi^{n+1}-\partial_t\phi^{n+1}.
	$
	
	By the temporal regularity of \(\phi\), it follows that
	$
	\|\vartheta^{n+1}\|_{\Omega}
	+
	\|\vartheta^{n+1}\|_{\Gamma}
	+
	\|\vartheta^{n+1}\|_{2,\Omega}
	+
	\|\vartheta^{n+1}\|_{2,\Gamma}
	\le C\tau .
	$
	Using the Cauchy--Schwarz inequality for the lumped inner product and
	Lemma~\ref{lem:norm-equivalence-poincare}, we obtain
	\[
	\begin{aligned}
		\left|
		(R_h\vartheta^{n+1},v_{\Omega_h})_{Q,\Omega_h}
		\right|
		&\le
		\|R_h\vartheta^{n+1}\|_{Q,\Omega_h}
		\|v_{\Omega_h}\|_{Q,\Omega_h}\le
		C\|(R_h\vartheta^{n+1})^\ell\|_{\Omega}
		\|v_{\Omega_h}\|_{\Omega_h}.
	\end{aligned}
	\]
	Moreover, by the triangle inequality and Lemma~\ref{lem:ritz-projection-error}, we have
	\[
	\begin{aligned}
		\|(R_h\vartheta^{n+1})^\ell\|_{\Omega}
		&\le
		\|\vartheta^{n+1}\|_{\Omega}
		+
		\|\vartheta^{n+1}-(R_h\vartheta^{n+1})^\ell\|_{\Omega} \\
		&\le
		\|\vartheta^{n+1}\|_{\Omega}
		+
		Ch^2
		\left(
		\|\vartheta^{n+1}\|_{2,\Omega}
		+
		\|\vartheta^{n+1}\|_{2,\Gamma}
		\right)
		\le C\tau .
	\end{aligned}
	\]
	Therefore,
	\[
	\left|
	(R_h\vartheta^{n+1},v_{\Omega_h})_{Q,\Omega_h}
	\right|
	\le
	C\tau\|v_{\Omega_h}\|_{\Omega_h}.
	\]
	The second term in \eqref{eq:DOmega-detailed-split} is bounded by
	\eqref{eq:Rh-pair-bulk}, with \(\psi=\partial_t\phi^{n+1}\):
	\[
	\left|
	(R_h\partial_t\phi^{n+1},v_{\Omega_h})_{Q,\Omega_h}
	-
	(\partial_t\phi^{n+1},v_{\Omega_h}^\ell)_\Omega
	\right|
	\le Ch^2\|v_{\Omega_h}\|_{1,\Omega_h}.
	\]
	For the last term, the definition of \(\Pi_{\Omega_h}\) gives the identity
	\[
	(\nabla \widehat\mu_h^{n+1},\nabla v_{\Omega_h})_{\Omega_h}
	-
	(\nabla\mu^{n+1},\nabla v_{\Omega_h}^\ell)_\Omega
	=
	(\mu^{n+1},v_{\Omega_h}^\ell)_\Omega
	-
	(\widehat\mu_h^{n+1},v_{\Omega_h})_{Q,\Omega_h}.
	\]
	Thus \eqref{eq:PiOmega-pair} implies
	\[
	\left|
	(\nabla \widehat\mu_h^{n+1},\nabla v_{\Omega_h})_{\Omega_h}
	-
	(\nabla\mu^{n+1},\nabla v_{\Omega_h}^\ell)_\Omega
	\right|
	\le Ch^2\|v_{\Omega_h}\|_{1,\Omega_h}.
	\]
	Combining the last three estimates, and using the Poincare inequality for
	\(v_{\Omega_h}\in \mathcal S_{\Omega_h}^0\), yields
	\begin{equation*}
		|\mathcal D_\Omega^{n+1}(v_{\Omega_h})|
		\le
		C(\tau+h^2)\|\nabla v_{\Omega_h}\|_{\Omega_h}.
	\end{equation*}
	Now choose
	\(v_{\Omega_h}=(-\Delta_{\Omega_h})^{-1}z_h\).
	By the definition of the discrete $H^{-1}$ norm,
	\[
	\|\nabla v_{\Omega_h}\|_{\Omega_h}^2
	=
	(z_h,v_{\Omega_h})_{Q,\Omega_h}
	=
	\|z_h\|_{-1,Q,\Omega_h}^2 .
	\]
	Therefore,
	\begin{equation}
		\left|
		\mathcal D_\Omega^{n+1}
		\bigl((-\Delta_{\Omega_h})^{-1}z_h\bigr)
		\right|
		\le
		C(\tau+h^2)\|z_h\|_{-1,Q,\Omega_h}.
		\label{eq:DOmega-negative-bound}
	\end{equation}
	
	The surface defect can be treated in the same way, yielding
	\begin{equation}
		\left|
		\mathcal D_\Gamma^{n+1}
		\bigl((-\Delta_{\Gamma_h})^{-1}z_h\bigr)
		\right|
		\le
		C(\tau+h^2)\|z_h\|_{-1,Q,\Gamma_h}.
		\label{eq:DGamma-negative-bound}
	\end{equation}
	Combining \eqref{eq:DOmega-negative-bound} and
	\eqref{eq:DGamma-negative-bound} proves \eqref{eq:R-bound-error}.
	
	It remains to estimate \(\mathcal D_\mu^{n+1}\). Let \(\varphi_h\in \mathcal H_h^0\).  In \eqref{eq:weak-chemical}, taking \(\varphi_h^\ell\) as the test function at \(t_{n+1}\), we can get
	\[
	\mathcal D_\mu^{n+1}(\varphi_h)=K_1+K_2+K_3+K_4,
	\]
	where
	\begin{align}
		K_1={}&
		\Bigl[
		(\widehat\mu_h^{n+1},\varphi_h)_{Q,\Omega_h}
		-
		(\mu^{n+1},\varphi_h^\ell)_\Omega
		\Bigr]
		+
		\Bigl[
		(\widehat\mu_{\Gamma_h}^{n+1},\varphi_h)_{Q,\Gamma_h}
		-
		(\mu_\Gamma^{n+1},\varphi_h^\ell)_\Gamma
		\Bigr],
		\nonumber\\[0.4em]
		K_2={}&
		-\varepsilon
		\Bigl[
		(\nabla\widehat\phi_h^{n+1},\nabla \varphi_h)_{\Omega_h}
		-
		(\nabla\phi^{n+1},\nabla \varphi_h^\ell)_\Omega
		\Bigr]
		-\delta
		\Bigl[
		(\nabla_{\Gamma_h}\widehat\phi_h^{n+1},
		\nabla_{\Gamma_h}\varphi_h)_{\Gamma_h}
		-
		(\nabla_\Gamma\phi^{n+1},
		\nabla_\Gamma \varphi_h^\ell)_\Gamma
		\Bigr],
		\nonumber\\[0.4em]
		K_3={}&
		-\frac1\varepsilon
		\Bigl[
		(L'(\widehat\phi_h^{n+1}),\varphi_h)_{Q,\Omega_h}
		-
		(L'(\phi^{n+1}),\varphi_h^\ell)_\Omega
		\Bigr]
		-\frac1\delta
		\Bigl[
		(L'(\widehat\phi_h^{n+1}),\varphi_h)_{Q,\Gamma_h}
		-
		(L'(\phi^{n+1}),\varphi_h^\ell)_\Gamma
		\Bigr],
		\nonumber\\[0.4em]
		K_4={}&
		\frac{\theta_0}{\varepsilon}
		\Bigl[
		(\widehat\phi_h^n,\varphi_h)_{Q,\Omega_h}
		-
		(\phi^{n+1},\varphi_h^\ell)_\Omega
		\Bigr]
		+\frac{\theta_0}{\delta}
		\Bigl[
		(\widehat\phi_h^n,\varphi_h)_{Q,\Gamma_h}
		-
		(\phi^{n+1},\varphi_h^\ell)_\Gamma
		\Bigr].
	\end{align}
	By \eqref{eq:PiOmega-pair} and \eqref{eq:PiGamma-pair},
	\[
	|K_1|
	\le
	Ch^2
	\left(
	\|\varphi_h\|_{1,\Omega_h}
	+
	\|\varphi_h\|_{H^1(\Gamma_h)}
	\right).
	\]
	Using
	\eqref{eq:ritz-defect-orth}, $K_2$ can be rewritten as 
	\[
	K_2=
	\bigl[
	(\widehat\phi_h^{n+1},\varphi_h)_{Q,\Omega_h}
	-
	(\phi^{n+1},\varphi_h^\ell)_\Omega
	\bigr]
	+
	\bigl[
	(\widehat\phi_h^{n+1},\varphi_h)_{Q,\Gamma_h}
	-
	(\phi^{n+1},\varphi_h^\ell)_\Gamma
	\bigr].
	\]
	Therefore \eqref{eq:Rh-pair-bulk}--\eqref{eq:Rh-pair-surface} imply
	\[
	|K_2|
	\le
	Ch^2
	\left(
	\|\varphi_h\|_{1,\Omega_h}
	+
	\|\varphi_h\|_{H^1(\Gamma_h)}
	\right).
	\]
	The strict separation assumption and Lemma~\ref{lem:ritz-separation} allow
	us to apply \eqref{eq:L-prime-pair-bulk}--\eqref{eq:L-prime-pair-surface} with
	\(\psi=\phi^{n+1}\). Thus
	\[
	|K_3|
	\le
	Ch^2
	\left(
	\|\varphi_h\|_{1,\Omega_h}
	+
	\|\varphi_h\|_{H^1(\Gamma_h)}
	\right).
	\]
	For \(K_4\), using \(\widehat\phi_h^n=R_h\phi^n\), \eqref{eq:Rh-pair-bulk},
	\eqref{eq:Rh-pair-surface}, the temporal regularity of \(\phi\), and the
	bulk and surface lift norm equivalences in Lemma~\ref{lem:norm-equivalence-poincare},
	we obtain
	\begin{align*}
		|K_4|
		&\le
		C\left|
		(\widehat\phi_h^n,\varphi_h)_{Q,\Omega_h}
		-
		(\phi^n,\varphi_h^\ell)_\Omega
		\right|
		+
		C\left|
		(\phi^n-\phi^{n+1},\varphi_h^\ell)_\Omega
		\right|+
		C\left|
		(\widehat\phi_h^n,\varphi_h)_{Q,\Gamma_h}
		-
		(\phi^n,\varphi_h^\ell)_\Gamma
		\right|\\
		&\quad
		+
		C\left|
		(\phi^n-\phi^{n+1},\varphi_h^\ell)_\Gamma
		\right|\\
		&\le
		Ch^2
		\left(
		\|\varphi_h\|_{\Omega_h}
		+
		\|\nabla\varphi_h\|_{\Omega_h}
		+
		\|\varphi_h\|_{\Gamma_h}
		+
		\|\nabla_{\Gamma_h}\varphi_h\|_{\Gamma_h}
		\right)+
		C\tau
		\left(
		\|\varphi_h\|_{\Omega_h}
		+
		\|\varphi_h\|_{\Gamma_h}
		\right)\\
		&\le
		C(h^2+\tau)
		\left(
		\|\varphi_h\|_{\Omega_h}
		+
		\|\nabla\varphi_h\|_{\Omega_h}
		+
		\|\varphi_h\|_{\Gamma_h}
		+
		\|\nabla_{\Gamma_h}\varphi_h\|_{\Gamma_h}
		\right).
	\end{align*}
	Combining the estimates for \(K_1,K_2,K_3,K_4\) proves \eqref{eq:E-bound-error} and completes the proof.
\end{proof}

\subsubsection{Projected error estimate}
\label{subsec:projected-error-estimate}

\begin{lemma}
	\label{lem:projected-error-estimate}
	Assume that the exact solution is sufficiently smooth and satisfies the
	strict separation condition \eqref{eq:strict-error}. The fully discrete solution satisfies
	\(
	||\phi_h^n||_{L^\infty(\Omega_h)}<1\,
	\) for all \(0\le n\le N\). Let \(\phi_h^0=\widehat\phi_h^0\).
	Then there exist constants \(h_0>0\) and \(C>0\)
	independent of \(h\), \(\tau\), and \(n\), such that, for all
	\(0<h\le h_0\) and \(0<\tau\le 1\), the projected phase-field error
	$
	\sigma^n:=\widehat\phi_h^n-\phi_h^n
	$
	satisfies
	\begin{align}
		\|\sigma^{n+1}\|_{-1,Q,\Omega_h}^2
		+
		\|\sigma^{n+1}\|_{-1,Q,\Gamma_h}^2
		+
		\tau\sum_{m=0}^{n}
		\left(
		\varepsilon\|\nabla\sigma^{m+1}\|_{\Omega_h}^2
		+
		\delta\|\nabla_{\Gamma_h}\sigma^{m+1}\|_{\Gamma_h}^2
		\right)\le
		C(\tau^2+h^4).
		\label{eq:sigma-final-error-statement}
	\end{align}
\end{lemma}

\begin{proof}
	Let
	\[
	\zeta^{n+1}:=\widehat\mu_h^{n+1}-\mu_h^{n+1},\qquad
	\zeta_\Gamma^{n+1}:=\widehat\mu_{\Gamma_h}^{n+1}-\mu_{\Gamma_h}^{n+1}.
	\]
	By the choice \(\phi_h^0=\widehat\phi_h^0\), we have \(\sigma^0=0\). Moreover, by the mass conservation in the continuous and
	discrete senses, it follows that
	\[
	(\sigma^{n+1},1)_{Q,\Omega_h}=0,\qquad
	(\sigma^{n+1},1)_{Q,\Gamma_h}=0,
	\]
	which implies \(\sigma^{n+1}\in\mathcal H_h^0\).
	Subtracting \eqref{eq:full1}--\eqref{eq:full3} from
	\eqref{eq:def-DOmega}--\eqref{eq:def-Dmu}, we obtain
	\begin{align}
		(\delta_\tau\sigma^{n+1},v_{\Omega_h})_{Q,\Omega_h}
		+
		(\nabla\zeta^{n+1},\nabla v_{\Omega_h})_{\Omega_h}
		&=
		\mathcal D_\Omega^{n+1}(v_{\Omega_h}),
		\qquad \forall\,v_{\Omega_h}\in\mathcal S_h,
		\label{eq:error-bulk-sigma}\\
		(\delta_\tau\sigma^{n+1},v_{\Gamma_h})_{Q,\Gamma_h}
		+
		(\nabla_{\Gamma_h}\zeta_\Gamma^{n+1},
		\nabla_{\Gamma_h}v_{\Gamma_h})_{\Gamma_h}
		&=
		\mathcal D_\Gamma^{n+1}(v_{\Gamma_h}),
		\qquad \forall\,v_{\Gamma_h}\in\mathcal S_h^\Gamma,
		\label{eq:error-surf-sigma}
	\end{align}
	and, for all \(\varphi_h\in\mathcal S_h\),
	\begin{align}
		&(\zeta^{n+1},\varphi_h)_{Q,\Omega_h}
		+
		(\zeta_\Gamma^{n+1},\varphi_h)_{Q,\Gamma_h}
		\nonumber\\
		&=
		\varepsilon(\nabla\sigma^{n+1},\nabla\varphi_h)_{\Omega_h}
		+
		\delta(\nabla_{\Gamma_h}\sigma^{n+1},
		\nabla_{\Gamma_h}\varphi_h)_{\Gamma_h}+
		\frac1\varepsilon
		(L'(\widehat\phi_h^{n+1})-L'(\phi_h^{n+1}),\varphi_h)_{Q,\Omega_h}		\nonumber\\
		&\quad
		+
		\frac1\delta
		(L'(\widehat\phi_h^{n+1})-L'(\phi_h^{n+1}),\varphi_h)_{Q,\Gamma_h}
		-
		\frac{\theta_0}{\varepsilon}(\sigma^n,\varphi_h)_{Q,\Omega_h}
		-
		\frac{\theta_0}{\delta}(\sigma^n,\varphi_h)_{Q,\Gamma_h}
		+
		\mathcal D_\mu^{n+1}(\varphi_h).
		\label{eq:error-chem-sigma}
	\end{align}
	Take
	\(
	v_{\Omega_h}=(-\Delta_{\Omega_h})^{-1}\sigma^{n+1},
	v_{\Gamma_h}=(-\Delta_{\Gamma_h})^{-1}\sigma^{n+1}
	\)
	in \eqref{eq:error-bulk-sigma}--\eqref{eq:error-surf-sigma}, and take
	\(\varphi_h=\sigma^{n+1}\) in \eqref{eq:error-chem-sigma}, then we obtain
	\begin{align}
		&(\delta_\tau\sigma^{n+1},(-\Delta_{\Omega_h})^{-1}\sigma^{n+1})_{Q,\Omega_h}
		+
		(\delta_\tau\sigma^{n+1},(-\Delta_{\Gamma_h})^{-1}\sigma^{n+1})_{Q,\Gamma_h}+
		\varepsilon\|\nabla\sigma^{n+1}\|_{\Omega_h}^2
		+
		\delta\|\nabla_{\Gamma_h}\sigma^{n+1}\|_{\Gamma_h}^2
		\nonumber\\
		&\quad+
		\frac1\varepsilon
		(L'(\widehat\phi_h^{n+1})-L'(\phi_h^{n+1}),\sigma^{n+1})_{Q,\Omega_h}
		+
		\frac1\delta
		(L'(\widehat\phi_h^{n+1})-L'(\phi_h^{n+1}),\sigma^{n+1})_{Q,\Gamma_h}
		\nonumber\\
		&=
		J_1^{n+1}+J_2^{n+1}+J_3^{n+1},
		\label{eq:energy-sigma-error}
	\end{align}
	where
	\begin{align*}
		J_1^{n+1}
		&:=
		\mathcal D_\Omega^{n+1}
		\bigl((-\Delta_{\Omega_h})^{-1}\sigma^{n+1}\bigr)
		+
		\mathcal D_\Gamma^{n+1}
		\bigl((-\Delta_{\Gamma_h})^{-1}\sigma^{n+1}\bigr),\\
		J_2^{n+1}
		&:=
		\frac{\theta_0}{\varepsilon}(\sigma^n,\sigma^{n+1})_{Q,\Omega_h}
		+
		\frac{\theta_0}{\delta}(\sigma^n,\sigma^{n+1})_{Q,\Gamma_h},\\
		J_3^{n+1}
		&:=
		-\mathcal D_\mu^{n+1}(\sigma^{n+1}).
	\end{align*}
	By the definition of the discrete bulk \(H^{-1}\) inner product, we have
	\begin{align*}
		(\delta_\tau\sigma^{n+1},(-\Delta_{\Omega_h})^{-1}\sigma^{n+1})_{Q,\Omega_h}
		& =
		\frac{1}{\tau}
		(\sigma^{n+1}-\sigma^n,(-\Delta_{\Omega_h})^{-1}\sigma^{n+1})_{Q,\Omega_h}\\
		&=
		\frac{1}{2\tau}
		\left(
		\|\sigma^{n+1}\|_{-1,Q,\Omega_h}^2
		-
		\|\sigma^n\|_{-1,Q,\Omega_h}^2
		+
		\|\sigma^{n+1}-\sigma^n\|_{-1,Q,\Omega_h}^2
		\right)\\
		&\ge
		\frac{1}{2\tau}
		\left(
		\|\sigma^{n+1}\|_{-1,Q,\Omega_h}^2
		-
		\|\sigma^n\|_{-1,Q,\Omega_h}^2
		\right).
	\end{align*}
	Similarly,	we obtain
	\begin{align*}
		(\delta_\tau\sigma^{n+1},(-\Delta_{\Gamma_h})^{-1}\sigma^{n+1})_{Q,\Gamma_h}
		&\ge
		\frac{1}{2\tau}
		\left(
		\|\sigma^{n+1}\|_{-1,Q,\Gamma_h}^2
		-
		\|\sigma^n\|_{-1,Q,\Gamma_h}^2
		\right).
	\end{align*}
	Set
	\[
	A^n:=
	\|\sigma^n\|_{-1,Q,\Omega_h}^2
	+
	\|\sigma^n\|_{-1,Q,\Gamma_h}^2,
	\]
	then we have
	\[
	(\delta_\tau\sigma^{n+1},(-\Delta_{\Omega_h})^{-1}\sigma^{n+1})_{Q,\Omega_h}
	+
	(\delta_\tau\sigma^{n+1},(-\Delta_{\Gamma_h})^{-1}\sigma^{n+1})_{Q,\Gamma_h}
	\ge
	\frac{1}{2\tau}(A^{n+1}-A^n).
	\]
	By the convexity of \(L\),
	\begin{align}
		(L'(\widehat\phi_h^{n+1})-L'(\phi_h^{n+1}),
		\sigma^{n+1})_{Q,\Omega_h}
		&\ge0,
		\label{eq:nonlinear-bulk-monotone}\\
		(L'(\widehat\phi_h^{n+1})-L'(\phi_h^{n+1}),
		\sigma^{n+1})_{Q,\Gamma_h}
		&\ge0.
		\label{eq:nonlinear-surf-monotone}
	\end{align}
	Set
	\[
	B^{n+1}:=
	\varepsilon\|\nabla\sigma^{n+1}\|_{\Omega_h}^2
	+
	\delta\|\nabla_{\Gamma_h}\sigma^{n+1}\|_{\Gamma_h}^2 .
	\]
	Then \eqref{eq:energy-sigma-error} can be rewritten as
	\[
	\frac{1}{2\tau}(A^{n+1}-A^n)+B^{n+1} \le J_1^{n+1}+J_2^{n+1}+J_3^{n+1}.
	\]
	We now estimate the three terms on the right-hand side of
	the above inequality. By Lemma~\ref{lem:residual-estimates} and
	Young's inequality, there exists a constant \(C_2>0\), independent of \(h\) and
	\(\tau\), such that
	\begin{align*}
		|J_1^{n+1}|
		&\le
		C_2(\tau+h^2)(A^{n+1})^{1/2}
		\nonumber\\
		&\le
		\frac14 A^{n+1}
		+
		(C_2)^2(\tau+h^2)^2
		\nonumber\\
		&\le
		\frac14 A^{n+1}
		+
		C(\tau^2+h^4).
	\end{align*}
	For the explicit concave term, the discrete $H^{-1}$ norm gives
	\begin{align*}
		|J_2^{n+1}|
		&\le
		C
		\left(
		\|\sigma^n\|_{-1,Q,\Omega_h}\|\nabla\sigma^{n+1}\|_{\Omega_h}
		+
		\|\sigma^n\|_{-1,Q,\Gamma_h}
		\|\nabla_{\Gamma_h}\sigma^{n+1}\|_{\Gamma_h}
		\right)
		\nonumber\\
		&\le
		C_3(A^n)^{1/2}(B^{n+1})^{1/2}
		\nonumber\\
		&\le
		\frac14 B^{n+1}
		+
		(C_3)^2 A^n,
	\end{align*}
	where \(C_3>0\) is independent of \(h\) and \(\tau\). Finally, using
	\eqref{eq:E-bound-error} together with
	Lemma~\ref{lem:norm-equivalence-poincare}, we obtain
	\begin{align*}
		|J_3^{n+1}|
		&\le
		C(\tau+h^2)
		\left(
		\|\nabla\sigma^{n+1}\|_{\Omega_h}
		+
		\|\nabla_{\Gamma_h}\sigma^{n+1}\|_{\Gamma_h}
		\right)
		\nonumber\\
		&\le
		C_4(\tau+h^2)(B^{n+1})^{1/2}
		\nonumber\\
		&\le
		\frac14 B^{n+1}
		+
		C(\tau^2+h^4),
	\end{align*}
where \(C_4>0\) is independent of \(h\) and \(\tau\).
Combining the above inequalities with \eqref{eq:energy-sigma-error}--\eqref{eq:nonlinear-surf-monotone}, we get
	\[
	\frac{1}{2\tau}(A^{n+1}-A^n)+B^{n+1}
	\le
	\frac14 A^{n+1}
	+
	(C_3)^2A^n
	+
	\frac12B^{n+1}
	+
	C(\tau^2+h^4).
	\]
	Equivalently,
	\begin{equation*}
		\left(\frac{1}{2\tau}-\frac14\right)A^{n+1}
		+
		\frac12B^{n+1}
		\le
		\left(\frac{1}{2\tau}+(C_3)^2\right)A^n
		+
		C(\tau^2+h^4).
	\end{equation*}
	By multiplying \(2\tau\), we obtain
%
	\[
	A^{n+1}-A^n+\tau B^{n+1}
	\le
	\frac{\tau}{2}A^{n+1}
	+
	2(C_3)^2\tau A^n
	+
	C\tau(\tau^2+h^4).
	\]
	Summing this inequality from \(m=0\) to \(n\), and using \(A^0=0\), gives
	\[
\left(1-\frac{\tau}{2}\right)	A^{n+1}
	+
	\tau\sum_{m=0}^{n}B^{m+1}
	\le
	\left(\frac{1}{2}+2(C_3)^2\right)\tau\sum_{m=0}^{n}A^{m}
	+
	C(\tau^2+h^4).
	\]
For \(0<\tau\le 1\), applying the discrete Gronwall inequality to the
above inequality and using \((n+1)\tau\le T\), we obtain
	\[
	A^{n+1}
	+
	\tau\sum_{m=0}^{n}B^{m+1}
	\le
	C(\tau^2+h^4).
	\]
	That is, for any \(0\le n\le N-1\),
	\begin{align*}
		\|\sigma^{n+1}\|_{-1,Q,\Omega_h}^2
		+
		\|\sigma^{n+1}\|_{-1,Q,\Gamma_h}^2
		+
		\tau\sum_{m=0}^{n}
		\left(
		\varepsilon\|\nabla\sigma^{m+1}\|_{\Omega_h}^2
		+
		\delta\|\nabla_{\Gamma_h}\sigma^{m+1}\|_{\Gamma_h}^2
		\right)
		\le
		C(\tau^2+h^4).
	\end{align*}
\end{proof}

\subsubsection{Error estimate}
\label{subsec:total-error-estimate}

\begin{theorem}
	\label{thm:total-error-estimate}
	Under the assumptions of Lemma~\ref{lem:projected-error-estimate}, let
	\((\phi_h^n)^\ell\) denote the bulk--surface lift of the numerical phase
	field. Then, for \(0\le n\le N-1\), there exists a constant \(C>0\),
	independent of \(h\), \(\tau\), and \(n\), such that
	\begin{align}
		&\|\widehat\phi_h^{n+1}-\phi_h^{n+1}\|_{-1,Q,\Omega_h}
		+
		\|\widehat\phi_h^{n+1}-\phi_h^{n+1}\|_{-1,Q,\Gamma_h}+
		\left[
		\tau\sum_{m=0}^{n}
		\left(
		\|\phi^{m+1}-(\phi_h^{m+1})^\ell\|_{\Omega}^2
		+
		\|\phi^{m+1}-(\phi_h^{m+1})^\ell\|_{\Gamma}^2
		\right)
		\right]^{1/2}\nonumber\\
		&+
		h\left[
		\tau\sum_{m=0}^{n}
		\left(
		\varepsilon
		\|\nabla(\phi^{m+1}-(\phi_h^{m+1})^\ell)\|_{\Omega}^2
		+
		\delta
		\|\nabla_\Gamma(\phi^{m+1}-(\phi_h^{m+1})^\ell)\|_{\Gamma}^2
		\right)
		\right]^{1/2}
		\le C(\tau+h^2).
		\label{eq:total-error-H1-lifted}
	\end{align}
\end{theorem}

\begin{proof}
	Using the decomposition
	\[
	\phi^{n+1}-(\phi_h^{n+1})^\ell
	=
	\bigl(\phi^{n+1}-(\widehat\phi_h^{n+1})^\ell\bigr)
	+
	(\sigma^{n+1})^\ell ,
	\]
	and applying Lemma~\ref{lem:norm-equivalence-poincare},~\ref{lem:ritz-projection-error} and ~\ref{lem:projected-error-estimate}, the lift norm equivalences, and the
	triangle inequality,
	we obtain \eqref{eq:total-error-H1-lifted}.
\end{proof}

\section{Numerical experiments}
\label{sec:numerical-experiments}

In this section, several numerical experiments are carried out to test the
proposed mass-lumped bulk--surface finite element scheme. The aim is to verify
the spatial and temporal convergence orders and the structure-preserving properties, and to
demonstrate the applicability of the method to different computational domains.
The numerical initial values are obtained as $\phi_h^0=R_h\phi_0$ by solving the associated discrete elliptic problem, consistent with the error analysis in Section~\ref{sec:error-estimate}.

\subsection{Convergence test}
\label{subsec:convergence-study}

We first test the convergence behavior of the fully discrete scheme
\eqref{eq:full1}--\eqref{eq:full3}. Since the exact solution is not available, the errors are
estimated by Cauchy differences between numerical solutions computed on two
successive meshes. The computation is
performed on the square domain \(\Omega=(0,1)^2\), and uniform triangular meshes
are used. We denote the grid spacing by $\ell$ (the maximum element
diameter is $h=\sqrt{2}\ell$ for these uniform
triangular meshes). The time step is chosen as $\tau=10^{-4}\ell^2$.
The parameters are fixed as $
\varepsilon=0.2,\,
\delta=0.2,\,
\theta_0=3,
$
and all computations are carried out up to the final time \(T=0.001\). The initial condition is
given by
\begin{equation*}
\phi_0(x,y)=0.8\cos(4\pi x)\cos(4\pi y).
\end{equation*}

Let \(\mathcal T_{h_c}\) and \(\mathcal T_{h_f}\) be two consecutive
triangulations with \(h_c>h_f\). Their grid spacings are denoted by
$\ell_c$ and $\ell_f$, respectively. The corresponding numerical solutions are
denoted by \(\phi_{h_c}\) and \(\phi_{h_f}\), respectively. In the computation,
the coarse-mesh solution is interpolated onto the fine mesh. More precisely,
let \(I_{h_c}^{h_f}\phi_{h_c}\) be the nodal \(P_1\) interpolation of
\(\phi_{h_c}\) on \(\mathcal T_{h_f}\). The Cauchy difference on the fine mesh
is then defined by
\begin{equation*}
	\delta_{h_c,h_f}\phi
	:=
	\phi_{h_f}
	-
	I_{h_c}^{h_f}\phi_{h_c}.
\end{equation*}
The bulk errors are measured by
\begin{equation*}
	E_{\Omega}(h_c,h_f)
	:=
	\left\|
	\delta_{h_c,h_f}\phi
	\right\|_{\Omega_{h_f}},
	\qquad
	E_{\nabla,\Omega}(h_c,h_f)
	:=
	\left\|
	\nabla \delta_{h_c,h_f}\phi
	\right\|_{\Omega_{h_f}},
\end{equation*}
and the boundary errors are measured by
\begin{equation*}
	E_{\Gamma}(h_c,h_f)
	:=
	\left\|
	\delta_{h_c,h_f}\phi
	\right\|_{\Gamma_{h_f}},
	\qquad
	E_{\nabla,\Gamma}(h_c,h_f)
	:=
	\left\|
	\nabla_{\Gamma_{h_f}}\delta_{h_c,h_f}\phi
	\right\|_{\Gamma_{h_f}}.
\end{equation*}
The convergence orders reported below are computed from two successive
Cauchy differences under the refinement ratio \(h_c/h_f=2\).

\begin{table}[htbp]
	\centering
	\caption{Bulk Cauchy difference errors and convergence orders at \(T=0.001\).}
	\label{tab:bulk-convergence}
	\begin{tabular}{ccccc}
		\toprule
		\((\ell_c^{-1},\ell_f^{-1})\)
		& \(E_{\Omega}\)
		& Order
		& \(E_{\nabla,\Omega}\)
		& Order \\
		\midrule
		\((8,16)\)
		& \(3.4943\times 10^{-2}\)
		& --
		& \(2.0029\times 10^{0}\)
		& -- \\
		\((16,32)\)
		& \(8.1575\times 10^{-3}\)
		& \(2.0988\)
		& \(9.1669\times 10^{-1}\)
		& \(1.1276\) \\
		\((32,64)\)
		& \(2.0580\times 10^{-3}\)
		& \(1.9869\)
		& \(4.4659\times 10^{-1}\)
		& \(1.0375\) \\
		\((64,128)\)
		& \(5.1891\times 10^{-4}\)
		& \(1.9877\)
		& \(2.2194\times 10^{-1}\)
		& \(1.0088\) \\
		\((128,256)\)
		& \(1.3014\times 10^{-4}\)
		& \(1.9954\)
		& \(1.1082\times 10^{-1}\)
		& \(1.0019\) \\
		\bottomrule
	\end{tabular}
\end{table}

\begin{table}[htbp]
	\centering
	\caption{Boundary Cauchy difference errors and convergence orders at \(T=0.001\).}
	\label{tab:boundary-convergence}
	\begin{tabular}{ccccc}
		\toprule
		\((\ell_c^{-1},\ell_f^{-1})\)
		& \(E_{\Gamma}\)
		& Order
		& \(E_{\nabla,\Gamma}\)
		& Order \\
		\midrule
		\((8,16)\)
		& \(8.3424\times 10^{-2}\)
		& --
		& \(3.5274\times 10^{0}\)
		& -- \\
		\((16,32)\)
		& \(1.6645\times 10^{-2}\)
		& \(2.3254\)
		& \(1.7228\times 10^{0}\)
		& \(1.0339\) \\
		\((32,64)\)
		& \(3.9208\times 10^{-3}\)
		& \(2.0858\)
		& \(8.5294\times 10^{-1}\)
		& \(1.0142\) \\
		\((64,128)\)
		& \(9.6575\times 10^{-4}\)
		& \(2.0214\)
		& \(4.2532\times 10^{-1}\)
		& \(1.0039\) \\
		\((128,256)\)
		& \(2.4055\times 10^{-4}\)
		& \(2.0053\)
		& \(2.1252\times 10^{-1}\)
		& \(1.0010\) \\
		\bottomrule
	\end{tabular}
\end{table}

Tables~\ref{tab:bulk-convergence} and \ref{tab:boundary-convergence} present
the Cauchy difference errors in the bulk and on the boundary, respectively.
The \(L^2\) errors exhibit almost second-order
convergence, while the corresponding gradient errors exhibit first-order
convergence. These
results are consistent with the expected spatial accuracy of the mass-lumped
linear finite element approximation.

To examine temporal convergence, we fix the uniform triangulation
with grid spacing $\ell=1/64$ and use $T=10^{-4}$ and $\tau=T/N$,
with $N=8,16,32,64,128,256$. The initial function and physical parameters
are the same as above.
For two step counts $N_c$ and $N_f=2N_c$, we compute the temporal
Cauchy differences $\delta_{N_c,N_f}\phi$.
Tables~\ref{tab:bulk-time-convergence} and~\ref{tab:boundary-time-convergence}
report the corresponding $L^2$ errors and gradient errors in the bulk
and on the boundary, respectively. The observed convergence orders are close to one, indicating
first-order temporal convergence.

\begin{table}[htbp]
 \centering
 \caption{Bulk Cauchy difference errors and convergence orders at $T=10^{-4}$ on the mesh with $\ell=1/64$.}
 \label{tab:bulk-time-convergence}
 \begin{tabular}{ccccc}
 \toprule
 $(N_c,N_f)$ & \(E_{\nabla,\Omega}\) & Order
 & \(E_{\nabla,\Omega}\)& Order \\
 \midrule
 $(8,16)$ & $6.7020\times10^{-3}$ & -- & $1.1968\times10^{-1}$ & -- \\
 $(16,32)$ & $3.4055\times10^{-3}$ & 0.9767 & $6.0514\times10^{-2}$ & 0.9838 \\
 $(32,64)$ & $1.7139\times10^{-3}$ & 0.9906 & $3.0376\times10^{-2}$ & 0.9943 \\
 $(64,128)$ & $8.5940\times10^{-4}$ & 0.9959 & $1.5211\times10^{-2}$ & 0.9978 \\
 $(128,256)$ & $4.3026\times10^{-4}$ & 0.9981 & $7.6107\times10^{-3}$ & 0.9991 \\
 \bottomrule
 \end{tabular}
\end{table}
\begin{table}[h!]
 \centering
 \caption{Boundary Cauchy difference errors and convergence orders at $T=10^{-4}$ on the mesh with $\ell=1/64$.}
 \label{tab:boundary-time-convergence}
 \begin{tabular}{ccccc}
 \toprule
 $(N_c,N_f)$ &  \(E_{\Gamma}\) & Order
 &  \(E_{\nabla,\Gamma}\) & Order \\
 \midrule
 $(8,16)$ & $7.7790\times10^{-3}$ & -- & $9.7925\times10^{-2}$ & -- \\
 $(16,32)$ & $4.0265\times10^{-3}$ & 0.9500 & $5.0688\times10^{-2}$ & 0.9500 \\
 $(32,64)$ & $2.0493\times10^{-3}$ & 0.9744 & $2.5799\times10^{-2}$ & 0.9744 \\
 $(64,128)$ & $1.0339\times10^{-3}$ & 0.9870 & $1.3016\times10^{-2}$ & 0.9870 \\
 $(128,256)$ & $5.1931\times10^{-4}$ & 0.9935 & $6.5376\times10^{-3}$ & 0.9935 \\
 \bottomrule
 \end{tabular}
\end{table}

	\subsection{Shape deformation of a droplet}
	\label{subsec:droplet-evolution}
	
	We consider the computational domain \(\Omega=(0,1)^2\). A uniform
	triangular mesh with grid spacing $\ell=0.01$ is used, together with the time
	step \(\tau=10^{-5}\). The parameters are
$
		\varepsilon=0.01,\delta=0.01,
		\theta_0=3 .$
		The initial value is a square droplet centered at \((0.5,0.25)\), with one side
		attached to the lower boundary. The phase-field variable is initialized as
		\(0.9\) inside the droplet and \(-0.9\) outside, so that the logarithmic
		arguments remain strictly inside the admissible interval.
		
\begin{figure}[H]
				\centering
				\begin{subfigure}[t]{0.23\textwidth}
						\centering
						\maybeincludegraphics[width=\textwidth]{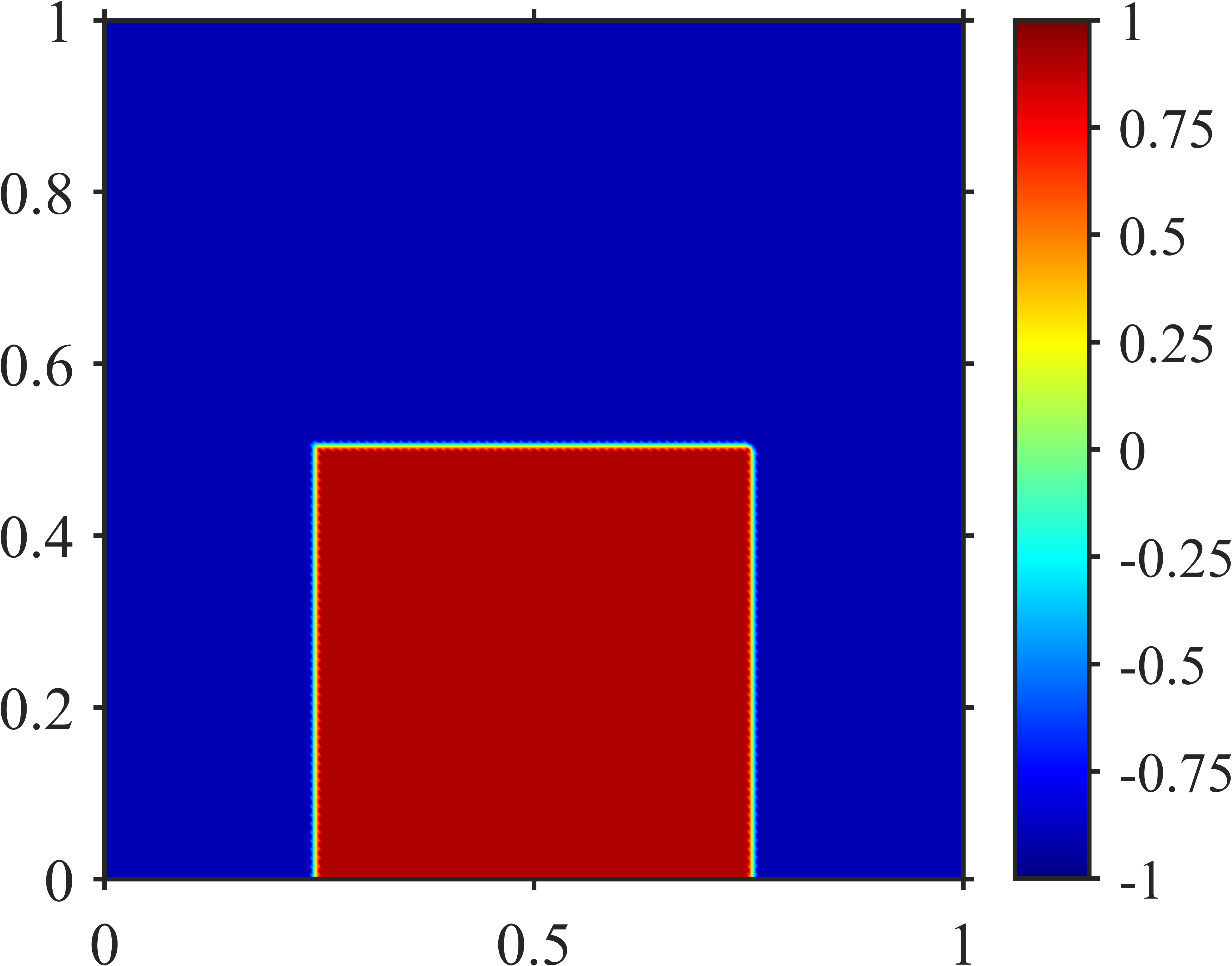}
						\caption{\(t=0\)}
					\end{subfigure}
				\hfill
				\begin{subfigure}[t]{0.23\textwidth}
						\centering
						\maybeincludegraphics[width=\textwidth]{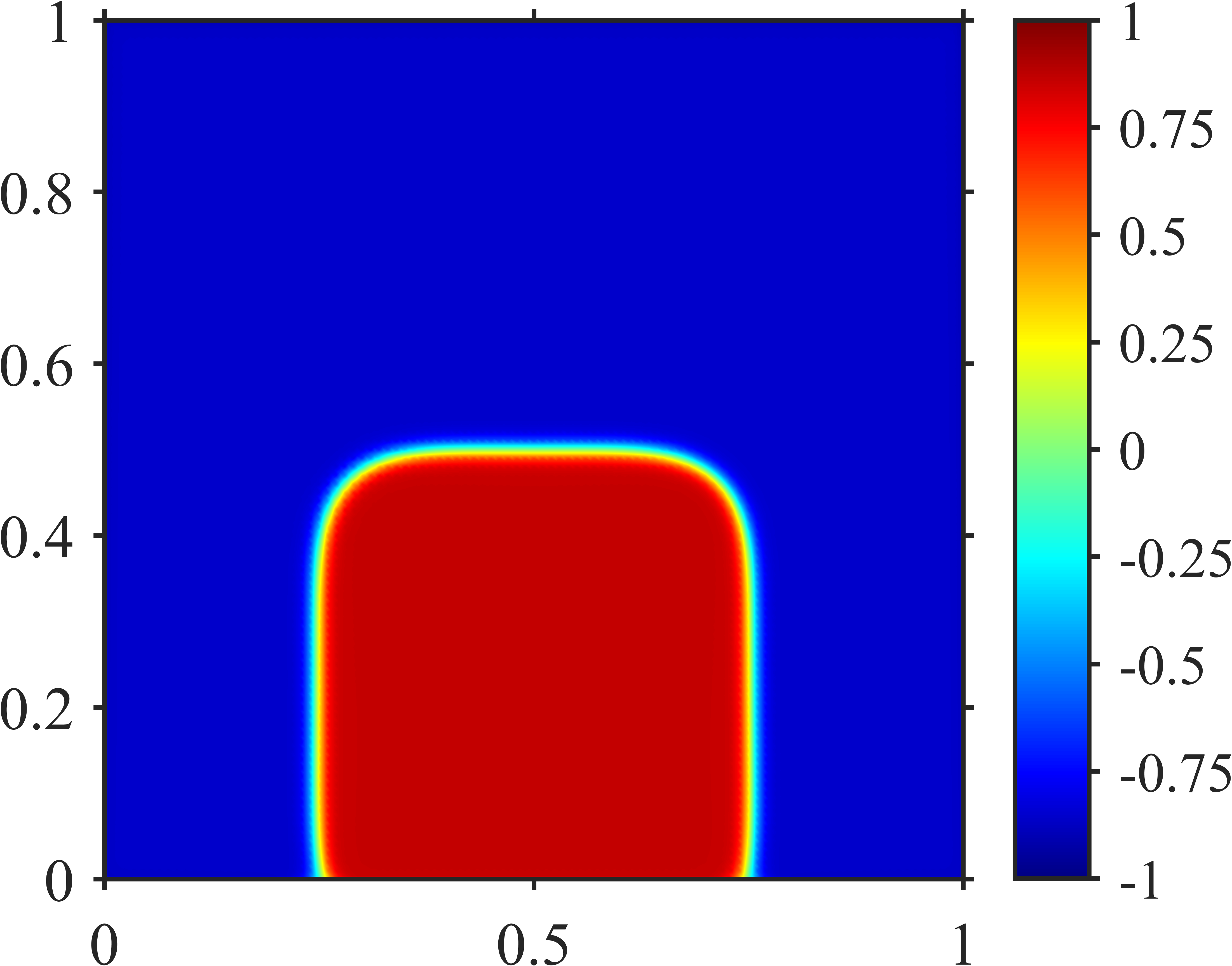}
						\caption{\(t=0.001\)}
					\end{subfigure}
				\hfill
				\begin{subfigure}[t]{0.23\textwidth}
						\centering
						\maybeincludegraphics[width=\textwidth]{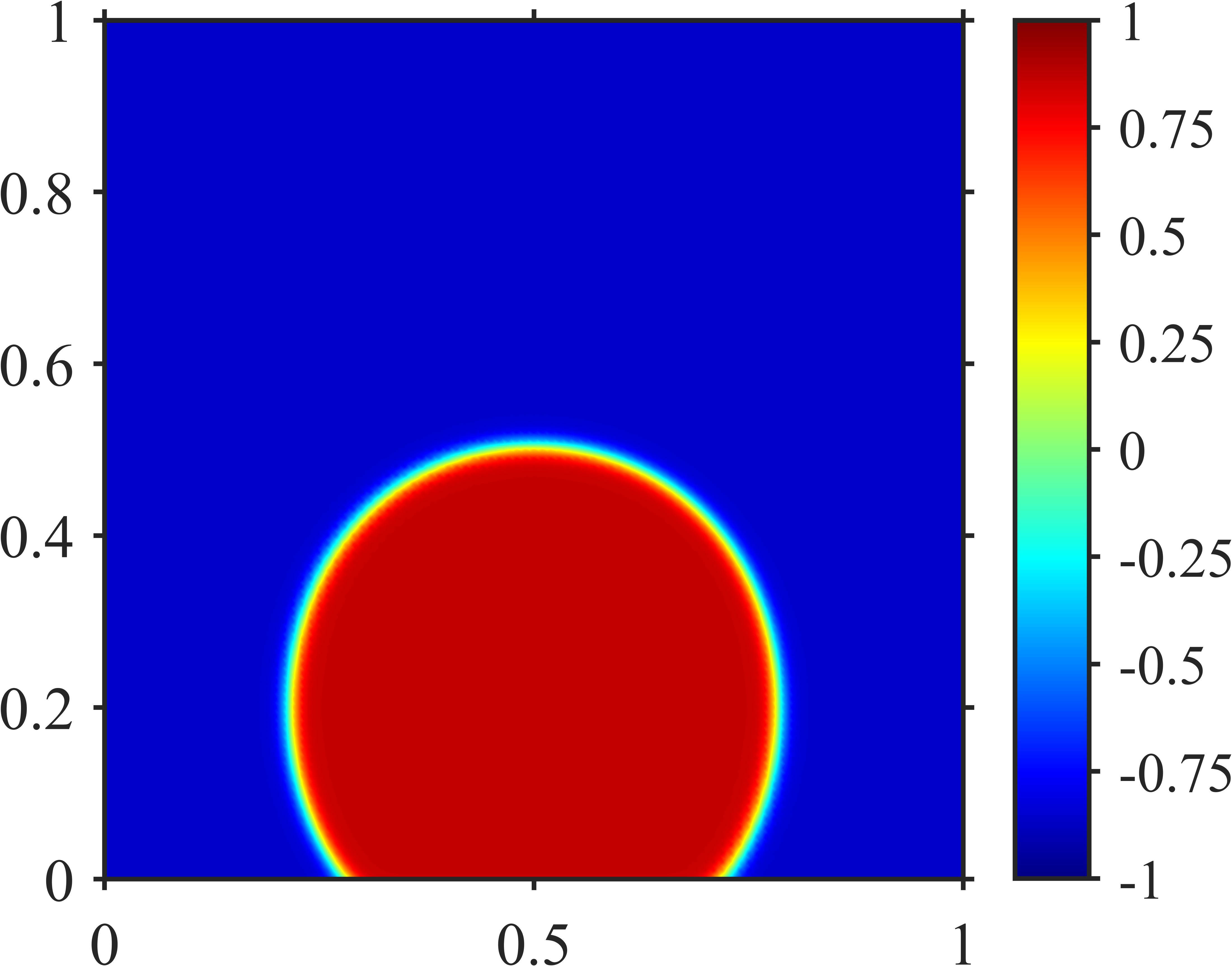}
						\caption{\(t=0.01\)}
					\end{subfigure}
				\hfill
				\begin{subfigure}[t]{0.23\textwidth}
						\centering
						\maybeincludegraphics[width=\textwidth]{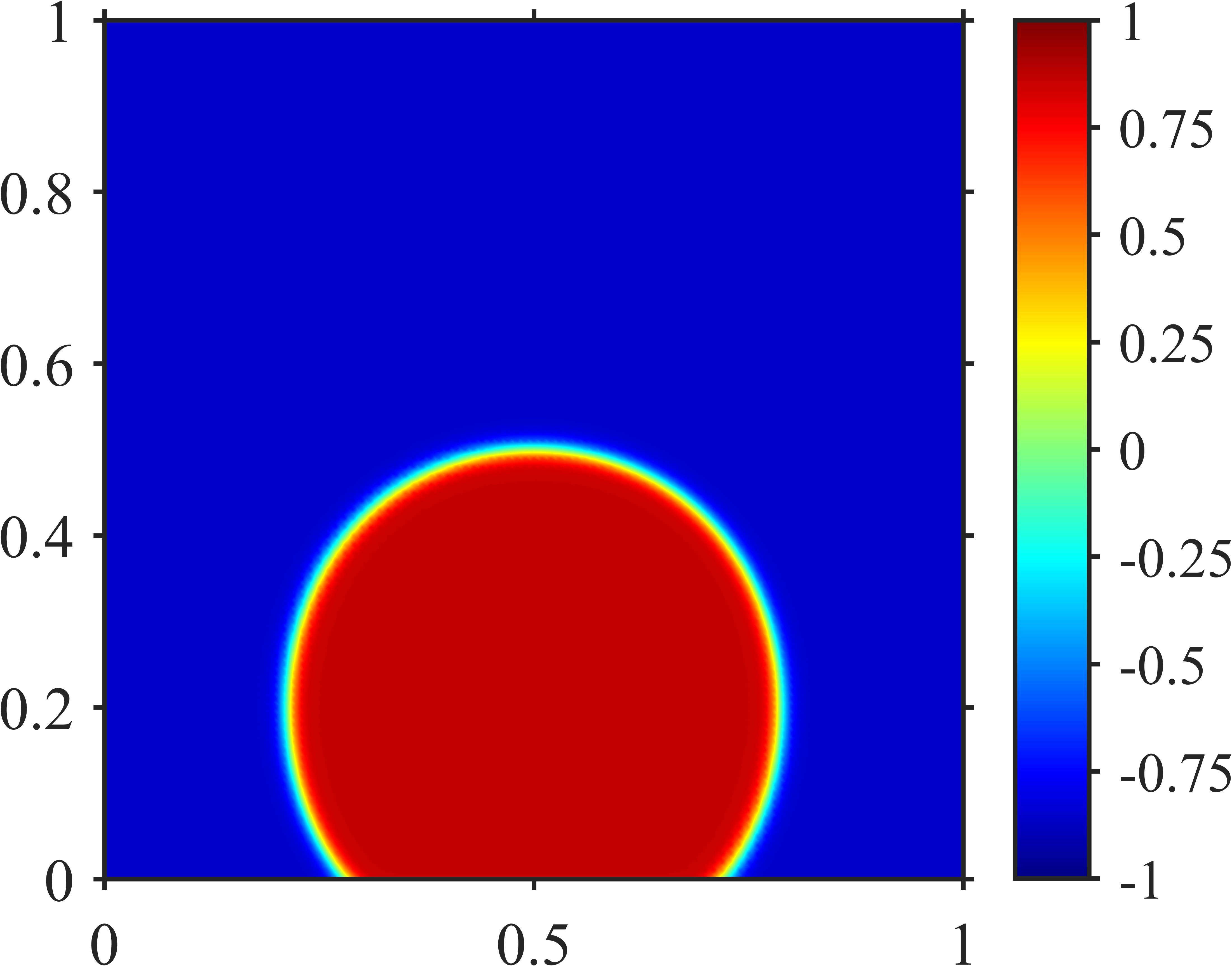}
						\caption{\(t=0.025\)}
				\end{subfigure}
				\caption{
					Snapshots of the phase field during attached-droplet relaxation.
					}
				\label{fig:droplet-evolution}
			\end{figure}

\begin{figure}[H]
				\centering
				\begin{subfigure}[t]{0.32\textwidth}
						\centering
						\maybeincludegraphics[width=\textwidth]{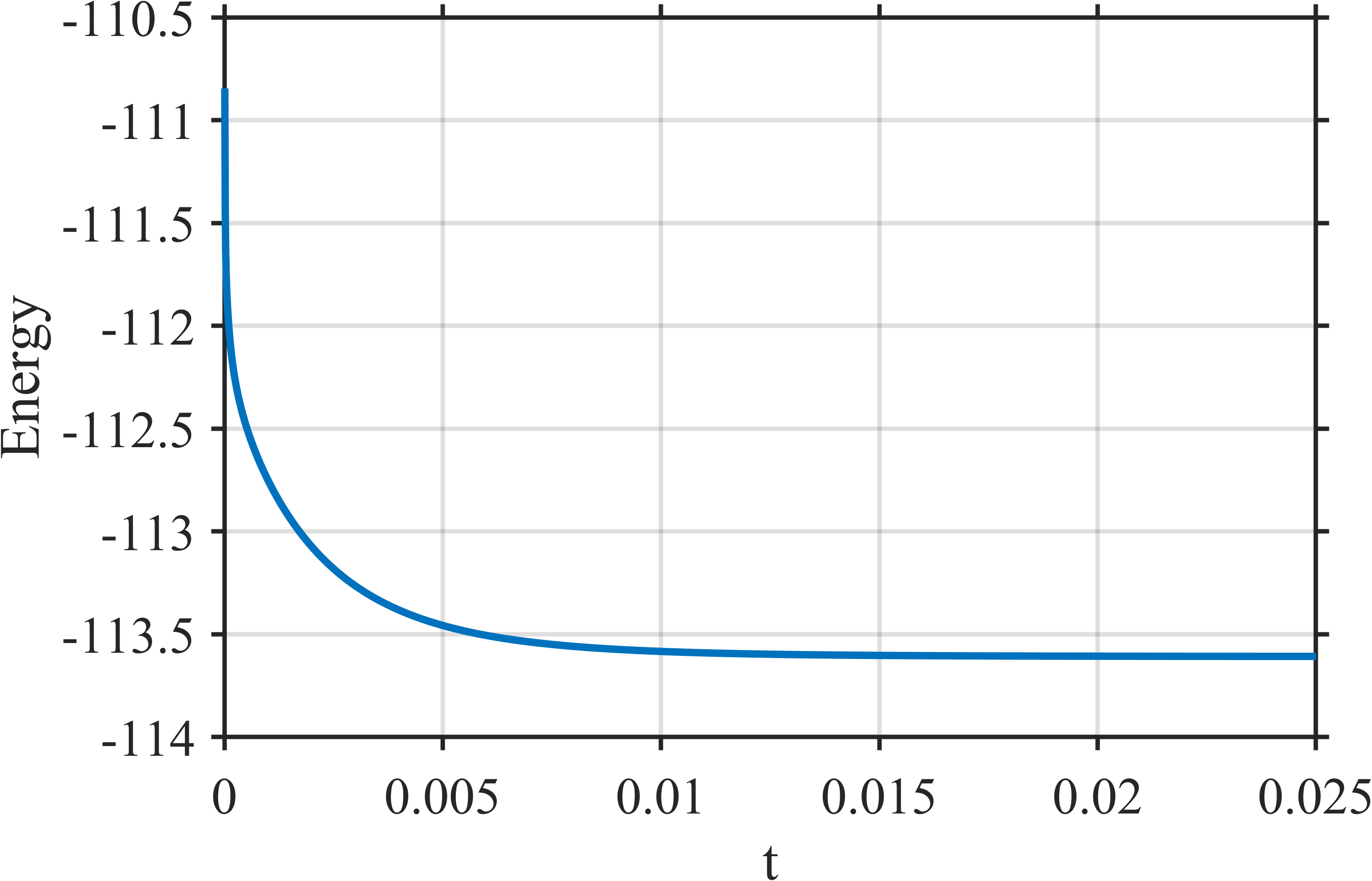}
						\caption{Energy}
					\end{subfigure}
				\hfill
				\begin{subfigure}[t]{0.32\textwidth}
						\centering
						\maybeincludegraphics[width=\textwidth]{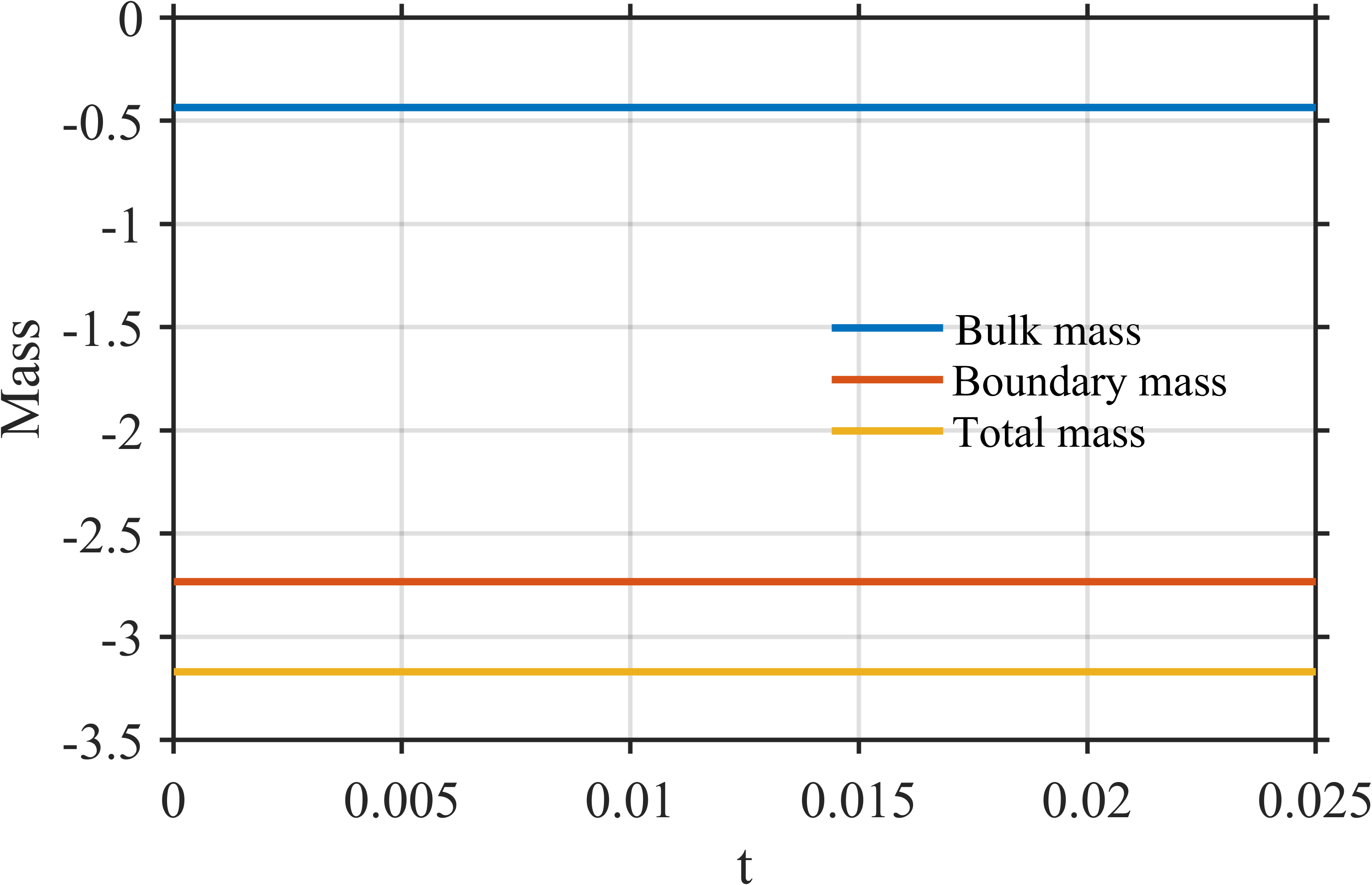}
						\caption{Mass}
					\end{subfigure}
				\hfill
				\begin{subfigure}[t]{0.32\textwidth}
						\centering
						\maybeincludegraphics[width=\textwidth]{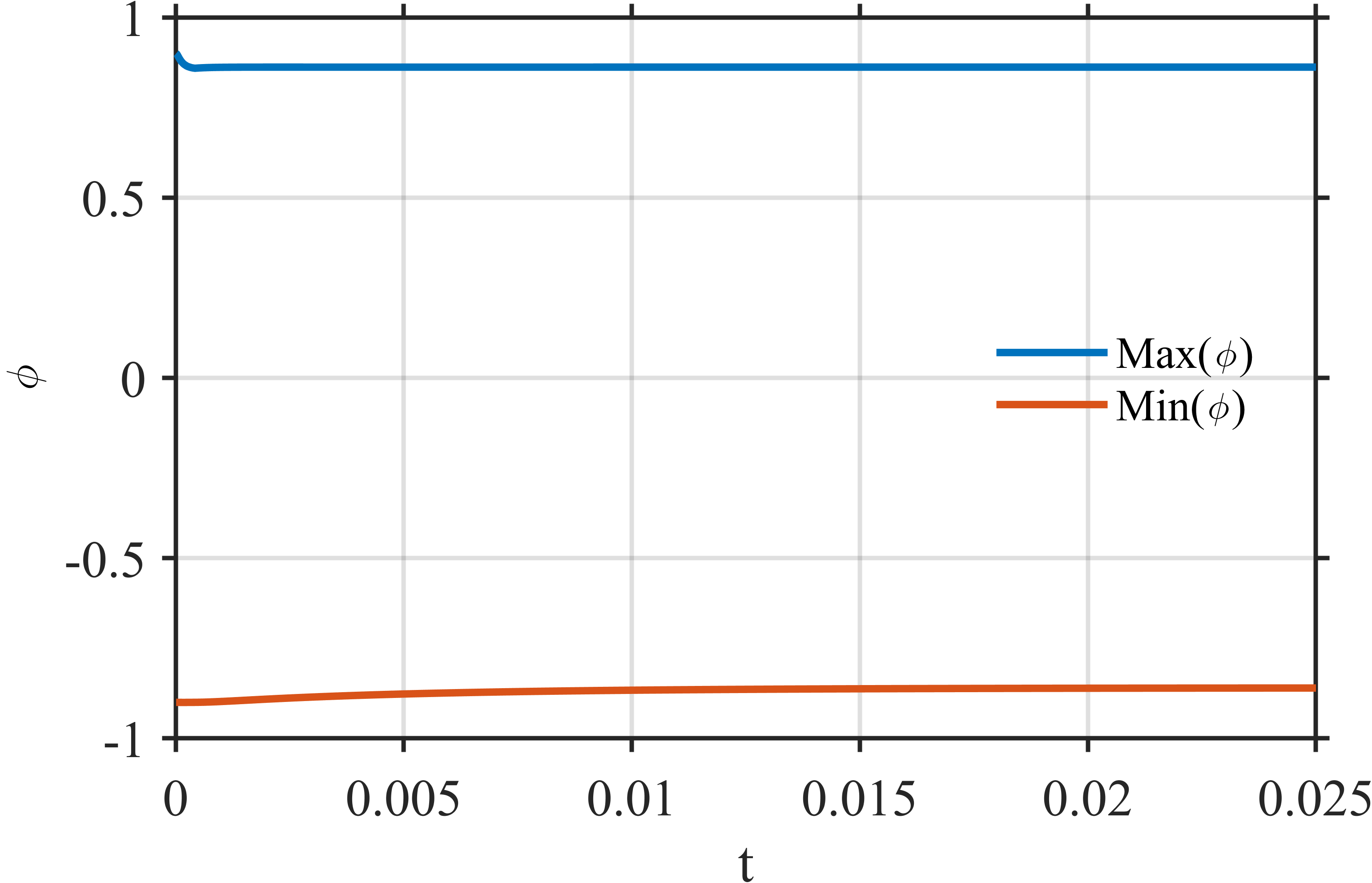}
						\caption{Max-min values}
					\end{subfigure}
				\caption{Evolution of the discrete energy, mass, maximum and minimum values for the attached-droplet test.}
				\label{fig:energy-mass-maxmin}
			\end{figure}

		Figure~\ref{fig:droplet-evolution} shows the deformation process of the
		droplet. The initially
		sharp corners are rapidly smoothed, and the interface evolves toward a rounded
		shape. 
		Figure~\ref{fig:energy-mass-maxmin} reports the discrete energy, the mass
		evolution, and the extrema of the phase-field variable. The energy decays
		monotonically, the total mass is conserved up to numerical accuracy, and the
		maximum and minimum values remain within the physical range. These observations
		are consistent with the theoretical energy stability, mass conservation, and
		positivity-preserving properties.
		
	\subsection{Phase separation on different computational domains}
	\label{subsec:different-domains}
	 The purpose of this experiment is to demonstrate that the proposed finite element scheme can
	 be applied to both polygonal and curved domains, and to illustrate the influence
	 of computational geometry on the phase separation process. The parameters are
	 taken as
	 \[
	 \varepsilon=\delta=0.02,
	 \qquad
	 \theta_0=3,
	 \qquad
	 \tau=2\times 10^{-4}.
	 \]
	 
\begin{figure}[H]
	 	\centering
	 	\begin{subfigure}[t]{0.23\textwidth}
	 		\centering
	 		\maybeincludegraphics[width=\textwidth]{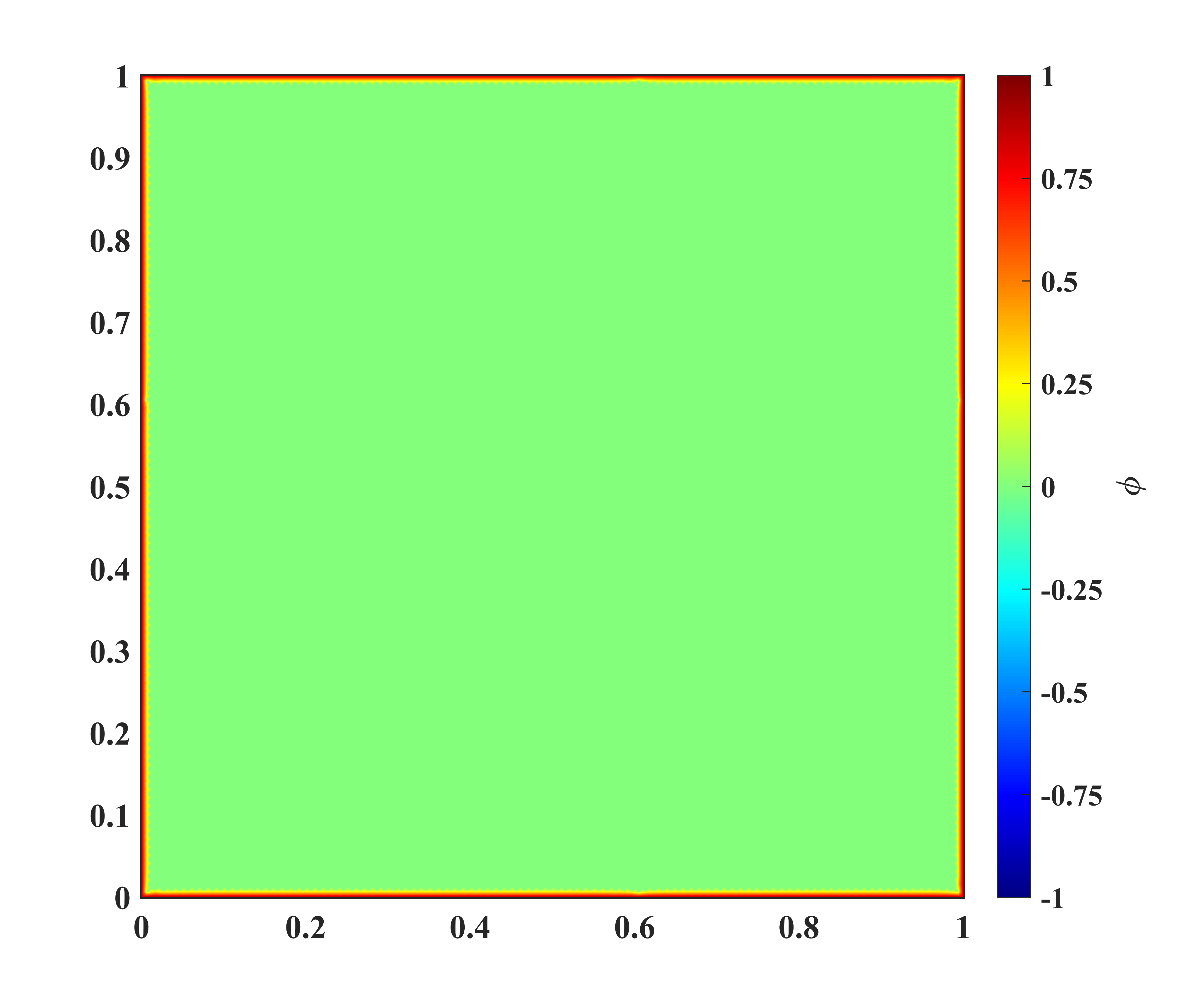}
	 		\caption{\(t=0\)}
	 	\end{subfigure}
	 	\hfill
	 	\begin{subfigure}[t]{0.23\textwidth}
	 		\centering
	 		\maybeincludegraphics[width=\textwidth]{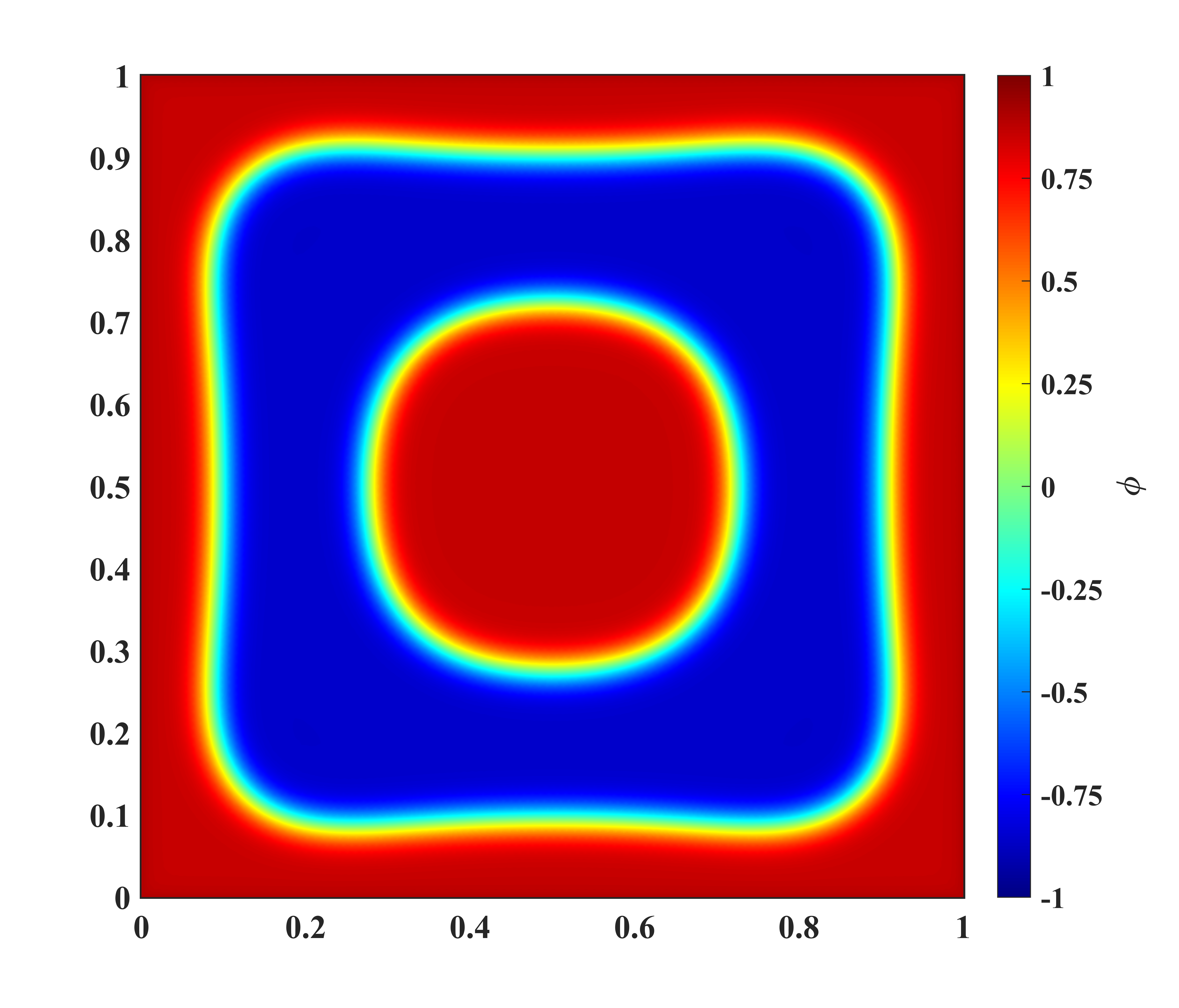}
	 		\caption{\(t=0.01\)}
	 	\end{subfigure}
	 	\hfill
	 	\begin{subfigure}[t]{0.23\textwidth}
	 		\centering
	 		\maybeincludegraphics[width=\textwidth]{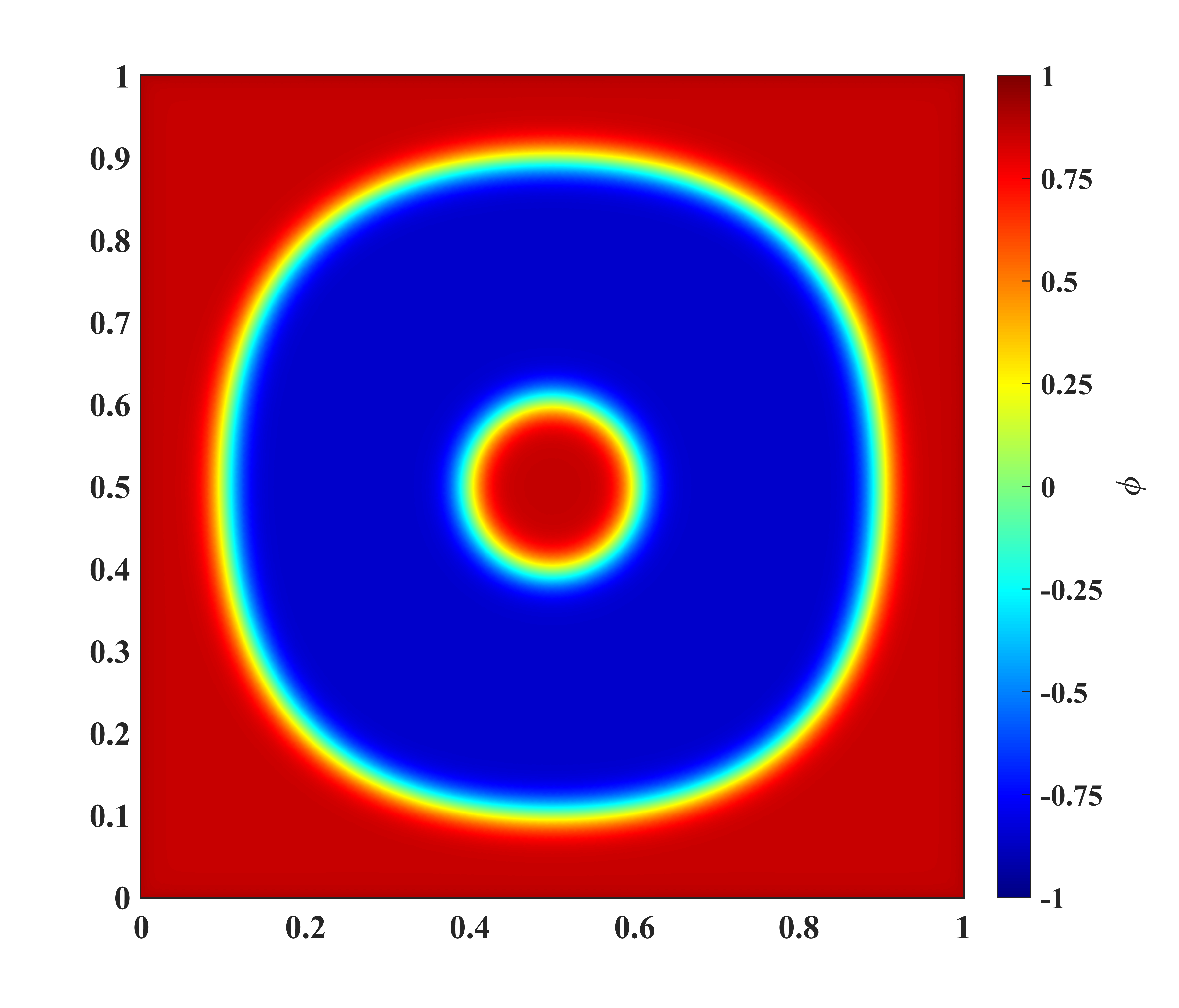}
	 		\caption{\(t=0.05\)}
	 	\end{subfigure}
	 	\hfill
	 	\begin{subfigure}[t]{0.23\textwidth}
	 		\centering
	 		\maybeincludegraphics[width=\textwidth]{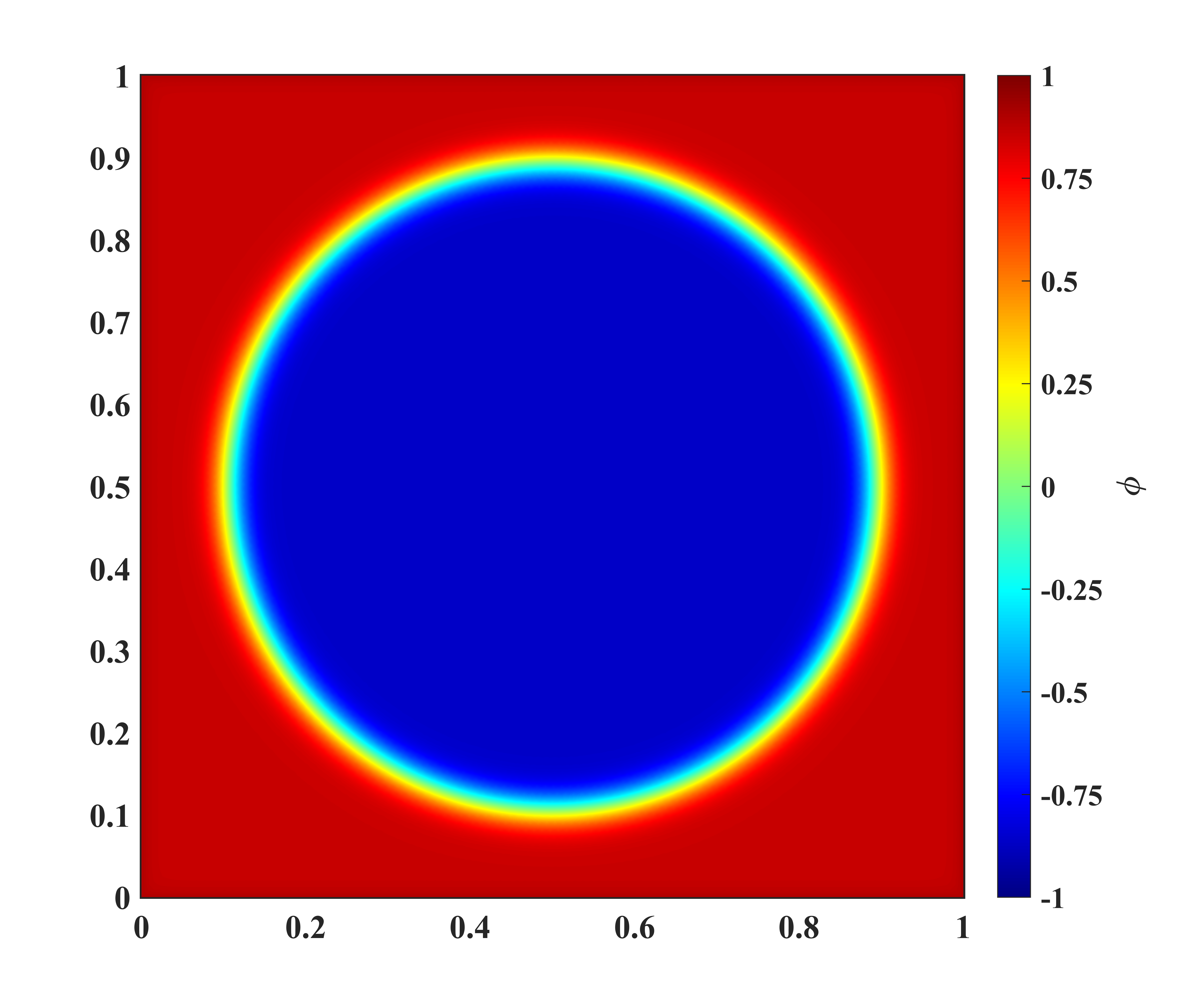}
	 		\caption{\(t=0.15\)}
	 	\end{subfigure}
	 	\caption{Phase evolution on the square domain \(\Omega_1\).}
	 	\label{fig:domain1-evolution}
	 \end{figure}

\begin{figure}[H]
	 	\centering
	 	\begin{subfigure}[t]{0.32\textwidth}
	 		\centering
	 		\maybeincludegraphics[width=\textwidth]{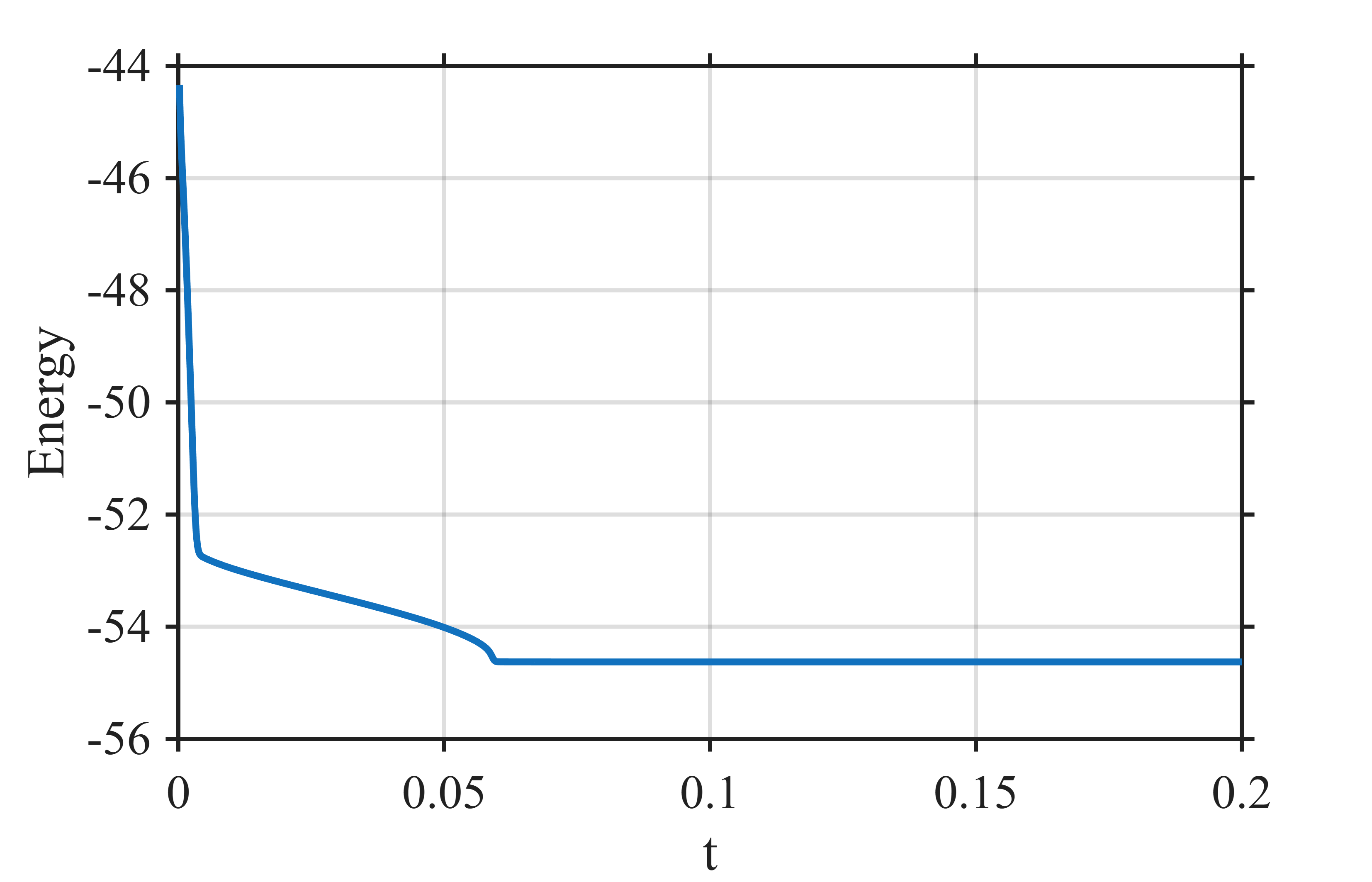}
	 		\caption{Discrete energy}
	 		\label{fig:domain1-energy}
	 	\end{subfigure}
	 	\hfill
	 		 	\begin{subfigure}[t]{0.32\textwidth}
	 		\centering
\maybeincludegraphics[width=\textwidth]{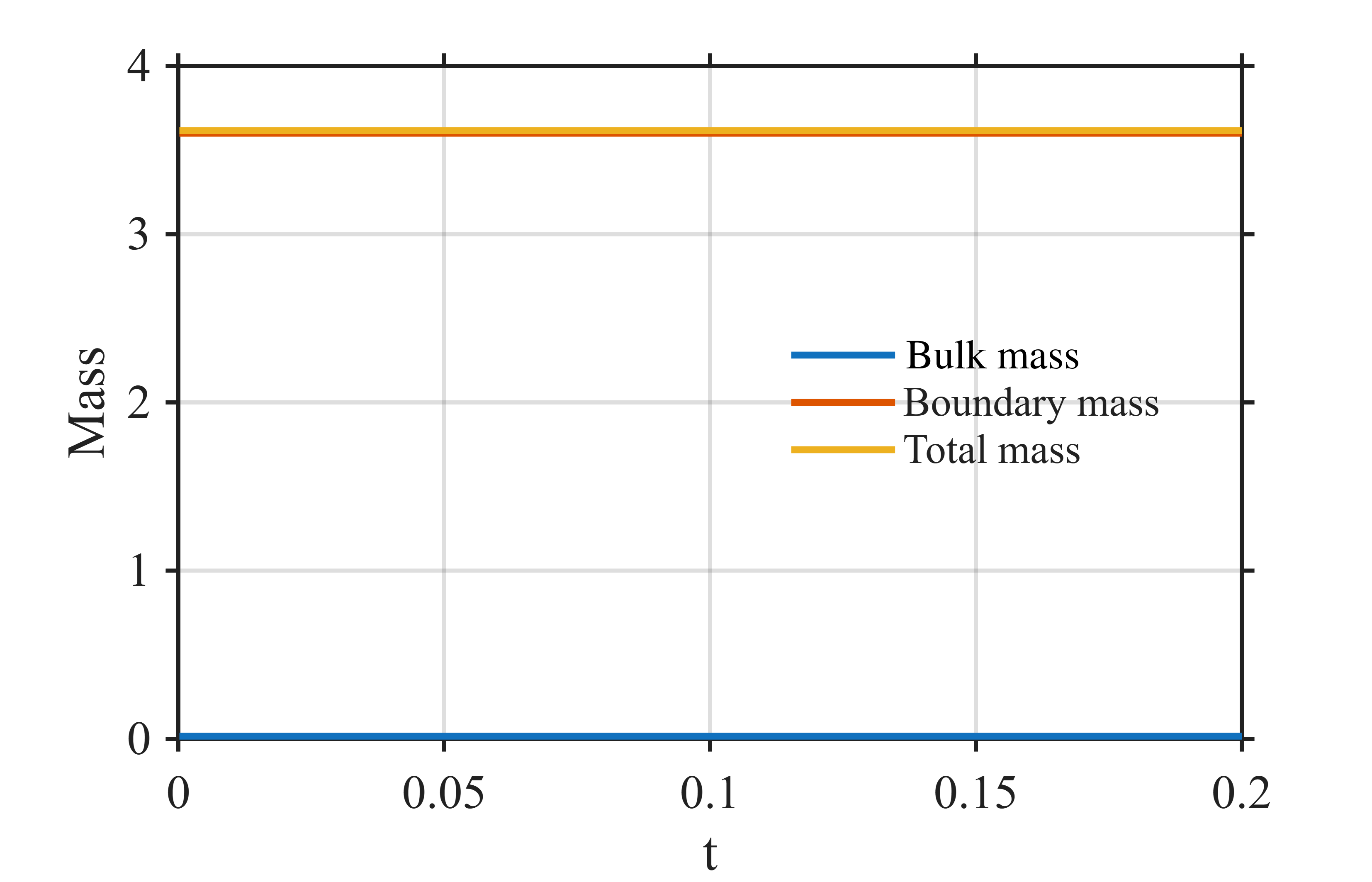}
	 		\caption{Mass}
	 		\label{fig:domain1-mass}
	 	\end{subfigure}
	 	\hfill
	 	\begin{subfigure}[t]{0.32\textwidth}
	 		\centering
\maybeincludegraphics[width=\textwidth]{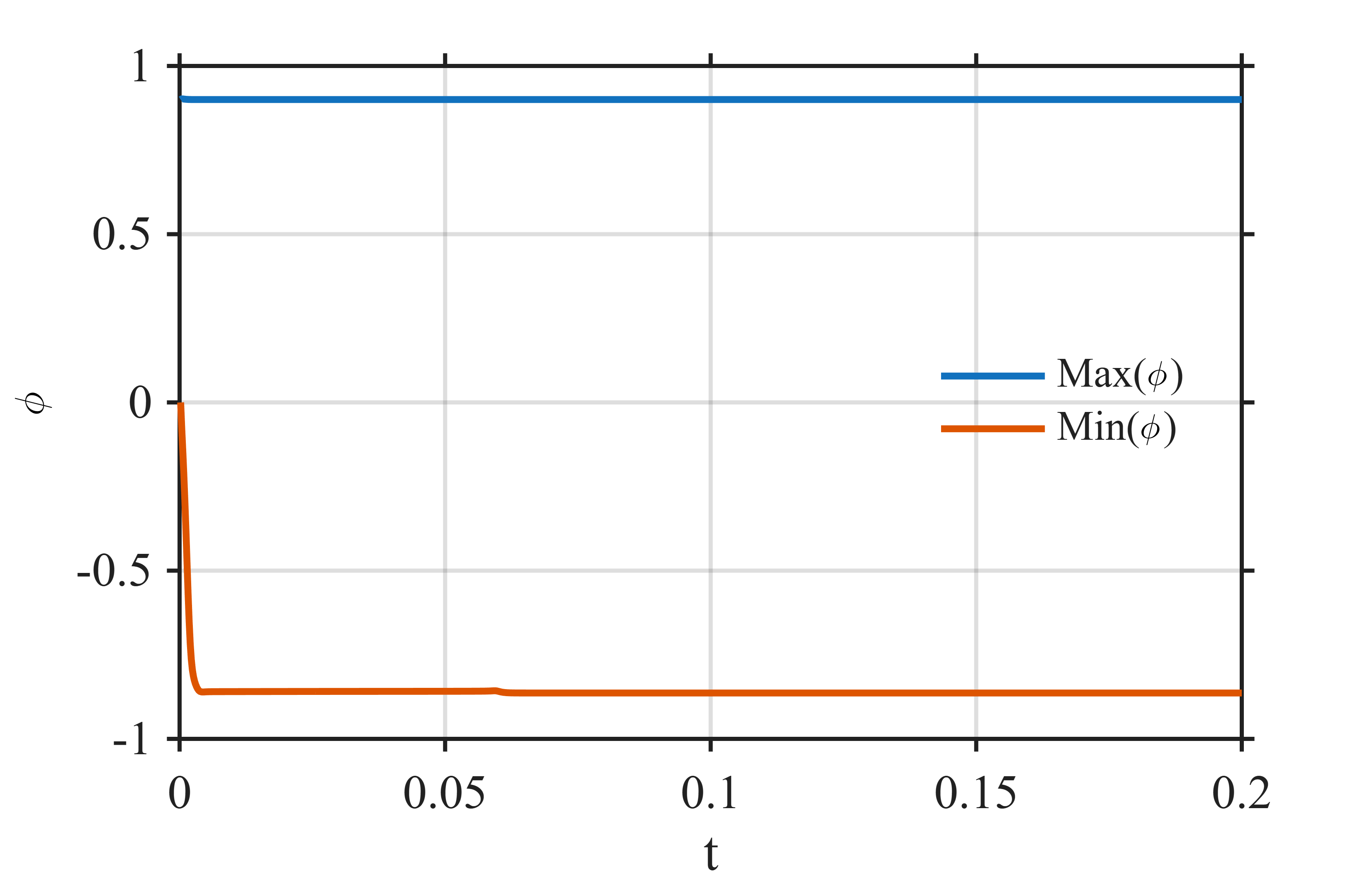}
	 		\caption{Max--min values}
	 		\label{fig:domain1-bound}
	 	\end{subfigure}
	 	\caption{Evolution of the discrete energy, mass, maximum and minimum values on the square domain \(\Omega_1\).}
	 	\label{fig:domain1-energy-bound}
	 \end{figure}

	  We consider two computational domains. The first domain is the square domain
	 \(\Omega_1=(0,1)\times(0,1).\)
	 The initial value is set to \(\phi=0.9\) at the boundary nodes and
	 \(\phi=0\) at the interior nodes. The corresponding evolution is
	 shown in Fig.~\ref{fig:domain1-evolution}. The evolution is basically consistent with the numerical results reported in
	 \cite{BaoZhang2021}: the boundary induced phase gradually evolves into
	 separated interfacial patterns. 
	 The corresponding energy evolution, mass evolution, and the histories of the
	 maximum and minimum values in Fig.~\ref{fig:domain1-energy-bound} show that the discrete energy decreases
	 monotonically, the mass is conserved, and the numerical solution remains
	 strictly separated from the singular values.
	
\begin{figure}[H]
	 	\centering
	 	\begin{subfigure}[t]{0.23\textwidth}
	 		\centering
	 		\maybeincludegraphics[width=\textwidth]{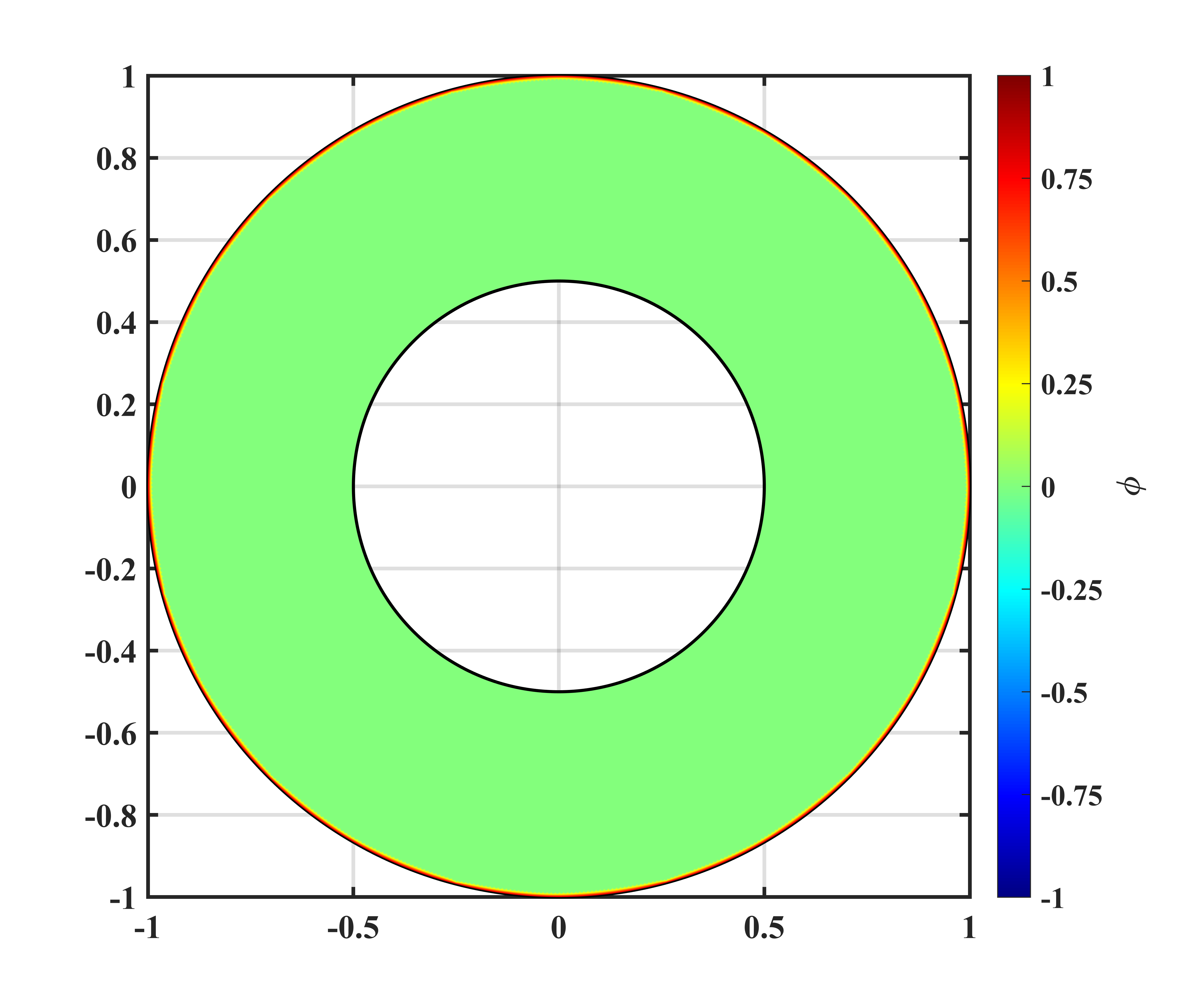}
	 		\caption{\(t=0\)}
	 	\end{subfigure}
	 	\hfill
	 	\begin{subfigure}[t]{0.23\textwidth}
	 		\centering
	 		\maybeincludegraphics[width=\textwidth]{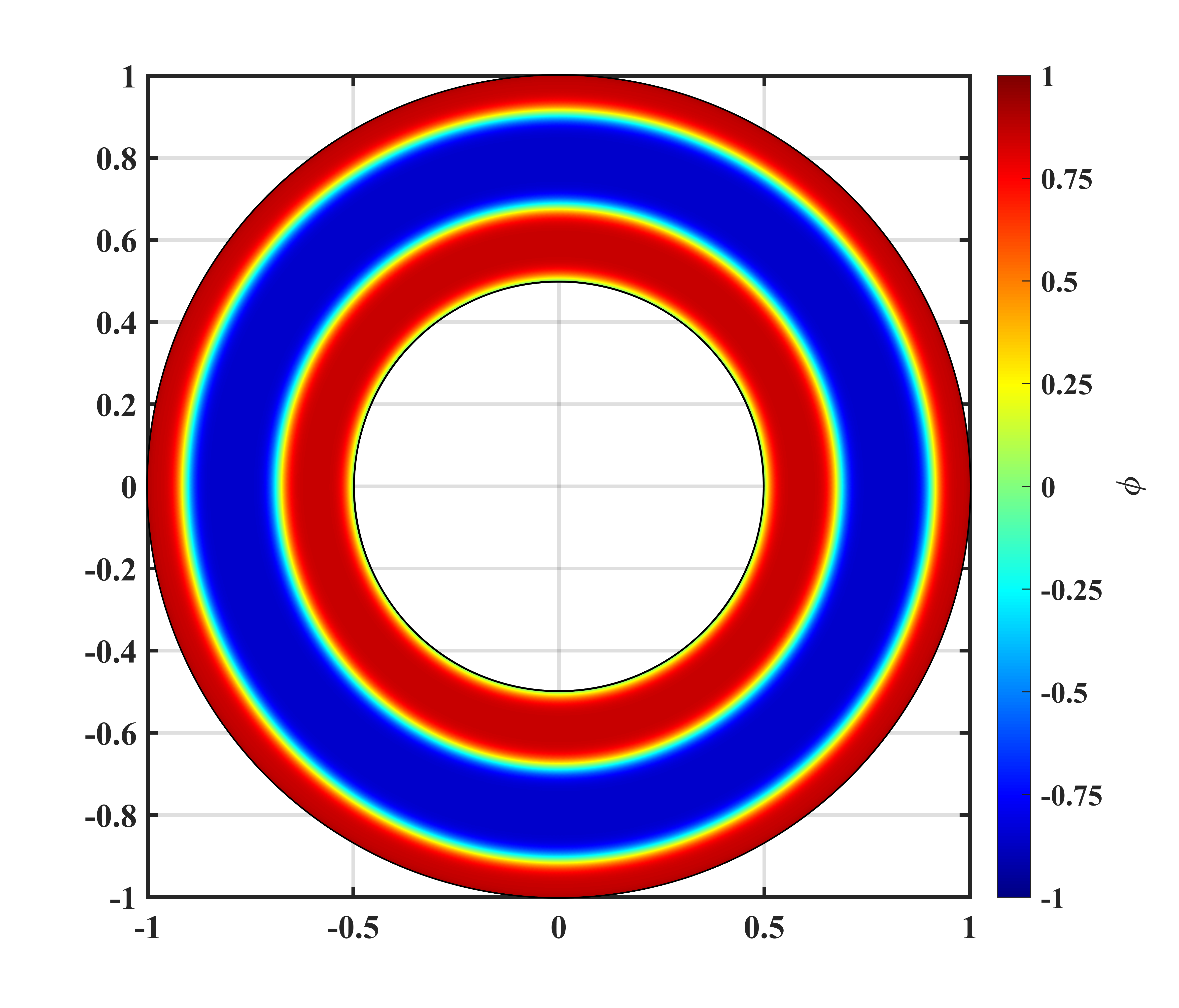}
	 		\caption{\(t=0.01\)}
	 	\end{subfigure}
	 	\hfill
	 	\begin{subfigure}[t]{0.23\textwidth}
	 		\centering
	 		\maybeincludegraphics[width=\textwidth]{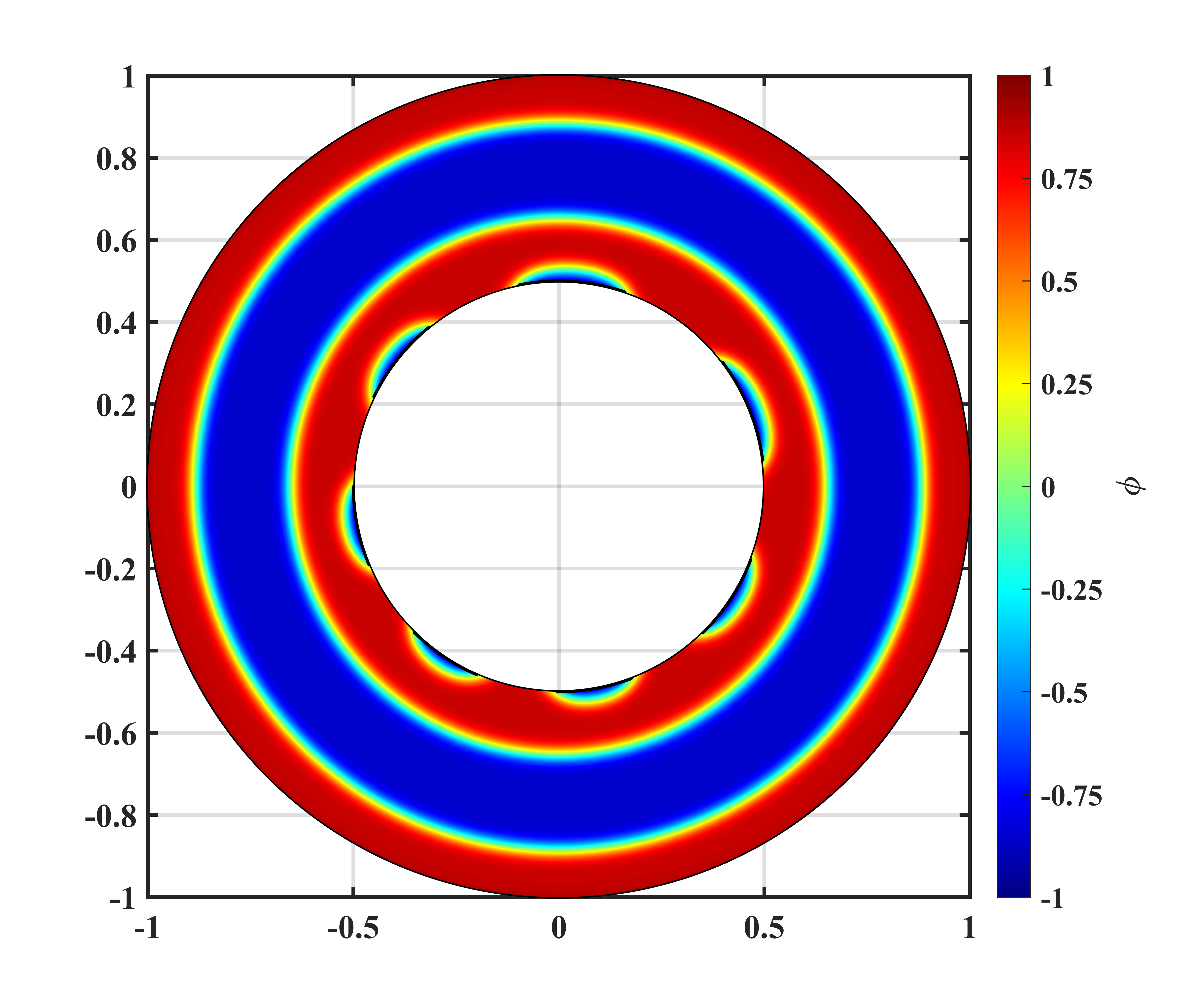}
	 		\caption{\(t=0.05\)}
	 	\end{subfigure}
	 	\hfill
	 	\begin{subfigure}[t]{0.23\textwidth}
	 		\centering
	 		\maybeincludegraphics[width=\textwidth]{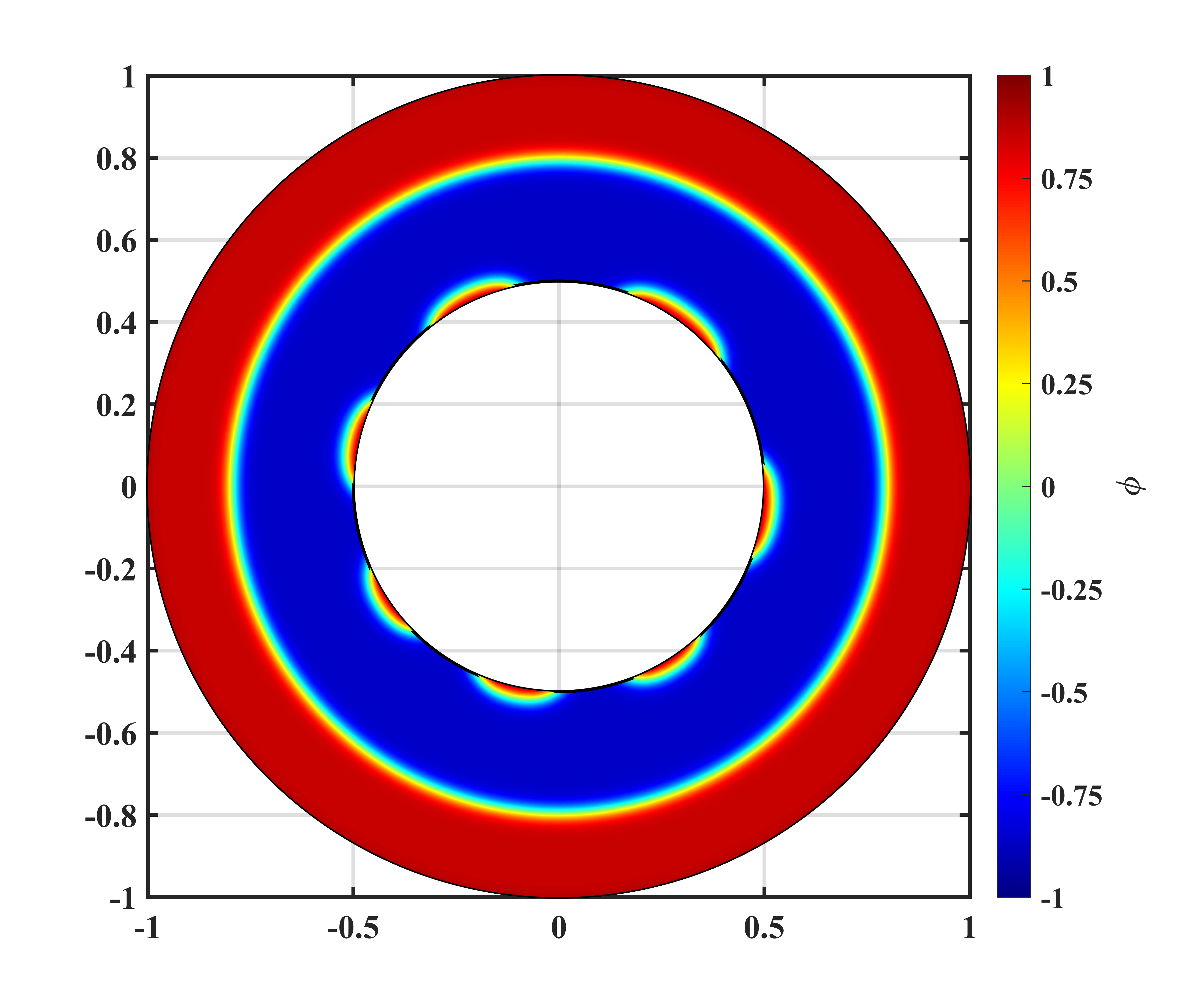}
	 		\caption{\(t=0.15\)}
	 	\end{subfigure}
	 	\caption{Phase evolution on the concentric annular domain \(\Omega_2\).}
	 	\label{fig:domain2-evolution}
	 \end{figure}

\begin{figure}[H]
	 	\centering
	 	\begin{subfigure}[t]{0.32\textwidth}
	 		\centering
	 		\maybeincludegraphics[width=\textwidth]{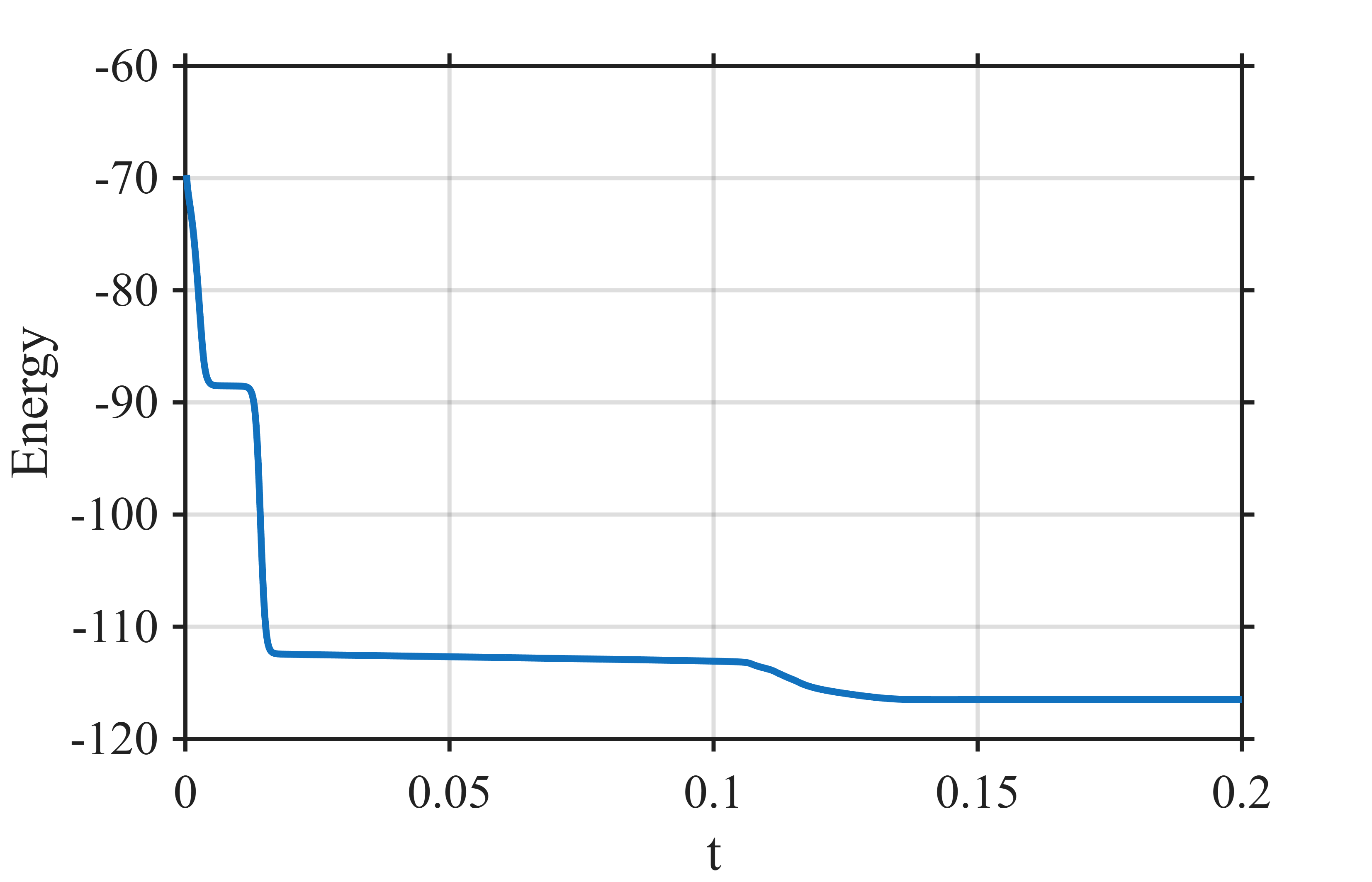}
	 		\caption{Discrete energy}
	 		\label{fig:domain2-energy}
	 	\end{subfigure}
	 	\hfill
	 		 	\begin{subfigure}[t]{0.32\textwidth}
	 		\centering
	 		\maybeincludegraphics[width=\textwidth]{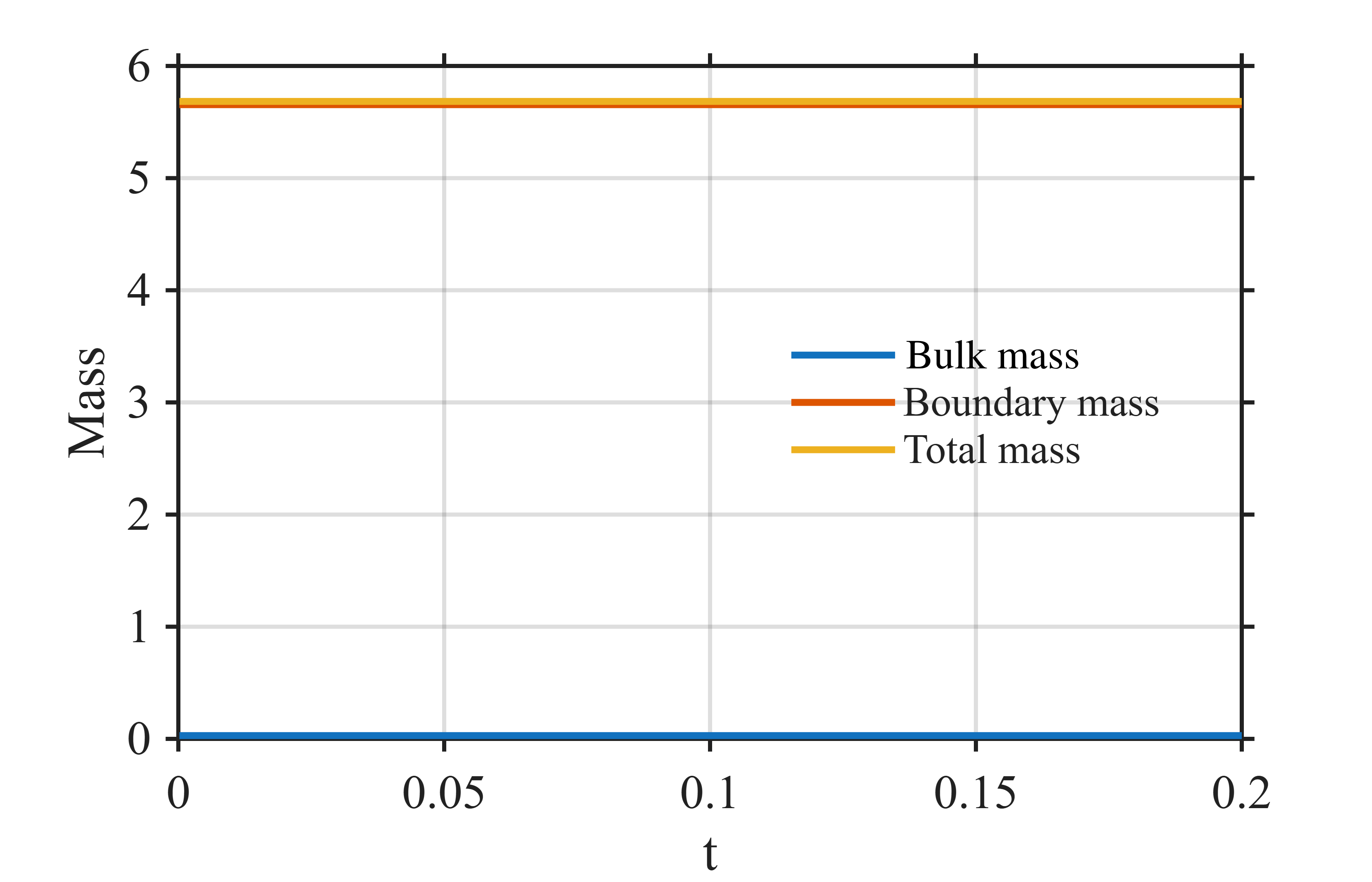}
	 		\caption{Mass}
	 		\label{fig:domain2-mass}
	 	\end{subfigure}
	 	\hfill
	 	\begin{subfigure}[t]{0.32\textwidth}
	 		\centering
	 		\maybeincludegraphics[width=\textwidth]{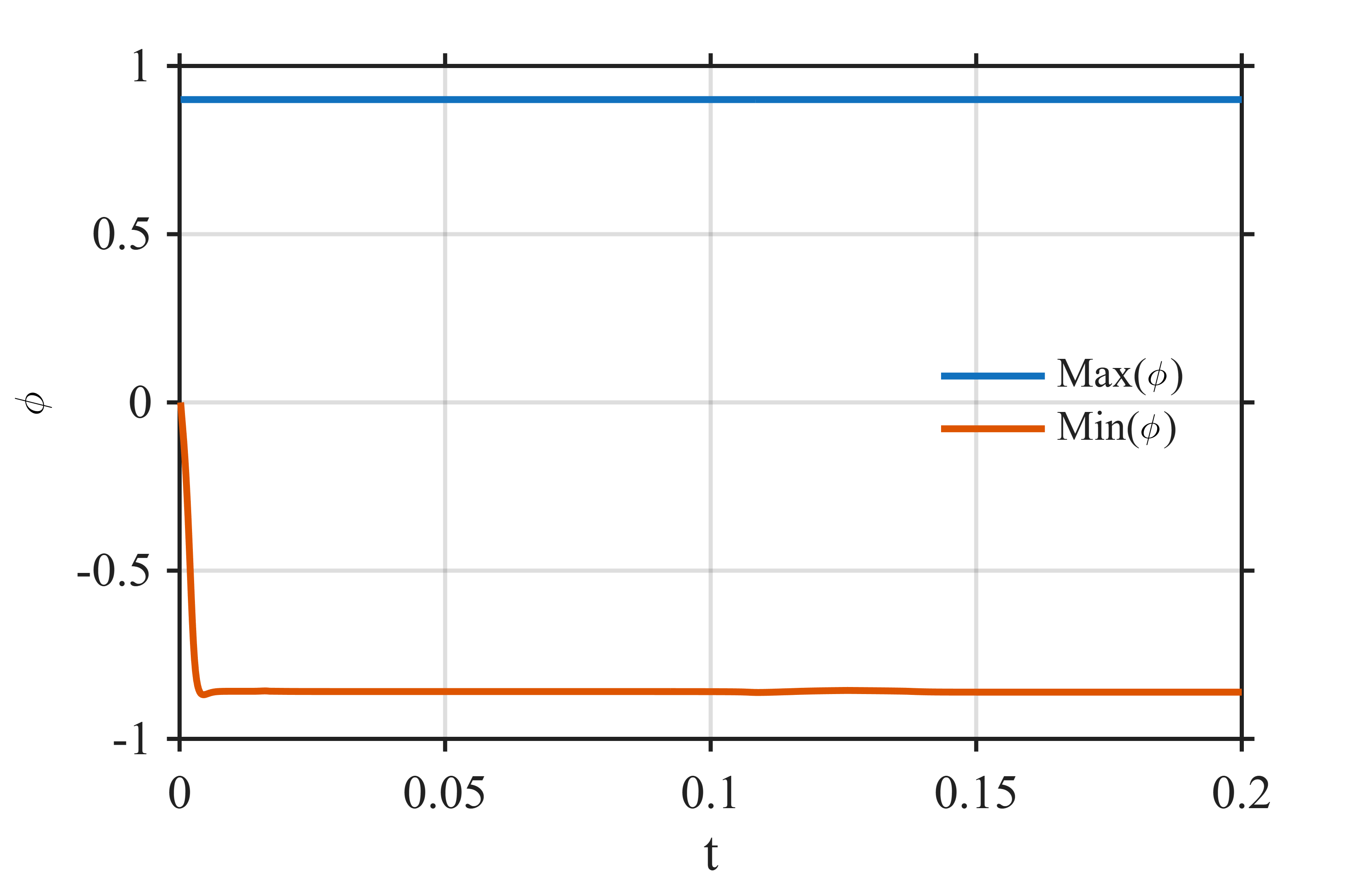}
	 		\caption{Max--min values}
	 		\label{fig:domain2-bound}
	 	\end{subfigure}
	 	\caption{Evolution of the discrete energy, mass, maximum and minimum values on the concentric annular domain \(\Omega_2\).}
	 	\label{fig:domain2-energy-bound}
	 \end{figure}

		 	 The second domain is the concentric annular domain
	\(\Omega_2=\{(x,y):0.5^2<x^2+y^2<1\}.\)
	The initial value is set to \(\phi=0.9\) on the outer boundary and
	\(\phi=0\) elsewhere. The corresponding evolution is shown
	in Fig.~\ref{fig:domain2-evolution}. In the concentric annular domain, the evolution remains nearly symmetric. As in
	the square-domain case, the boundary-induced phase gradually separates and
	forms interfacial patterns. 
	The corresponding energy evolution, mass evolution, and the histories of the
	maximum and minimum values in Fig.~\ref{fig:domain2-energy-bound} show that the discrete energy decreases
	monotonically, the mass is conserved, and the numerical solution remains
	strictly separated from the singular values.
	 	
\subsection{Application to growth dynamics in confined domains}
\label{subsec:confined-domains}

We finally present an application test for phase evolution in confined
domains. Here, we apply the proposed mass-lumped finite element scheme to a
growth-driven Cahn--Hilliard-type model for confined cell growth, which can be
viewed as an extension of gradient-flow problems with dynamic boundary
conditions. Such a modeling idea was used in Li et al.~\cite{LiJeongShinKim2013}
to simulate the cell-growth experiments of Minc et al.~\cite{MincBurgessChang2011},
where sea urchin embryos were placed in microfabricated chambers with different
geometries. In that model, a source term is added to the Cahn--Hilliard equation
so that the cell grows until its area is doubled, and then the source term is
switched off. The problem was solved by a conservative finite difference method
on Cartesian grids, where complex boundaries require special grid-point
classification and boundary treatment to preserve mass. In contrast, the
present finite element method can be applied directly to triangulated physical
domains, without such Cartesian-grid boundary construction.

Following the same growth mechanism, we add a source term to the bulk
Cahn--Hilliard dynamics before the prescribed amount of growth is reached. This
can be viewed as an extension of the Flory--Huggins--Cahn--Hilliard model with
dynamic boundary conditions, in which a static Dirichlet condition is avoided.
	We consider three typical confined domains:
	\begin{align*}
		\Omega_{\rm c}
		&=
		\{(x,y)\in\mathbb R^2:\ x^2+y^2<0.8^2\},
		\\
		\Omega_{\rm s}
		&=
		\operatorname{polygon}\{P_0,P_1,\ldots,P_9\},
		\qquad
		P_k=(r_k\cos\theta_k,r_k\sin\theta_k),
		\\
		\Omega_{\rm d}
		&=
		\{(x,y): -0.72<x<0.72,\ y_b(x)<y<y_t(x)\}.
	\end{align*}
    Here, $\operatorname{polygon}\{P_0,\ldots,P_9\}$ denotes the open
    region enclosed by the polygonal curve joining the listed vertices in
    order, including the closing edge from $P_9$ to $P_0$.
	In the star-shaped domain $\Omega_s$,
	\[
	\theta_k=\frac{\pi}{2}+\frac{k\pi}{5},
	\qquad
	r_k=
	\begin{cases}
		1, & k\ \text{is even},\\
		0.4, & k\ \text{is odd},
	\end{cases}
	\qquad k=0,1,\ldots,9.
	\]
	In the droplet-shaped domain $\Omega_d$,
	\[
	y_t(x)=0.90-\frac{1.10}{0.72}|x|,
	\qquad
	y_b(x)=-0.20-0.50\sqrt{1-\frac{x^2}{0.72^2}} .
	\]
	Thus \(\Omega_{\rm c}\) is a radially symmetric reference domain,
	\(\Omega_{\rm s}\) is a non-convex polygonal domain with sharp tips, and
	\(\Omega_{\rm d}\) is bounded by two straight upper segments and a lower
	semi-elliptic boundary. 
	Each domain is partitioned by an unstructured triangular mesh with
	\(h=0.01\).
	
	The initial condition is chosen as
	\begin{equation*}
		\phi_0(x,y)
		=
		\begin{cases}
			0.9, & x^2+y^2\le 0.4^2,\\
			-0.9, & x^2+y^2>0.4^2.
		\end{cases}
	\end{equation*}
 During the growth stage, the bulk
	equation \eqref{eq:model-bulk-evolution} is modified as
	\begin{equation*}
		\partial_t\phi
		=
		\Delta\mu+\lambda(t)q(\phi),
		\qquad
		q(\phi)=\frac{(\phi^2-1)^2}{4}.
	\end{equation*}
	The growth coefficient is taken as
	\begin{equation*}
		\lambda(t)
		=
		\begin{cases}
			50, & A_+(t)<2A_+(0),\\
			0, & A_+(t)\ge 2A_+(0),
		\end{cases}
		\qquad
		A_+(t)
		=
		\int_{\Omega}
		\frac{\phi(x,t)+0.9}{1.8}\,\mathrm dx .
	\end{equation*}
During growth, the source term changes bulk mass conservation and
the energy structure, so this stage is a heuristic application beyond the
preceding analysis. When $A_+(t)\ge2A_+(0)$, we have $\lambda(t)=0$, and the
model reduces to the original Flory--Huggins--Cahn--Hilliard system with
Liu--Wu type dynamic boundary conditions. It is worth noting that the numerical solution is observed to satisfy
the nodal bounds $-1<\phi_h<1$ throughout the entire simulation,
including the growth stage.
The parameters are
$
\varepsilon=\delta=0.02,\, \theta_0=3,\, \tau=1.0\times10^{-3}.
	$

\begin{figure}[H]
		\centering
		\begin{subfigure}[t]{0.23\textwidth}
			\centering
			\maybeincludegraphics[width=\textwidth]{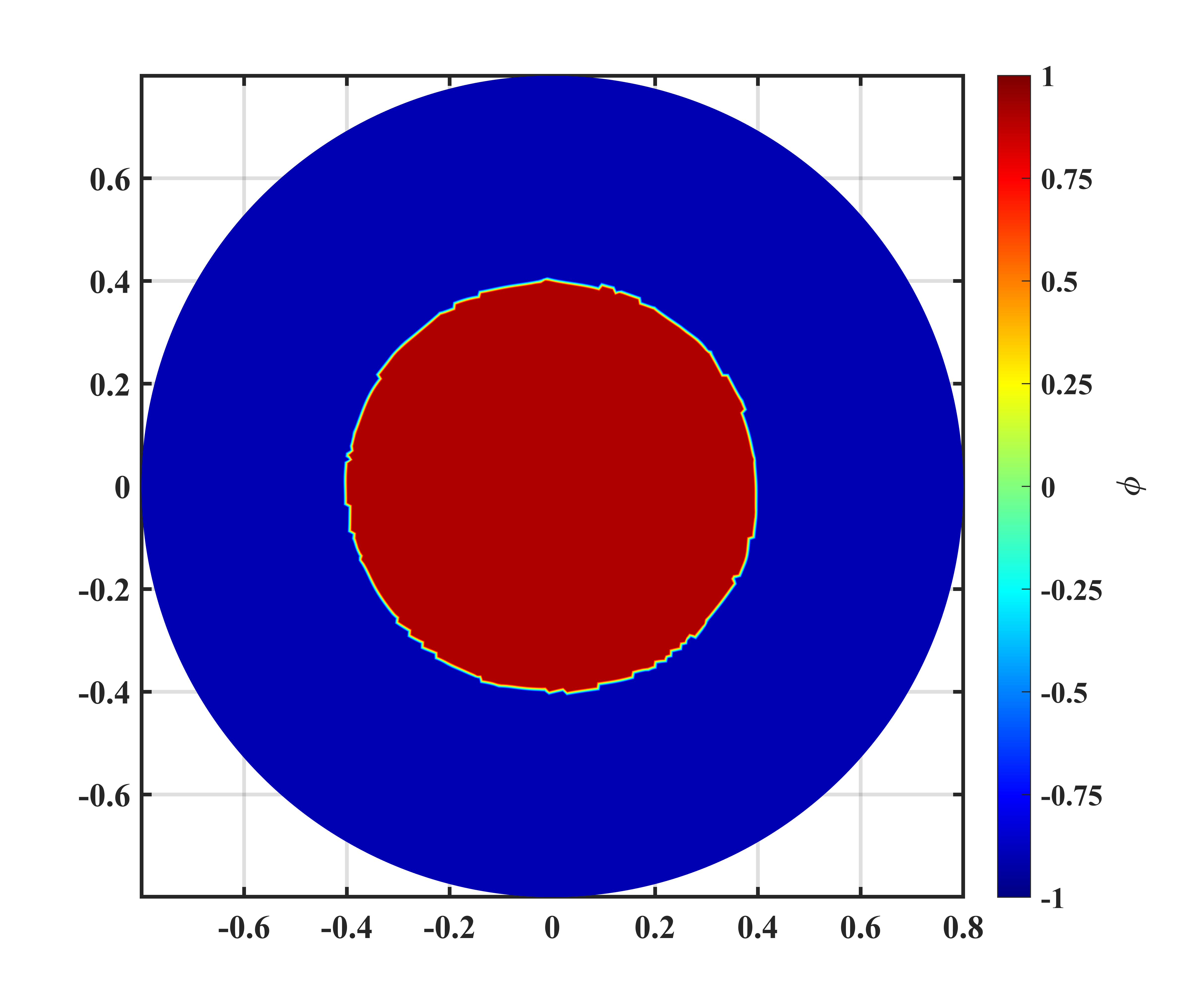}
			\caption{\(t=0\)}
		\end{subfigure}
		\hfill
		\begin{subfigure}[t]{0.23\textwidth}
			\centering
			\maybeincludegraphics[width=\textwidth]{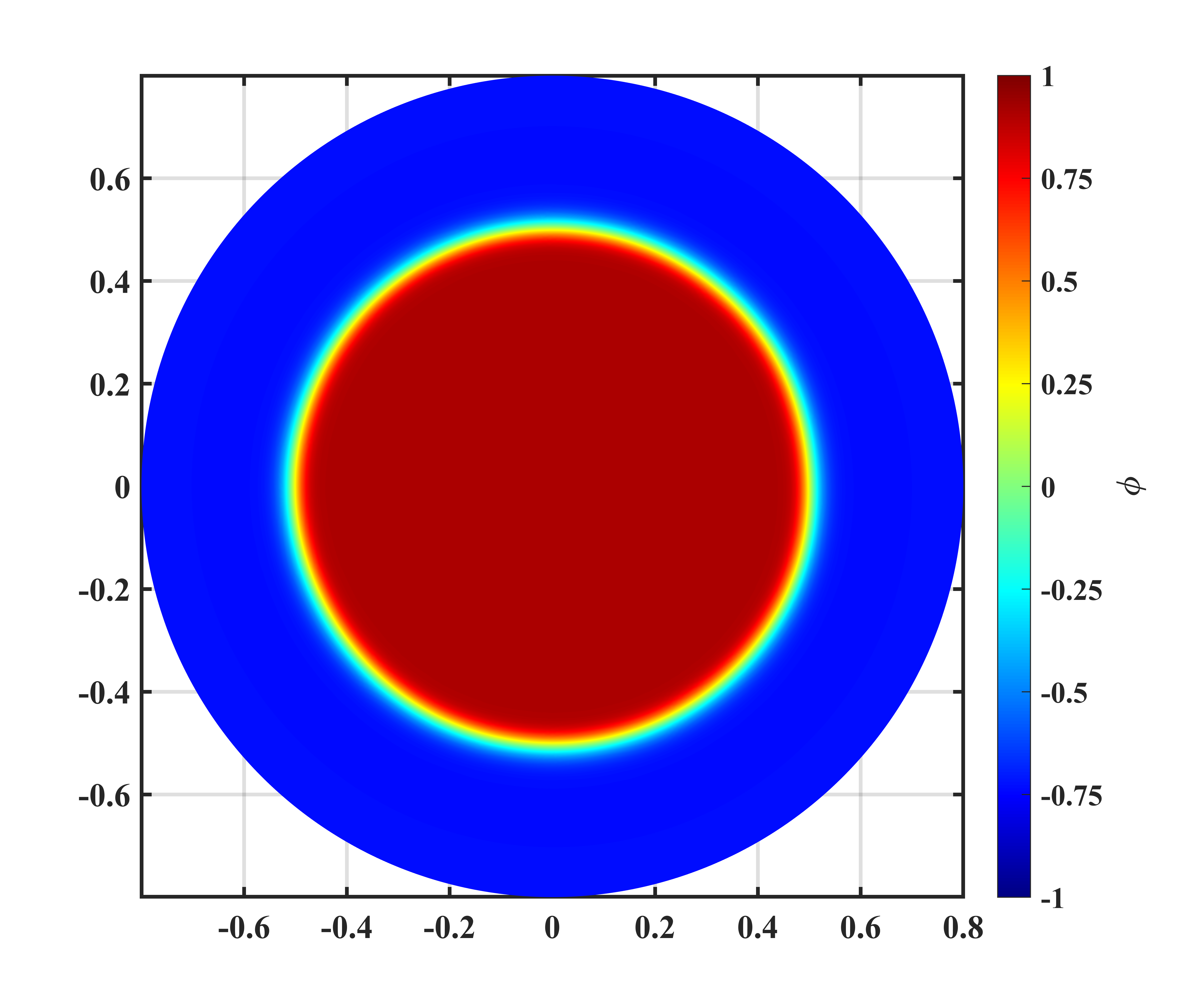}
			\caption{\(t=0.03\)}
		\end{subfigure}
		\hfill
		\begin{subfigure}[t]{0.23\textwidth}
			\centering
			\maybeincludegraphics[width=\textwidth]{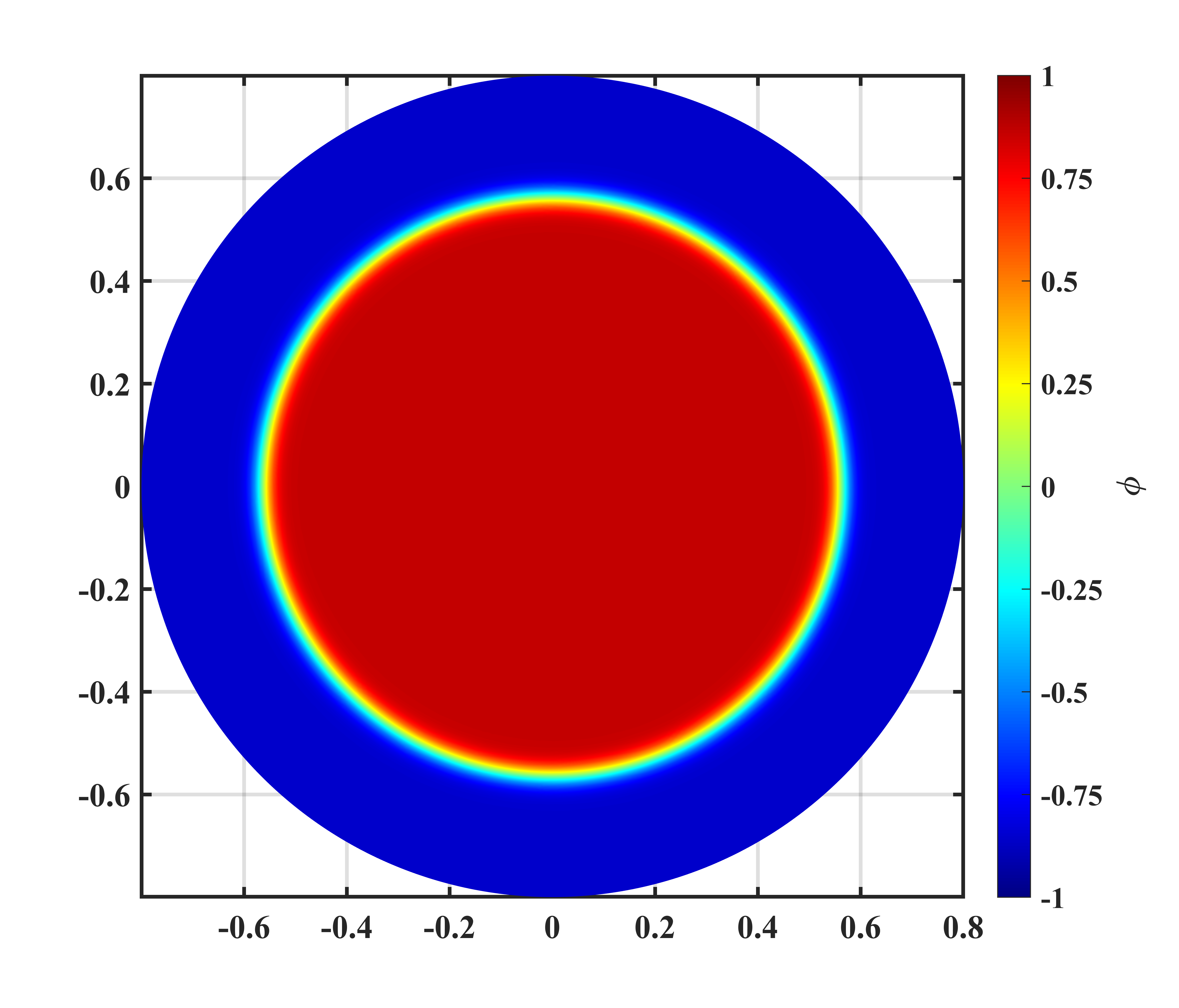}
			\caption{\(t=0.1\)}
		\end{subfigure}
		\hfill
		\begin{subfigure}[t]{0.23\textwidth}
			\centering
			\maybeincludegraphics[width=\textwidth]{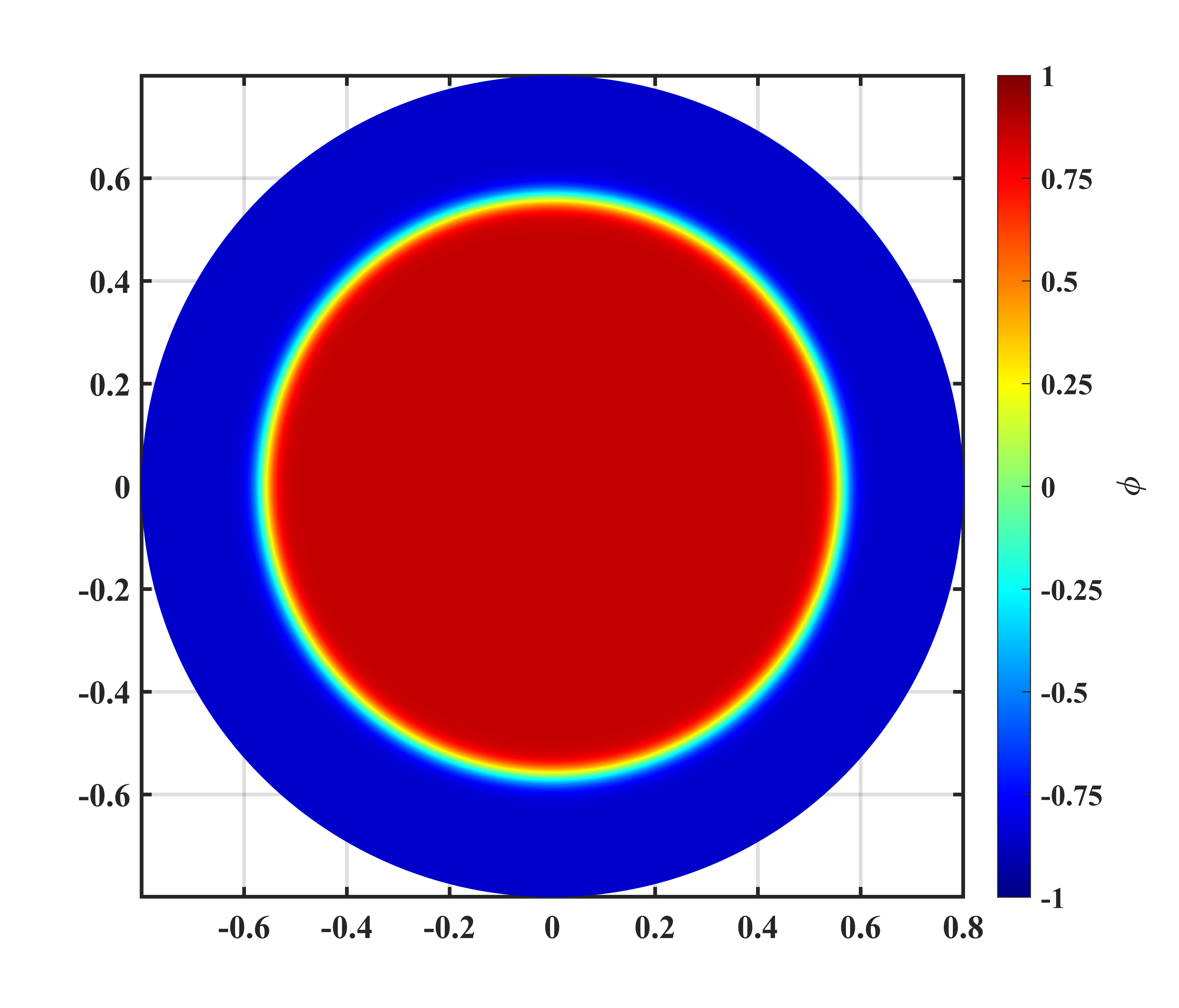}
			\caption{\(t=0.5\)}
		\end{subfigure}
		\caption{
			Phase evolution in the circular domain
			\(\Omega_{\rm c}\).
		}
		\label{fig:confined-evolution-circle}
	\end{figure}

\begin{figure}[H]
		\centering
		\begin{subfigure}[t]{0.23\textwidth}
			\centering
			\maybeincludegraphics[width=\textwidth]{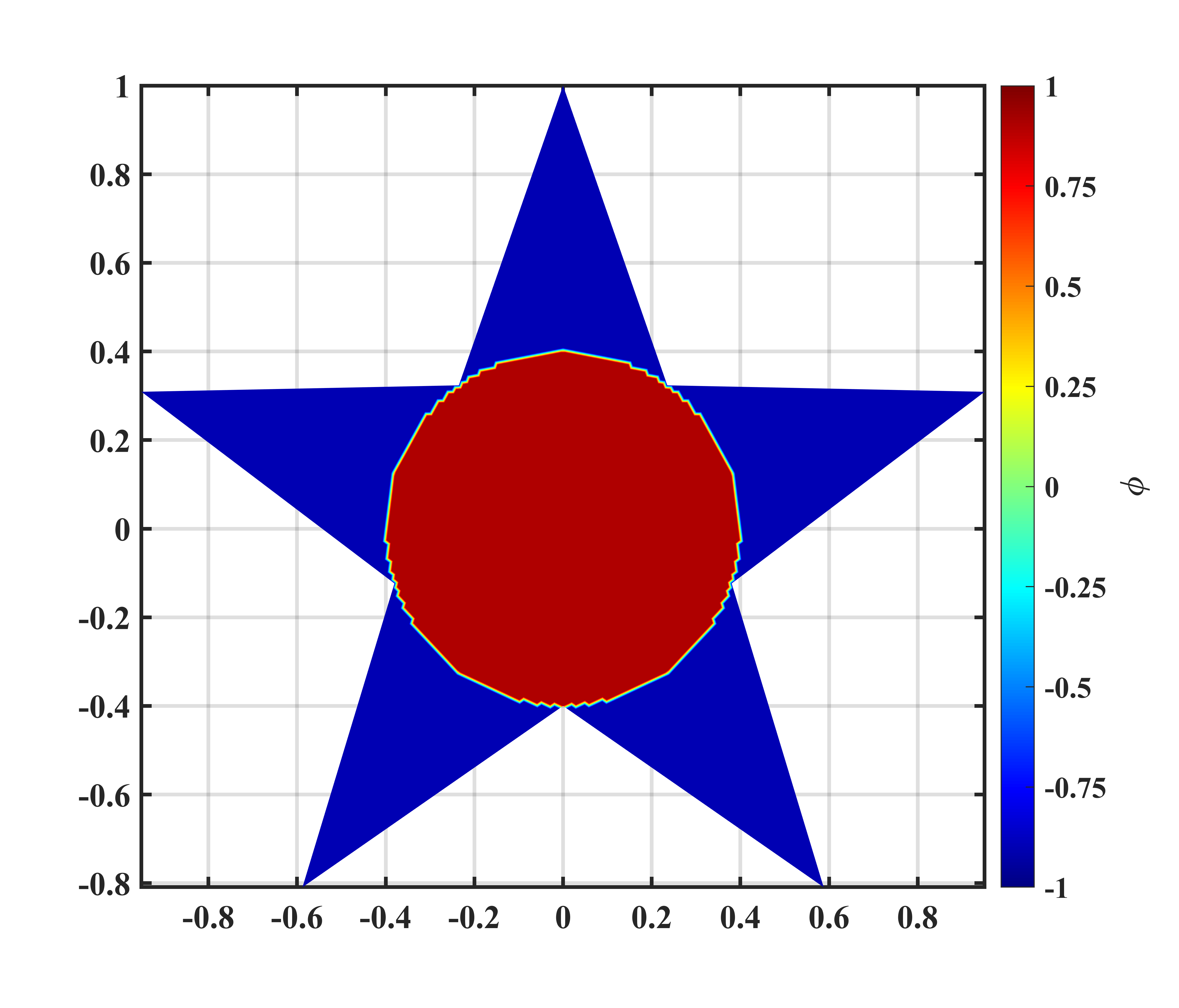}
			\caption{\(t=0\)}
		\end{subfigure}
		\hfill
		\begin{subfigure}[t]{0.23\textwidth}
			\centering
			\maybeincludegraphics[width=\textwidth]{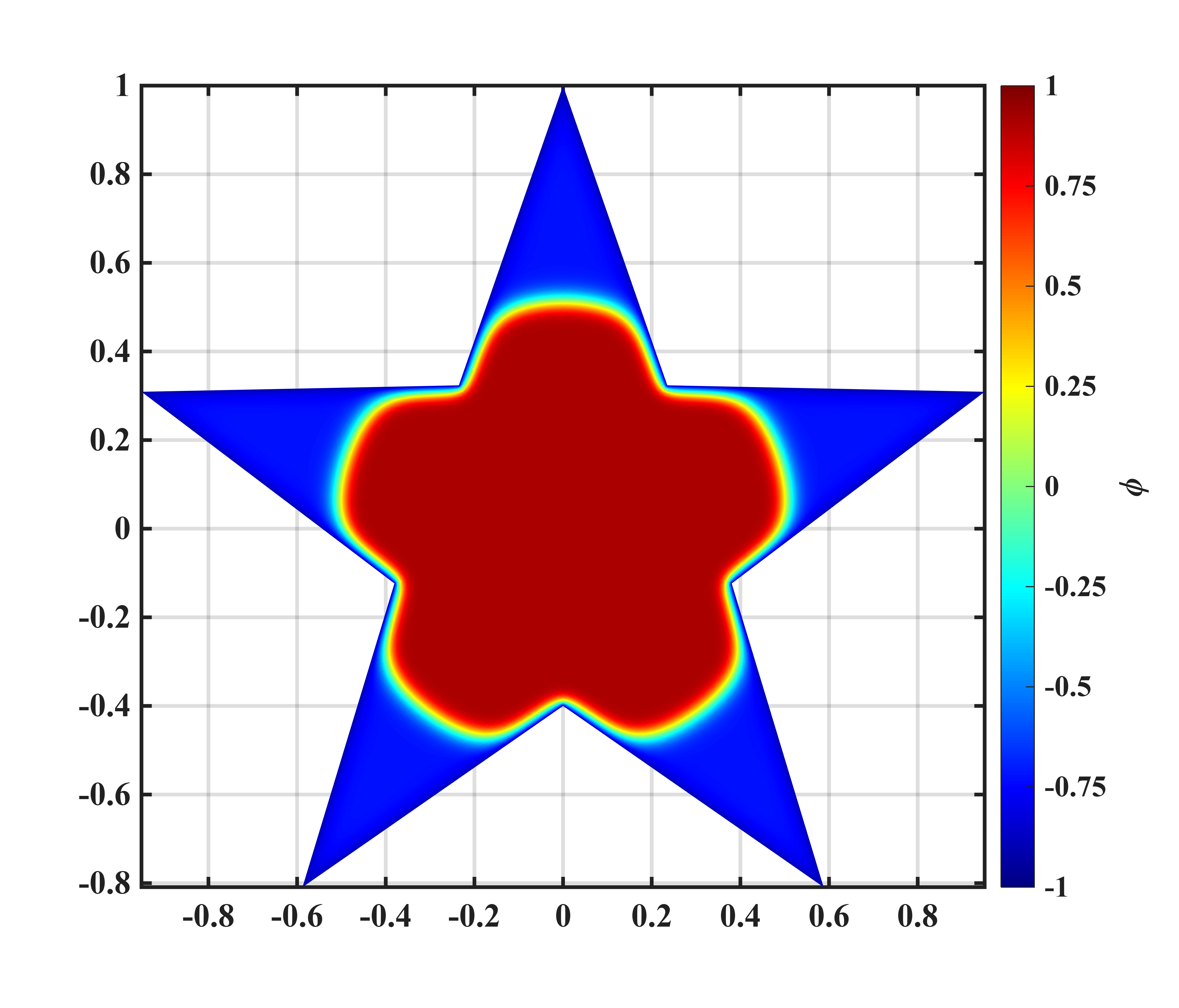}
			\caption{\(t=0.03\)}
		\end{subfigure}
		\hfill
		\begin{subfigure}[t]{0.23\textwidth}
			\centering
			\maybeincludegraphics[width=\textwidth]{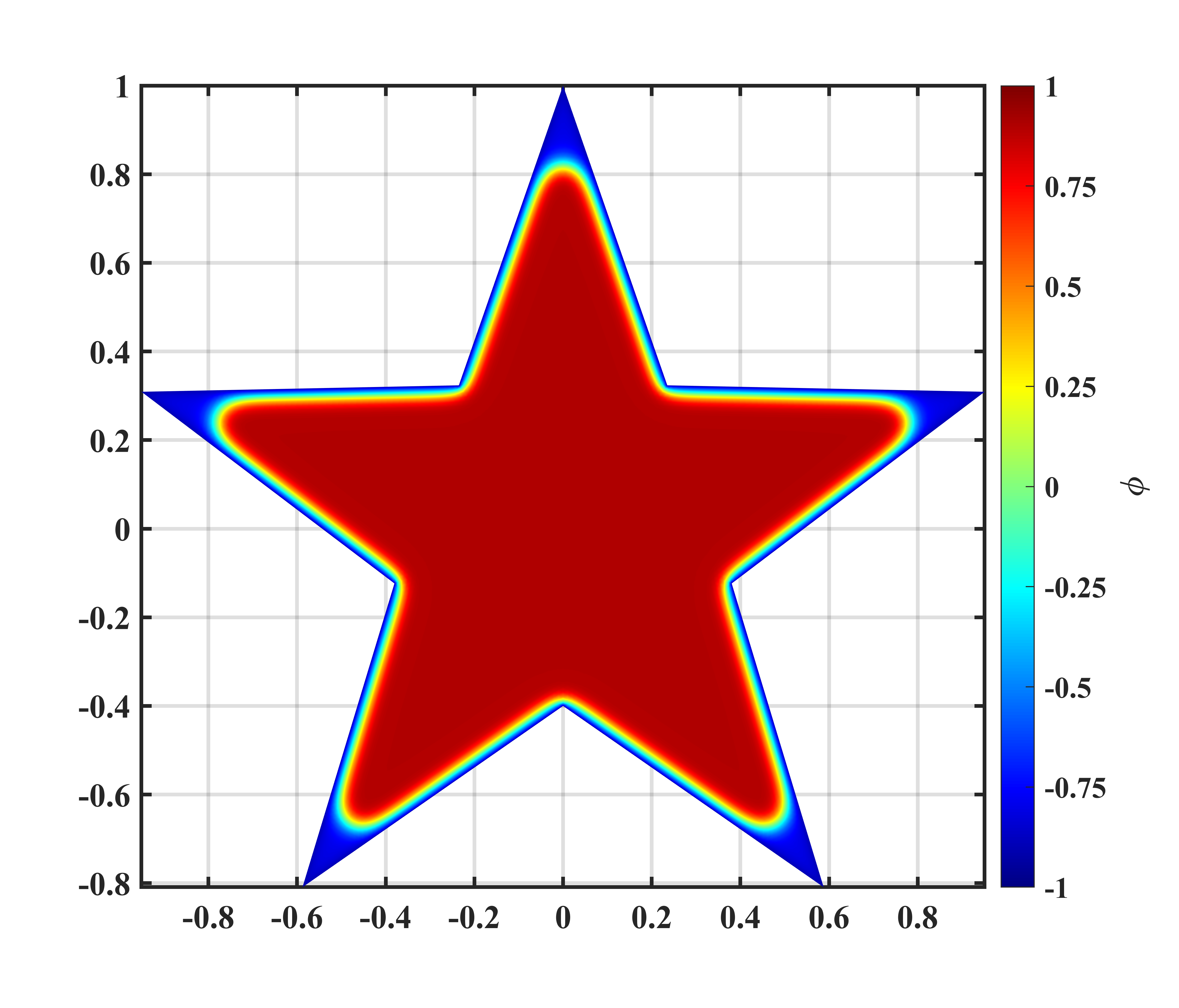}
			\caption{\(t=0.1\)}
		\end{subfigure}
		\hfill
		\begin{subfigure}[t]{0.23\textwidth}
			\centering
			\maybeincludegraphics[width=\textwidth]{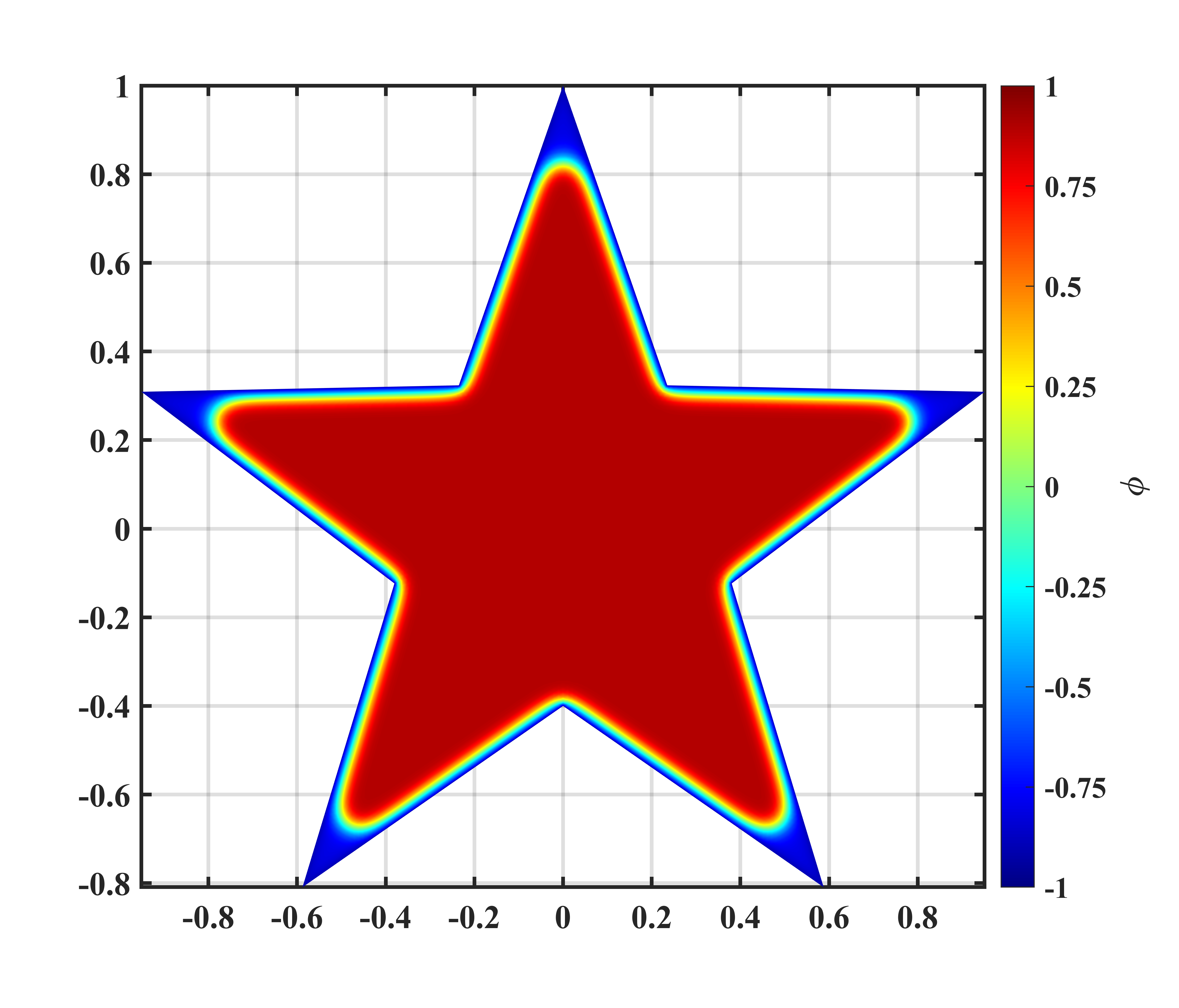}
			\caption{\(t=0.5\)}
		\end{subfigure}
		\caption{
			Phase evolution in the
			star-shaped domain \(\Omega_{\rm s}\).
		}
		\label{fig:confined-evolution-star}
	\end{figure}

\begin{figure}[H]
		\centering
		\begin{subfigure}[t]{0.23\textwidth}
			\centering
			\maybeincludegraphics[width=\textwidth]{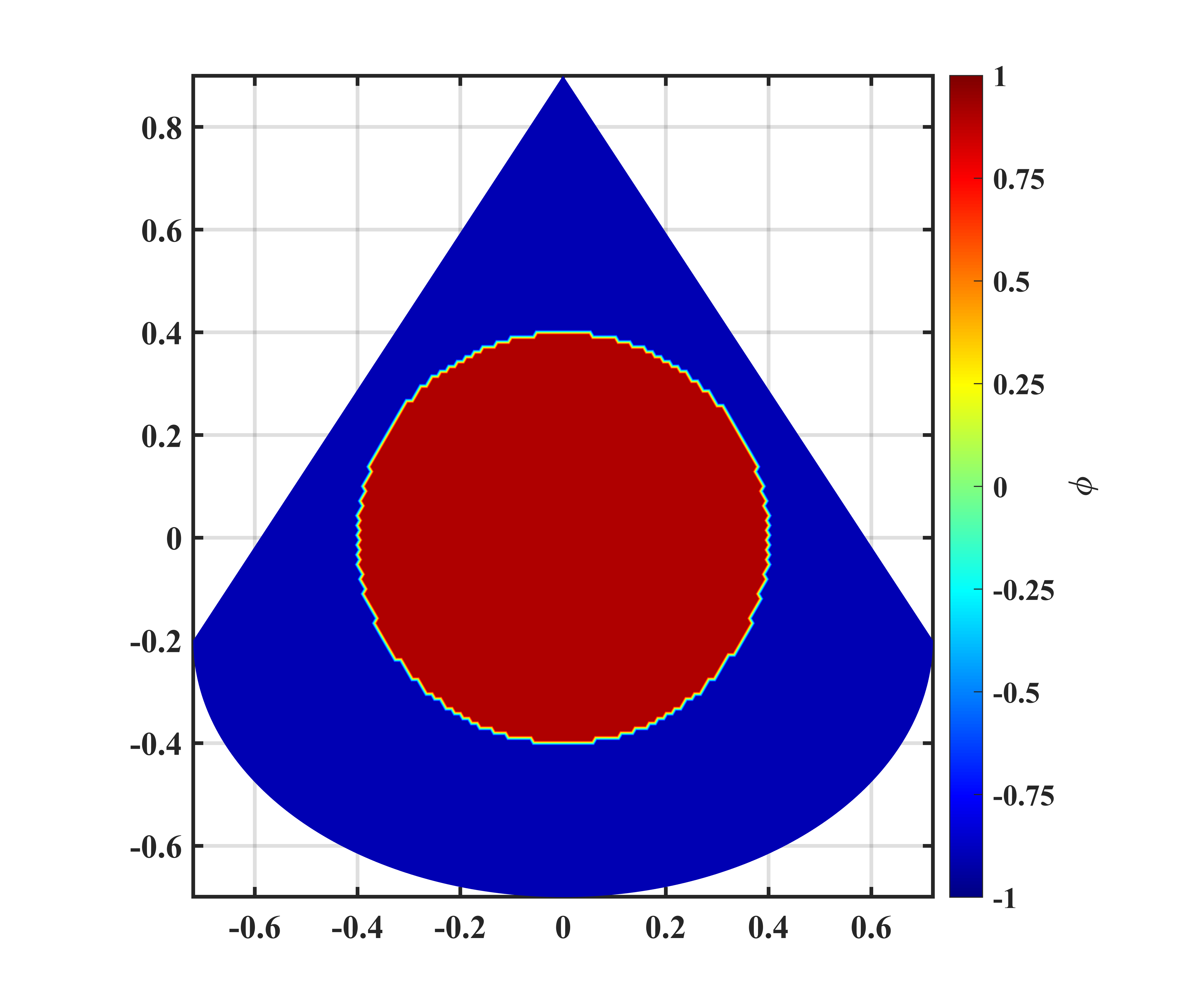}
			\caption{\(t=0\)}
		\end{subfigure}
		\hfill
		\begin{subfigure}[t]{0.23\textwidth}
			\centering
			\maybeincludegraphics[width=\textwidth]{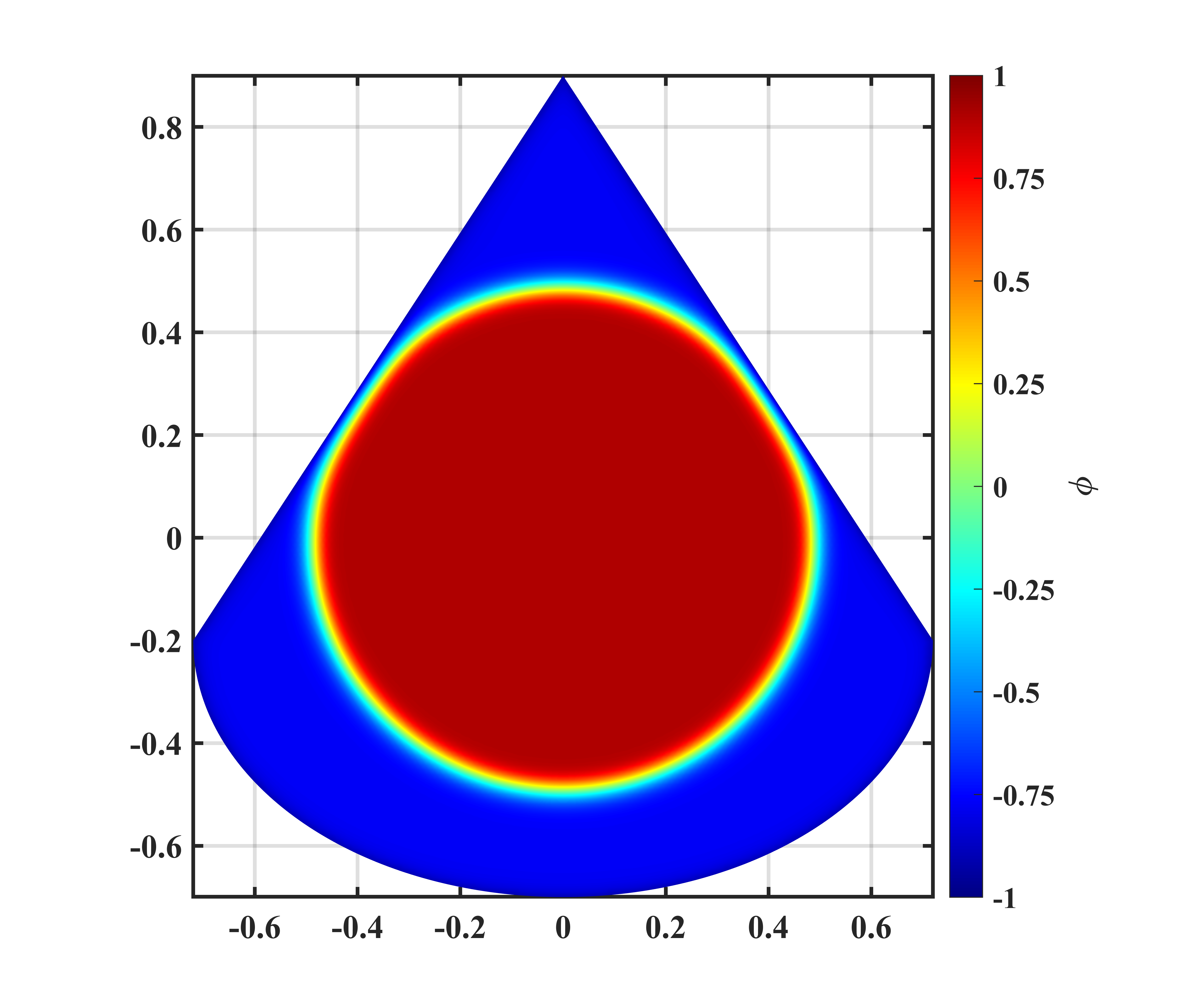}
			\caption{\(t=0.03\)}
		\end{subfigure}
		\hfill
		\begin{subfigure}[t]{0.23\textwidth}
			\centering
			\maybeincludegraphics[width=\textwidth]{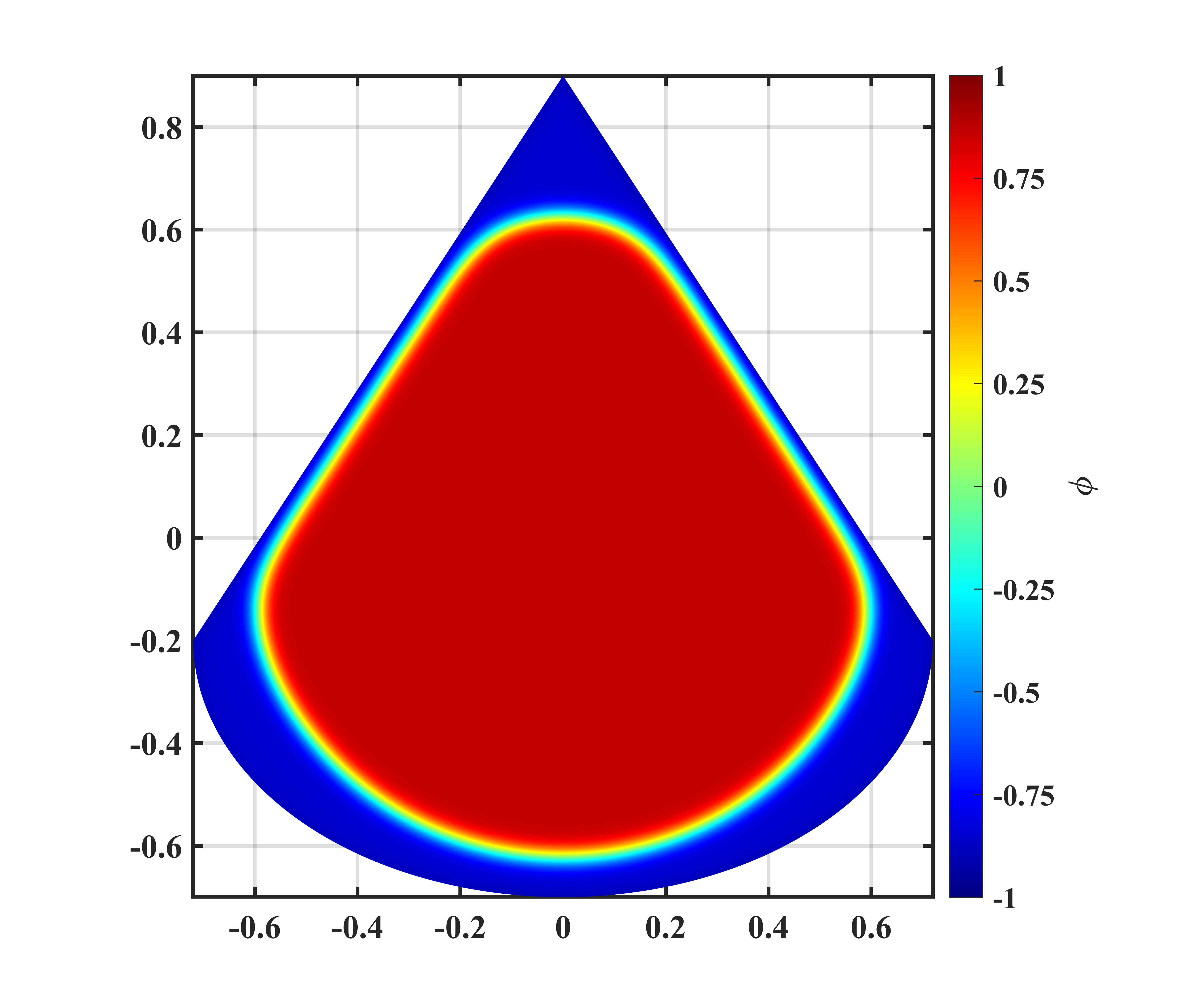}
			\caption{\(t=0.1\)}
		\end{subfigure}
		\hfill
		\begin{subfigure}[t]{0.23\textwidth}
			\centering
			\maybeincludegraphics[width=\textwidth]{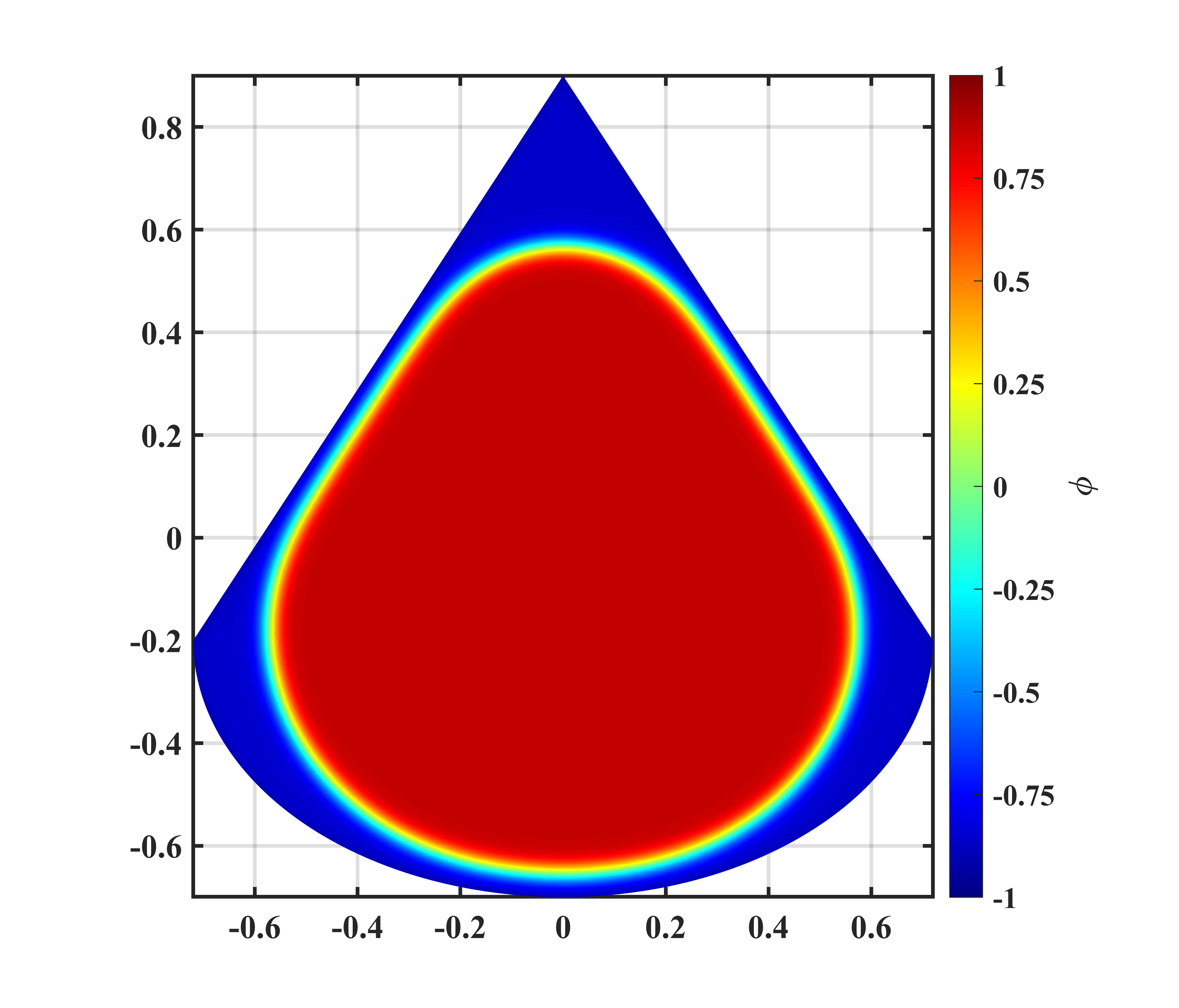}
			\caption{\(t=0.5\)}
		\end{subfigure}
		\caption{
		Phase evolution in the droplet-shaped domain
			\(\Omega_{\rm d}\).
		}
		\label{fig:confined-evolution-droplet}
	\end{figure}

Figures~\ref{fig:confined-evolution-circle}--\ref{fig:confined-evolution-droplet}
show the growth-driven phase evolution in the three confined domains. The
results indicate that the proposed mass-lumped finite element scheme can
handle curved, non-convex, and non-rectangular geometries in a unified way.
Compared with the finite difference treatment in \cite{LiJeongShinKim2013},
the present method avoids special Cartesian-grid boundary construction and
applies directly to the triangulated computational domain.
	
	\section{Conclusion}
	\label{sec:conclusion}
In this work, we have proposed and analyzed a structure-preserving
mass-lumped finite element scheme for the Flory--Huggins--Cahn--Hilliard
system with Liu--Wu type dynamic boundary conditions. The mass-lumped
formulation allows the logarithmic term to be treated at nodal values. For the
time discretization, we used the backward Euler method together with a
convex-splitting approximation of the free energy. Based on this formulation, we have proved that the fully discrete scheme is
uniquely solvable, preserves the strict bound \((-1,1)\), and satisfies an
unconditional discrete energy-dissipation law. We have further established an \(H^{-1}\) norm error estimate by
introducing a mass conserving Ritz projection, which ensures that the
\(H^{-1}\) norm of the numerical error is well defined.
Several numerical experiments have been carried out to verify the theoretical
results. The tests confirm the expected convergence behavior, mass conservation,
energy dissipation, and positivity preservation of the scheme. Additional
simulations on polygonal, annular, and confined non-rectangular domains further
demonstrate the applicability of the proposed mass-lumped finite element
framework to complex geometries.

\par\medskip
\noindent\textbf{Funding}\quad
Z. Zhang was supported by the Science Challenge Project
	under Grant No.~TZ2026004 and by the National Natural Science Foundation of
China under Grant No.~12231003.  G. Ji was supported by the National Natural
Science Foundation of China under Grant No.~12471363. 

\par\medskip
\noindent\textbf{Data Availability}\quad
The data and code used in this article are available from the corresponding
author upon reasonable request.

\section*{Declarations}

\textbf{Conflict of Interest}\quad
The authors declare that they have no conflict of interest.

\bibliographystyle{plain}
\bibliography{references}

\end{document}